\documentclass[11pt,a4paper]{article}
\usepackage[a4paper,margin=30mm]{geometry}
\usepackage[T1]{fontenc}
\usepackage[utf8]{inputenc}
\usepackage{mathpazo}
\usepackage{microtype}
\usepackage{amsmath,amsfonts,amssymb,amsthm,mathtools}
\usepackage{mathrsfs}
\usepackage{enumitem}
\usepackage{xcolor}
\usepackage{hyperref}
\allowdisplaybreaks
\numberwithin{equation}{section}
\newenvironment{pf}{\begin{proof}}{\end{proof}}
\newenvironment{pfn}[1]{\begin{proof}[Proof #1]}{\end{proof}}
\newcommand{\R}{\mathbb{R}}
\newcommand{\Z}{\mathbb{Z}}

\newcommand{\Vol}{\operatorname{Vol}}
\newcommand{\Crit}{\operatorname{Crit}}
\newcommand{\Morse}{\operatorname{Morse}}

\newcommand{\Q}{\mathcal Q}
\newcommand{\B}{\mathcal B}
\newcommand{\E}{\mathcal E}
\newcommand{\eps}{\varepsilon}
\newcommand{\Id}{\operatorname{Id}}
\newcommand{\dd}{\,d}
\newcommand{\av}[1]{\overline{#1}}
\newcommand{\norm}[1]{\lVert#1\rVert}

\newtheorem{lem}{Lemma}[section]
\newtheorem{pro}[lem]{Proposition}
\newtheorem{thm}[lem]{Theorem}
\newtheorem{cor}[lem]{Corollary}
\theoremstyle{definition}
\newtheorem{df}[lem]{Definition}
\theoremstyle{remark}

\author{Mohameden Ahmedou \and Cheikh Birahim Ndiaye}
\date{}

\title{\bfseries Morse theory for the resonant Paneitz equation\\
in dimension four}
\hypersetup{
  colorlinks=true,
  linkcolor=blue!55!black,
  citecolor=blue!55!black,
  urlcolor=blue!55!black,
  pdftitle={Morse theory for the resonant Paneitz equation in dimension four},
  pdfauthor={Mohameden Ahmedou and Cheikh Birahim Ndiaye},
  pdfsubject={Fourth-order mean field formulation of the prescribed Q-curvature problem},
  pdfkeywords={Paneitz operator, Q-curvature, mean field equation, critical points at infinity, Morse theory}
}
\begin{document}
\pagestyle{myheadings}
\markright{Morse theory for the resonant Paneitz equation}
\maketitle

\begin{center}
\emph{In fond memory of Abbas Bahri}
\end{center}

\begin{abstract}
We study prescribed $Q$-curvature on a closed four-manifold when the
total curvature is $8\pi^2m$. For $m\ge2$, the top homology classes
of the formal barycenter spaces on the two sides of resonance select
Morse indices that differ by five. Along a sequence realizing the
index selected from above, concentration can occur only at a local
minimum of the reduced interaction function. From below, the
corresponding location index must be four.
In each case a sign condition on the leading scale coefficient
excludes concentration and gives a solution at resonance whose Morse
index interval contains the selected integer. We identify the
homotopy type of sufficiently negative sublevels, including the
contribution of the negative Paneitz eigenspace. A Bahri--Lucia
deformation gives the Morse relations at resonance, whose Euler
identity yields the Leray--Schauder degree.
\end{abstract}


\setcounter{tocdepth}{1}
\tableofcontents

\section{Introduction and statement of the results}
Let $(M,g)$ be a closed connected four-manifold. With
$\Delta_g=\operatorname{div}_g\nabla_g$, the Paneitz operator and
Branson curvature are \cite{bran1,p1}
\[
 P_g=\Delta_g^2-\operatorname{div}_g
 \bigl((\tfrac23R_g g-2\operatorname{Ric}_g)\nabla_g\bigr),\qquad
 Q_g=-\tfrac1{12}(\Delta_gR_g-R_g^2+3|\operatorname{Ric}_g|^2).
\]
Write $\kappa=\int_M Q_g\,dV_g$ for the total curvature.
Prescribing a positive smooth function $h$ as the $Q$-curvature of
$e^{2v}g$ is equivalent to
\begin{equation}\label{eq:qequation}
 P_gv+2Q_g=2h e^{4v}\qquad\text{on }M.
\end{equation}
Assume $\ker P_g=\mathbb R$. Let $f_g$ be the unique solution of
\begin{equation}\label{eq:fg}
 \begin{cases}
 P_gf_g+2Q_g=\displaystyle\frac{2\kappa}{\Vol_g(M)},\\[2mm]
 \displaystyle\int_M f_g\,dV_g=0.
 \end{cases}
\end{equation}
Set
\begin{equation}
 K:=h e^{4f_g},\qquad u:=v-f_g.
\end{equation}
In the resonant regime $\kappa>0$ considered below, \eqref{eq:qequation}
is equivalent, modulo the additive constant in $u$, to the fourth-order
mean field equation
\begin{equation}\label{eq:meanfield}
 P_gu=2\kappa\left(
 \frac{K e^{4u}}{\int_MK e^{4u}\,dV_g}
 -\frac{1}{\Vol_g(M)}\right)\qquad\text{on }M.
\end{equation}
The mass constraint $\int_Mhe^{4v}\,dV_g=\kappa$ gives the inverse
\begin{equation}\label{eq:backtransform}
 v=u+f_g+\frac14\log\left(
 \frac{\kappa}{\int_MK e^{4u}\,dV_g}\right).
\end{equation}

We use the mean-zero space
\begin{equation}
 \mathring W^{2,2}(M):=
 \left\{u\in W^{2,2}(M):\int_Mu\,dV_g=0\right\}
\end{equation}
as a global slice for the additive action.  Equation \eqref{eq:meanfield}
is the Euler--Lagrange equation of the translation-invariant functional
\begin{equation}
 J(u):=\langle P_gu,u\rangle+4\kappa\,\overline u
 -\kappa\log\left(\int_MK e^{4u}\,dV_g\right),
 \qquad u\in W^{2,2}(M).
\end{equation}
Here $\overline u=\Vol_g(M)^{-1}\int_Mu\,dV_g$. The change of gauge
adds a constant to the geometric functional and hence preserves
indices and sublevel topology.
Concentration occurs at positive integral multiples of $8\pi^2$. For a nonnegative Paneitz operator
with kernel consisting of constants, Chang--Yang \cite{cy} obtained
constant $Q$-curvature metrics in the subcritical range
$\kappa<8\pi^2$; Brendle \cite{bren} developed a convergent flow
under these spectral and subcritical assumptions. Djadli--Malchiodi
\cite{dm} treated the nonresonant constant-curvature problem by
min--max methods while allowing a negative spectrum. Ndiaye
\cite{nd1} extended the variational approach to higher order.
The accompanying compactness and concentration analyses include
\cite{dr,mal,mart1,zw,Xu}.

At resonance, $m$ bubbles can carry all the conformal volume.
Existence results on the sphere were obtained by Wei--Xu \cite{wx}
and, through the $Q$-curvature flow and Morse inequalities, by
Malchiodi--Struwe \cite{MS}. In the one-mass case on a general
manifold, Li--Li--Liu \cite{lll} obtained a minimizer under positivity
of the Paneitz operator and an explicit condition on the Green
function and the prescribed density. Ndiaye \cite{ndtop} developed
Morse-theoretic existence results in arbitrary even dimension, and
\cite[Theorem~1.1, Corollary~1.4 and Theorem~1.5]{nddeg}
gives a signed blow-up law, a compactness theorem and a degree
formula in the geometric normalization.

Our earlier four-dimensional preprint \cite{an2014} identified the
critical points at infinity and their indices and derived Morse and
Euler existence criteria. Here we relate the top barycenter class
in each adjacent parameter interval to the index of a solution at
resonance. For the corresponding use of the top class on closed
surfaces see \cite{ccm}. Related second-order and fourth-order
problems on domains are treated in \cite{abl,baoa}.

\noindent
We henceforth assume
$\ker P_g=\mathbb R$ and $\kappa=8\pi^2m$ with $m\in\mathbb N^*=\{1,2,\ldots\}$.
Let
$\mathcal C_m(M):=(M^m\setminus F_m(M))/\mathfrak S_m$ be the space of
unordered configurations of $m$ distinct points.  The symmetric function
$\mathcal{F}_K$ is defined on $\mathcal C_m(M)$ by
\begin{equation}\label{eq:limitfs}
\mathcal{F}_K(a_1,\cdots, a_m):=2\sum_{i=1}^m\left(H(a_i, a_i)+\sum_{j\neq i}G(a_i, a_j)+\frac{1}{2}\log(K(a_i))\right),
\end{equation}
where
$F_m(M):=\{(a_1,\ldots,a_m)\in M^m:a_i=a_j\text{ for some }i\neq j\}$
is the fat diagonal.  We represent a class in
$\mathcal C_m(M)$ by a tuple $A=(a_1,\ldots,a_m)$; all configurations
and cardinalities below are understood modulo permutation. We normalize the symmetric Green kernel by
$P_{g,x}G(a,x)=16\pi^2(\delta_a-\Vol_g(M)^{-1})$ and zero volume
mean. Near the diagonal $H(a,x)=G(a,x)+2\log d_{g_a}(a,x)$,
where $g_a=e^{2u_a}g$ is a conformal normal metric with
$u_a(a)=0$ and $du_a(a)=0$ as in \eqref{eq:detga}.
For $A=(a_1,\ldots,a_m)$ put
\begin{equation}\label{eq:partiallimit}
\mathcal{F}^A_i(x):=
\exp\left(4\left[H(a_i,x)+\sum_{j\neq i}G(a_j,x)
+\frac14\log K(x)\right]\right),
\end{equation}
and define
\begin{equation}\label{eq:defindexa}
\mathcal{L}_K(A):=-\sum_{i=1}^m (\mathcal{F}^{A}_i)^{\frac{1}{4}}(a_i)L_g((\mathcal{F}^{A}_i)^{\frac{1}{4}})(a_i),
\end{equation}
where $L_g=-\Delta_g+R_g/6$ is the conformal Laplacian. Set
\begin{equation}
\mathcal{F}_{\infty}:=\{A\in \Crit(\mathcal{F}_K):\;\;\mathcal{L}_K(A)<0\},
\end{equation}
\begin{equation}
i_{\infty}(A):=5m-1-\Morse(\mathcal{F}_K, A),
\end{equation}
and define
\begin{equation}
m_i^m:=\#\{A\in \mathcal{F}_{\infty}:i_{\infty}(A)=i\},
\qquad i=0,\ldots,5m-1,
\end{equation}
where $\Morse(\mathcal{F}_K,A)$ denotes the Morse index of
$\mathcal{F}_K$ at $A$.  For every $\ell\geq1$, let $B_\ell(M)$ denote
the space of formal barycenters of order $\ell$,
\begin{equation}
B_\ell(M):=\left\{\sum_{i=1}^{\ell}\alpha_i\delta_{a_i}:\;
a_i\in M,\ \alpha_i\geq0,\ \sum_{i=1}^{\ell}\alpha_i=1\right\},
\end{equation}
where zero weights are deleted and coincident atoms are merged.  This is a compact stratified space of top dimension $5\ell-1$.
Its top mod-two homology is generated by the fundamental class
of the top stratum:
\begin{equation}\label{eq:barycenter-top-class}
 \widetilde H_{5\ell-1}(B_\ell(M);\mathbb Z_2)\simeq\mathbb Z_2 .
\end{equation}
For $\ell=1$ this is the fundamental class of $M$. We give the
topological details in Section~\ref{eq:notpre}.

For $m\geq2$ one has $m_i^m=0$ for $0\leq i\leq m-2$.  We define
\begin{equation}
c^{m-1}_p=\dim H_p(B_{m-1}(M)),
\qquad p=1,\ldots,5m-6,
\end{equation}
where homology is taken with $\mathbb Z_2$ coefficients, and set
$c_p^{m-1}=0$ outside this range.  Finally, put
\begin{equation}
 M_\infty(t):=\sum_{i=0}^{5m-1}m_i^m t^i,
 \qquad
 \mathcal P_m^{\mathrm{bar}}(t):=\sum_{q=2}^{5m-5}c_{q-1}^{m-1}t^q
 \quad(m\geq2),
\end{equation}
and set
\begin{equation}
(ND)_0 \;\;\;\text{holds if }\quad
\mathcal{L}_K(A)\neq0\quad\text{for every }A\in\Crit(\mathcal F_K),
\end{equation}
and
\begin{equation}
(ND) \;\;\;\text{holds if } \;\;\mathcal{F}_K\;\text{is a Morse function and }
(ND)_0\;\text{holds}.
\end{equation}
Lemma \ref{eq:critical-configurations-compact} below shows that
$\Crit(\mathcal F_K)$ stays a positive distance from the fat diagonal.
Thus $(ND)$ implies that this critical set, and hence
$\mathcal F_\infty$, is finite.
\vspace{4pt}

\noindent
Write $\bar m$ for the dimension of the negative eigenspace of $P_g$.
The top formal-barycenter classes select solutions by approaching the
resonant wall through the ordinary geometric family
\begin{equation}\label{eq:geometric-nearby-family}
 \mathscr J_{\rho,K}(u):=\langle P_gu,u\rangle
 -\rho\log\int_MKe^{4u}\,dV_g,
 \qquad u\in\mathring W^{2,2}(M).
\end{equation}
On the mean-zero slice $\mathscr J_{\kappa,K}=J$.
The resonant deformation uses the auxiliary family $J_t$ of \eqref{eq:jt1}.
For a possibly degenerate solution $u$ of \eqref{eq:meanfield}, let
$\Morse_-(J,u)$ be the dimension of the negative spectral space of
$D^2J(u)$ on $\mathring W^{2,2}(M)$ and set
\begin{equation}
 \Morse_+(J,u):=\Morse_-(J,u)+\dim\ker D^2J(u).
\end{equation}

\begin{thm}[Homological selection from above]\label{thm:selection-above}
Let $(M,g)$ be a closed four-dimensional Riemannian manifold with
$\ker P_g=\mathbb R$ and $\kappa=8\pi^2m$, $m\geq2$.  Let $K$ be smooth,
positive, and satisfy $(ND)$.  Suppose that
\begin{equation}\label{eq:selection-sign-above}
 \mathcal L_K(A)<0
 \quad\text{at every local minimum }A\text{ of }\mathcal F_K.
\end{equation}
Then \eqref{eq:meanfield} has a solution $u$ satisfying
\begin{equation}
 \Morse_-(J,u)\leq5m+\bar m\leq\Morse_+(J,u).
\end{equation}
If $u$ is nondegenerate, its Morse index is $5m+\bar m$.  Consequently
$h$ is the $Q$-curvature of a metric conformal to $g$.
\end{thm}

\begin{thm}[Homological selection from below]\label{thm:selection-below}
Let $(M,g)$ be a closed four-dimensional Riemannian manifold with
$\ker P_g=\mathbb R$ and $\kappa=8\pi^2m$, $m\geq2$.  Let $K$ be smooth,
positive, and satisfy $(ND)$.  Suppose that
\begin{equation}\label{eq:selection-sign-below}
 \mathcal L_K(A)>0
 \quad\text{for every }A\in\Crit(\mathcal F_K)
 \text{ with }\Morse(\mathcal F_K,A)=4.
\end{equation}
Then \eqref{eq:meanfield} has a solution $u$ satisfying
\begin{equation}
 \Morse_-(J,u)\leq5m-5+\bar m\leq\Morse_+(J,u).
\end{equation}
If $u$ is nondegenerate, its Morse index is $5m-5+\bar m$.  Consequently
$h$ is the $Q$-curvature of a metric conformal to $g$.
\end{thm}

If both sign conditions hold, a single solution can account for both
selected integers only if its nullity is at least five.
For the degree at resonance, let $(\mu_r,v_r)_{r=1}^{\bar m}$ be the
$L^2$-orthonormal negative eigendata. On the mean-zero space let
$P_g^+$ act as $-P_g$ on its negative eigenspace and as $P_g$ on
the positive eigenspace. Set
\begin{equation}
\begin{split}
\mathcal T_\kappa(u):=u-(P_g^+)^{-1}\bigg[&2\kappa\left(
 \frac{Ke^{4u}}{\int_MKe^{4u}\,dV_g}-\frac1{\Vol_g(M)}\right)\\
&-2\sum_{r=1}^{\bar m}\mu_r\left(\int_Muv_r\,dV_g\right)v_r\bigg].
\end{split}
\end{equation}
The zeros of $\mathcal T_\kappa$ are exactly the normalized solutions of
\eqref{eq:meanfield}.  Define
\begin{equation}
d_m^-:=\frac1{(m-1)!}\prod_{j=1}^{m-1}(j-\chi(M)),
\end{equation}
where the empty product is $1$ when $m=1$.

Write
\begin{equation}
 (ND_M):\qquad (ND)\ \text{holds and every critical point of $J$ in
 $\mathring W^{2,2}(M)$ is nondegenerate}.
\end{equation}
Under $(ND_M)$ the compactness assertion in Theorem
\ref{thm:resonant-compactness} implies that the critical set of $J$ is finite.
Put
\begin{equation}
 \nu_q:=\#\{u\in\Crit(J):\Morse(J,u)=q\},\qquad
 \nu_q^\infty:=\#\{A\in\mathcal F_\infty:
 i_\infty(A)+\bar m=q\}.
\end{equation}
Define the model Betti numbers $b_q^{m,\bar m}$ by
\begin{equation}
 b_q^{m,\bar m}:=
 \begin{cases}
  1,&m=1,\ \bar m=0,\ q=0,\\
  1,&m=1,\ \bar m>0,\ q=\bar m,\\
  c_{q-1-\bar m}^{m-1},&m\geq2,\quad
       \bar m+2\leq q\leq5m-5+\bar m,\\
  0,&\text{otherwise}.
 \end{cases}
\end{equation}

\begin{thm}[Compactness at resonance]\label{thm:resonant-compactness}
Let $(M,g)$ be a closed four-dimensional Riemannian manifold with
$\ker P_g=\mathbb R$ and $\kappa=8\pi^2m$, $m\geq1$.  Let $K$ be smooth
and positive and assume $(ND)_0$.  Then the set of normalized solutions of
\eqref{eq:meanfield} is compact in $C^{4,\theta}(M)$ for every
$\theta\in(0,1)$.
\end{thm}

\begin{thm}[Morse inequalities at infinity]\label{eq:morse-inequalities}
Assume the hypotheses of Theorem \ref{thm:resonant-compactness} and $(ND_M)$.
For sufficiently large $L>0$, put $J^a=\{u:J(u)\le a\}$ on the
mean-zero space and
\begin{equation}
 \beta_q(L):=\dim H_q(J^L,J^{-L};\mathbb Z_2),\qquad
 P_L(t):=\sum_{q\ge0}\beta_q(L)t^q .
\end{equation}
Then there is a polynomial $Q_L(t)$ with nonnegative integer
coefficients such that
\begin{equation}\label{eq:strong-morse-identity}
 \sum_{q\geq0}(\nu_q+\nu_q^\infty)t^q
 =P_L(t)+(1+t)Q_L(t).
\end{equation}
The relative Betti numbers satisfy $\beta_q(L)=b_q^{m,\bar m}$ for all $q$.
Consequently, for every $q\geq0$,
\begin{equation}
 \nu_q+\nu_q^\infty\geq b_q^{m,\bar m}.
\end{equation}
The strong alternating inequalities are
\begin{equation}
 \sum_{j=0}^{q}(-1)^{q-j}(\nu_j+\nu_j^\infty)
 \geq\sum_{j=0}^{q}(-1)^{q-j}b_j^{m,\bar m}.
\end{equation}
Finally, the Euler member of the same finite Morse filtration gives the
Poincar\'e--Hopf identity
\begin{equation}\label{eq:morse-euler-identity}
 \sum_{q\geq0}(-1)^q(\nu_q+\nu_q^\infty)
 =\chi(J^L,J^{-L})=(-1)^{\bar m}d_m^-.
\end{equation}
\end{thm}

\begin{cor}[Existence criteria at resonance]\label{cor:resonant-obstructions}
Assume $(ND)$. Each of the following conditions implies that $h$
is the $Q$-curvature of a metric conformal to $g$.
\begin{enumerate}[label=\textup{(\roman*)},leftmargin=2em]
\item For $m=1$, the equations
\[
 m_0^1=1+k_0,\qquad m_i^1=k_i+k_{i-1}\ (1\le i\le4),
 \qquad k_4=0
\]
admit no solution in nonnegative integers. In particular it suffices
that $m_l^1=0$ and $\sum_{i<l}(-1)^im_i^1\ne1$ for some $1\le l\le4$.
\item For $m\ge2$, $M_\infty(t)-\mathcal P_m^{\rm bar}(t)$ is not
of the form $(1+t)R(t)$ with $R\in\mathbb Z_{\ge0}[t]$.
In particular either $m_q^m<c_{q-1}^{m-1}$ or
$\sum_{j=0}^q(-1)^{q-j}(m_j^m-c_{j-1}^{m-1})<0$ for some $q$
is sufficient, taking coefficients outside their range to be zero.
\item For any $m\ge1$,
$\sum_{A\in\mathcal F_\infty}(-1)^{i_\infty(A)}\ne d_m^-$.
\end{enumerate}
\end{cor}
\begin{cor}[Resonant degree]\label{cor:resonant-degree}
Under the assumptions of Theorem \ref{thm:resonant-compactness}, assume
in addition $(ND)$.  Then the Leray--Schauder degree
\begin{equation}\label{eq:resonant-degree-definition}
d_{8\pi^2m}:=\operatorname{deg}_{LS}(\mathcal T_{8\pi^2m},B_R,0)
\end{equation}
is well defined for every sufficiently large $R$, and
\begin{equation}\label{eq:resonant-degree-formula}
d_{8\pi^2m}=(-1)^{\bar m}\left[
d_m^- -\sum_{A\in\mathcal F_\infty}(-1)^{i_\infty(A)}
\right].
\end{equation}
In particular, a nonzero right-hand side implies that $h$ is the
$Q$-curvature of a metric conformal to $g$.
\end{cor}
Here and in \eqref{eq:resonant-degree-definition},
\begin{equation}
 B_R:=\{u\in\mathring W^{2,2}(M):\|u\|<R\},
\end{equation}
where $\|\cdot\|$ is the $P_g^+$--norm of \eqref{eq:normpr}; the degree
is taken for the compact perturbation of the identity
$\mathcal T_{8\pi^2m}:\mathring W^{2,2}(M)\to
\mathring W^{2,2}(M)$.
\vspace{6pt}

\noindent
For two-dimensional comparisons, Chen--Lin \cite{cl1,cl2} obtained
sharp multibubble estimates and computed the degree between
consecutive resonances. In the present setting the negative Paneitz
space contributes the same shift $\bar m$ to both sides of the Morse
relations. It cancels from the unshifted existence criteria and
contributes the factor $(-1)^{\bar m}$ to the degree. We count each
unordered critical configuration once.

\noindent
We combine the critical-points-at-infinity method \cite{bah,bd,bc,bcch}
with Lucia's deformation \cite{lu,lu07}. Sections~\ref{eq:ninfty}
and \ref{eq:findim} give entry and the positive-fiber reduction.
Section~\ref{eq:topsublevel} identifies the low sublevels, and
Section~\ref{eq:morseleminf} constructs the end blocks and the
filtration. Appendix~\ref{eq:appendix} contains the differentiated
expansions used for the end indices and the one-sided selection.
\subsection*{Acknowledgements}
The authors used ChatGPT (OpenAI) to check topological arguments  in Section~\ref{eq:topsublevel}.
They also used it for notation, bibliographic checks, editing the exposition and abstract, and preparing the \LaTeX{} source.
The authors take responsibility for the arguments, references and final text.

\section{Notation and preliminaries}\label{eq:notpre}
We invert $P_g$ and $P_g^+$ on the mean-zero slice and write
$\langle P_gu,v\rangle$ for the duality pairing.
For a two-variable function $F$, $D_1F$ and $D_2F$ denote its
partial derivatives. The derivative of its diagonal restriction is
$D[F(a,a)]=D_1F(a,a)+D_2F(a,a)$; for symmetric $F$ this equals
$2D_2F(a,a)$. We use the conventions
\[
 \Delta_{\tilde g}G(a,b)
 :=\left.\Delta_{\tilde g,x}G(x,b)\right|_{x=a},\qquad
 \Delta_{g_a}H(a,a)
 :=\left.\Delta_{g_a,x}H(a,x)\right|_{x=a}.
\]
In the second formula the center and its metric are fixed.
The regular kernel $H$ need not be symmetric.
All homology groups have coefficients in $\mathbb Z_2$.
Constants in bubble estimates are uniform on the indicated separated charts.

On the mean-zero slice let $E^-=\operatorname{span}\{v_1,\ldots,v_{\bar m}\}$,
where the $v_r$ are $L^2$-orthonormal and
$P_gv_r=\mu_r v_r$, $\mu_1\le\cdots\le\mu_{\bar m}<0$. Set
\begin{equation}
 E^+:=\{w\in\mathring W^{2,2}(M):
       \langle w,v_r\rangle_{L^2}=0,\ 1\le r\le\bar m\}.
\end{equation}
For $f\in H^2(M)$ write
$\Pi_-f=\sum_r(f,v_r)_{L^2}v_r$ and $\Pi^+f=f-\bar f-\Pi_-f$.
On the mean-zero space these are complementary spectral projections.
The self-adjoint operator $P_g^+$, positive on the mean-zero slice, is
\begin{equation}
P_g^+u=P_gu-2\sum_{r=1}^{\bar m}\mu_r
 \left(\int_Muv_r\,dV_g\right)v_r.
\end{equation}
Write $u^r=\langle u,v_r\rangle_{L^2}$. The reinforced family is
\begin{equation}\label{eq:jt1}
 J_t(u)=\langle P_gu,u\rangle+2(t-1)\sum_r\mu_r(u^r)^2
 +4t\kappa\overline u-t\kappa\log\int_MKe^{4u}\,dV_g .
\end{equation}
Thus $J_1=J$. The Hilbert inner product and norm on the mean-zero slice are
\begin{equation}\label{eq:normpr}
 \langle u,v\rangle_P=\langle P_g^+u,v\rangle,\qquad
 \|u\|^2=\langle u,u\rangle_P .
\end{equation}
The norm is equivalent to the $W^{2,2}$ norm. Gradients $\nabla^P$
use this inner product. Since $J_t$ is invariant under constants,
each full sublevel is the product of its mean-zero sublevel with $\mathbb R$.
The Euclidean profile
$\delta_{b,\lambda}(y)=\log(2\lambda/(1+\lambda^2|y-b|^2))$
satisfies $\Delta^2\delta_{b,\lambda}=6e^{4\delta_{b,\lambda}}$.

We use a finite-order conformal normalization with a smooth dependence
on the center.
\begin{lem}[Smooth conformal normalization to finite order]

There is a smooth function $(a,x)\mapsto u_a(x)$ on $M\times M$
with $u_a(a)=0$ and $du_a(a)=0$ such that, for $g_a=e^{2u_a}g$
and $\xi$ in $g_a$-normal coordinates at $a$,
\begin{equation}\label{eq:detga}
 dV_{g_a}=j_a(\xi)\,d\xi,\qquad
 j_a(\xi)=1+O(|\xi|^{13}),\qquad R_{g_a}(a)=0.
\end{equation}
There is one radius on which these statements hold for all centers.
In moving coordinate charts the error obeys
$|D_a^rD_\xi^s(j_a-1)|\le C_{r,s}|\xi|^{13-s}$ for
$r\le3$, $s\le3$. All other fixed finite smooth norms of the
family are uniformly bounded.
\end{lem}
\begin{pf}
Apply the finite-order conformal normal-coordinate construction
\cite[Theorem~5.1]{lp}; see also \cite{cao,gun}. To choose it smoothly
in $a$, kill the homogeneous terms of $\log j_a$ successively through
degree 12. On a homogeneous conformal correction of degree $N$ the
linear map is
$[(n-2)N(N-1)+|\xi|^2\Delta]/[N(N+1)]$, $n=4$.
It is invertible on each harmonic summand and $O(4)$-equivariant.
Thus each correction is a smooth function of the preceding metric
jets on the normal bundle. Cut off on a common normal ball.
The vanishing quadratic term gives $\operatorname{Ric}_{g_a}(a)=0$;
Taylor's theorem with parameters gives the stated bounds.
\end{pf}
Fix a common radius $\varrho_0$ with
\begin{equation}
 a\longmapsto u_a,g_a\text{ are smooth in moving charts},\qquad
 \varrho_0<\tfrac1{10}\inf_a\operatorname{inj}_{g_a}(M),
\end{equation}
and choose $\overline C$ with
\begin{equation}\label{eq:proua}
 \|u_a\|_{C^4}\le\overline C,\quad
 \overline C^{-2}g\le g_a\le\overline C^2g,\quad
 u_a(x)=O(d_g(a,x)^2),\quad u_a(a)=du_a(a)=0.
\end{equation}
Write $\exp_a^a=\exp_a^{g_a}$ and $B_a^a(r)=B_a^{g_a}(r)$.
At $a$ the first jets of $g_a$ and $g$ agree. The conformal
scalar-curvature law and $R_{g_a}(a)=0$ give
$\Delta_{g_a} u_a(a)=R_g(a)/6$. Fix
$0<\varrho<\min(\operatorname{inj}_g(M),\varrho_0)/4$.
Let $\chi_\varrho$ be a smooth truncation equal to $r$ for
$r\le\varrho$, equal to $2\varrho$ for $r\ge2\varrho$, and between
these values on the intervening annulus. Define
\begin{equation}
\hat{\delta}_{a, \lambda}(x):=\log\left(\frac{2\lambda}{1+\lambda^2\chi_{\varrho}^2(d_{g_a}(x, a))}\right).
\end{equation}
For $a\in M$ and $\lambda>0$, the projected bubble
$\varphi_{a,\lambda}$ is the unique solution of
\begin{equation}\label{eq:projbubble}
\begin{cases}
P_g\varphi_{a,\lambda}+\dfrac{16\pi^2}{\Vol_g(M)}
=16\pi^2\dfrac{e^{4(\hat\delta_{a,\lambda}+u_a)}}
{\int_Me^{4(\hat\delta_{a,\lambda}+u_a)}\,dV_g}
&\text{on }M,\\[2mm]
\displaystyle\int_M\varphi_{a,\lambda}\,dV_g=0.
\end{cases}
\end{equation}
The parameter derivatives of $\varphi_{a,\lambda}$ also have zero mean.
The volume-normalized Green function is the unique solution of
\begin{equation}\label{eq:defG4}
\begin{cases}
P_gG(a,\cdot)+\dfrac{16\pi^2}{\Vol_g(M)}=16\pi^2\delta_a,
&\text{on }M,\\[2mm]
\displaystyle\int_MG(a,x)\,dV_g(x)=0.
\end{cases}
\end{equation}
Self-adjointness and \eqref{eq:defG4} give the representation formula
\begin{equation}\label{eq:G4integral}
u(x)-\overline u=\frac{1}{16\pi^2}\int_MG(x,y)P_gu(y)\,dV_g(y),
\qquad u\in C^4(M).
\end{equation}
The kernel $G$ is symmetric and has a logarithmic singularity. We write
\begin{equation}\label{eq:decompG4}
 G(a,x)=\log \left(\frac{1}{\chi_{\varrho}^2(d_{{g}_a}(a, x))}\right)+H(a, x),
\end{equation}
where this equation defines $H$ using the center-dependent metric.
\begin{lem}[Regular Green kernel and the diagonal two-jet]
\label{lem:green-diagonal-jets}
Choose a symmetric cutoff equal to one near the diagonal and write
$G(x,y)=-2\log d_g(x,y)+B_g(x,y)$ there.
The regular kernel $B_g$ is jointly $C^{3,\theta}$ for every
$\theta<1$. The center-dependent $H$ in \eqref{eq:decompG4} is
jointly $C^2$ near the diagonal and satisfies
\begin{equation}\label{eq:diagonal-H-two-jet}
 \begin{split}
 H(a,a)&=B_g(a,a),\\
 D_2H(a,a)&=D_2B_g(a,a),\\
 D_2^2H(a,a)&=D_2^2B_g(a,a)+\tfrac23\nabla^2u_a(a).
 \end{split}
\end{equation}
The Hessians are taken with the first variable fixed.
\end{lem}
\begin{pf}
With the normalization $G=16\pi^2G_{\rm WZ}$,
\cite[Lemma~A.1]{zw} gives $B_g\in W^{4,p}(M\times M)$ for every
$1<p<\infty$. A common symmetric distance cutoff alters the regular
part by a smooth function away from the diagonal. Morrey embedding
on the eight-dimensional product, with $p>8/(1-\theta)$, gives
$B_g\in C^{3,\theta}$.

In $g$-normal coordinates $x=\exp_a^g\xi$, put
$h_a=\nabla^2u_a(a)$. Then
$u_a(x)=\frac12h_a(\xi,\xi)+O(|\xi|^3)$.
The energy of the $g$-radial segment, computed with $g_a$, is
\[
 |\xi|^2\int_0^1e^{2u_a(\exp_a^g(t\xi))}\,dt
 =|\xi|^2\{1+\tfrac13h_a(\xi,\xi)+O(|\xi|^3)\}.
\]
The $g_a$ geodesic with the same endpoints differs from this
segment by $O(|\xi|^3)$ in the $C^1([0,1])$ norm: the change
of connection is $O(|\xi|)$ and the velocities have size
$O(|\xi|)$. The first variation of the $g$ energy vanishes,
so substituting that change of path alters the displayed energy
by $O(|\xi|^6)$. Smooth dependence of the two-point geodesic
problem gives these Taylor bounds with derivatives through order
two in $\xi$ and in the center. Consequently
\[
 2\log\frac{d_{g_a}(a,x)}{d_g(a,x)}
       =\tfrac13h_a(\xi,\xi)+O(|\xi|^3).
\]
The differentiated error has order $O(|\xi|^{3-j})$ for $j\le2$.
Since $H-B_g$ equals this logarithmic ratio near the diagonal,
it extends jointly as a $C^2$ function with precisely the
jets in \eqref{eq:diagonal-H-two-jet}.
\end{pf}
Taking the trace in \eqref{eq:diagonal-H-two-jet} and using
$\Delta_g u_a(a)=R_g(a)/6$ gives
$\Delta_{g,x}H(a,x)|_{x=a}=\Delta_{g,x}B_g(a,x)|_{x=a}+R_g(a)/9$.
Thus \eqref{eq:limitfs} and \eqref{eq:defindexa} are independent of
the choice of conformal normal metric and distance cutoff.
Symmetry of $B_g$ gives $D[H(a,a)]=2D_2H(a,a)$. Differentiating
\eqref{eq:limitfs} and using \eqref{eq:partiallimit} therefore gives

\begin{equation}\label{eq:relationderivative}
\frac{\partial \mathcal{F}_K(a_1, \cdots, a_m)}{\partial a_i}=\frac{\nabla_g\mathcal{F}^{A}_i(a_i)}{\mathcal{F}^{A}_i(a_i)}, \;\;\;i=1, \cdots, m.
\end{equation}
For comparison with the curvature-normalized equation, let $G_Q$ solve
$P_{g,x}G_Q(a,x)=16\pi^2\delta_a-2Q_g/m$ with
$\int_M Q_g(x)G_Q(a,x)\,dV_g(x)=0$. Then
\begin{equation}\label{eq:green-gauge-change}
 G_Q(a,x)=G(a,x)+\frac{f_g(a)+f_g(x)}m+C_g,\qquad
 C_g=-\frac{1}{m\kappa}\int_M Q_g f_g\,dV_g.
\end{equation}
Indeed \eqref{eq:fg} gives the required equation, and
\eqref{eq:G4integral} gives
$\int_MG(a,x)Q_g(x)\,dV_g(x)=-8\pi^2 f_g(a)$,
which verifies the normalization. Use the same singular subtraction
in the two kernels. Replacing $(G,K)$ by $(G_Q,h)$ in
\eqref{eq:limitfs} then adds the constant $2m^2C_g$ to the
interaction. In \eqref{eq:partiallimit} it multiplies every local
density by the same positive number
$\exp(4mC_g+4m^{-1}\sum_j f_g(a_j))$, independent of $x$.
Thus the critical configurations, their indices and the signs in
\eqref{eq:defindexa} agree between these two gauges when the core
density is defined by \eqref{eq:partiallimit}.

\begin{lem}[Separation of critical configurations]
\label{eq:critical-configurations-compact}
For $m\ge2$ there is a number $\eta_K>0$ such that every
$A=(a_1,\ldots,a_m)\in\Crit(\mathcal F_K)$ satisfies
\begin{equation}
 \min_{i\ne j}d_g(a_i,a_j)\geq\eta_K.
\end{equation}
For $m=1$ there is no separation condition. For all $m\ge1$, $\Crit(\mathcal F_K)$ is compact in
$\mathcal C_m(M)$; if $\mathcal F_K$ is Morse, this set is finite.
\end{lem}
\begin{pf}
For a colliding critical sequence take the smallest pair distance $r_n\to0$.
After extraction all pair distances divided by $r_n$ have limits.
The equivalence class $I$ of a closest pair for the relation of bounded
ratio has at least two elements. In normal coordinates at one member,
rescaling by $r_n$ gives distinct limits $x_i$, $i\in I$. Multiply the
critical equations by $r_n$. By \eqref{eq:decompG4} the smooth terms
and the interactions outside $I$ disappear, giving
$\sum_{j\in I\setminus\{i\}}(x_i-x_j)/|x_i-x_j|^2=0$.
Pairing with $x_i$ and summing counts each unordered pair once, hence
$0=\binom{|I|}{2}$. This proves separation. The critical set is closed
on the compact separated quotient (on $M$ if $m=1$), and finite in
the Morse case.
\end{pf}
\begin{lem}[Uniform reduced configurations for varying densities]
\label{lem:uniform-reduced-configurations}
Assume $(ND)$. There are $\eta>0$, a positive $C^2$ neighborhood
$\mathcal U$ of $K$, disjoint quotient-coordinate balls
$B_1,\ldots,B_N$ about the points
$A_1,\ldots,A_N$ of $\Crit(\mathcal F_K)$, and $c,C>0$ such that
for every $K'\in\mathcal U$:
\begin{enumerate}[label=\textup{\roman*)},leftmargin=2em]
\item every critical configuration of $\mathcal F_{K'}$ lies in
$\mathcal C_m^{\eta}:=\{A\in\mathcal C_m(M):d_g(a_i,a_j)\ge\eta
\ \text{for all }i\ne j\}$;
\item each $B_j$ contains exactly one such point $A_j(K')$ and
there are no others;
\item on $\mathcal C_m^{\eta}\setminus\bigcup_jB_j$,
$|\nabla\mathcal F_{K'}|\ge c$; at the critical points the Hessian
inverses have norm at most $C$ and their Morse indices equal those
at $A_j$;
\item $d(A_j(K'),A_j)\le C\|\log K'-\log K\|_{C^1}$ and
$\mathcal L_{K'}(A_j(K'))\to\mathcal L_K(A_j)$ as $K'\to K$
in $C^2$. In particular these values have the same signs and a
common positive lower bound in absolute value.
\end{enumerate}
As $K'\to K$ in $C^2$, $\mathcal F_{K'}\to\mathcal F_K$ in $C^2$
on $\mathcal C_m^\eta$. For $m=1$ this set is $M$.
\end{lem}
\begin{pf}
The cluster argument gives uniform separation, since the rescaled
density gradients tend uniformly to zero for $\log K'$ bounded in $C^1$.
On the separated set \eqref{eq:limitfs} gives
\[
  \mathcal F_{K'}(A)-\mathcal F_K(A)=\sum_i\log(K'/K)(a_i).
\] The implicit function theorem at the finitely many
zeros of $D\mathcal F_K$ gives the asserted displacement, uniform
Hessian inverse and constant inertia. On the complement of their
coordinate balls $|D\mathcal F_K|$ has a positive minimum.
Finally \eqref{eq:defindexa} and Lemma~\ref{lem:green-diagonal-jets}
give continuity of $\mathcal L_{K'}(A)$ in $(K',A)$ for the $C^2$
topology. Since $\mathcal L_K(A_j)\ne0$ at every $A_j$, their signs
persist.
\end{pf}

Define
\begin{equation}
l_K(A):=\sum_{i=1}^m\left(\frac{\Delta_{g_{a_i}} \mathcal{F}^{A}_i(a_i)}{\sqrt{\mathcal{F}^{A}_i(a_i)}}-\frac{2}{3}R_g(a_i)\sqrt{\mathcal{F}^{A}_i(a_i)}\right),
\end{equation}
and use the identity
\begin{equation}\label{eq:la}
 l_K(A)=4\mathcal L_K(A)
   +\frac34\sum_i\sqrt{\mathcal F_i^A(a_i)}
                      |D\log\mathcal F_i^A(a_i)|^2.
\end{equation}
Indeed $\Delta(f^{1/4})/f^{1/4}
=\frac14\Delta f/f-\frac3{16}|D\log f|^2$ and
$g_{a_i}=g$ to first order at $a_i$. By
\eqref{eq:relationderivative}, $l_K=4\mathcal L_K$ on
$\Crit(\mathcal F_K)$.
For $\ell\ge2$, the top stratum of $B_\ell(M)$ is connected,
and its complement $B_{\ell-1}(M)$ has codimension five.
In a compatible triangulation every codimension-one face meets two
top simplices. The coefficients of a mod-two top cycle must agree
across these faces, hence throughout the connected top stratum.
The sum of all top simplices is therefore a cycle and generates
\eqref{eq:barycenter-top-class}; compare \cite[proof of Lemma~3.7]{dm}.
For $\ell\ge1$ put $A_{\ell,0}=B_\ell(M)$. For $\bar m\ge1$ let
$A_{\ell,\bar m}=B_\ell(M)*S^{\bar m-1}$. This join is the quotient
of $B_\ell(M)\times\overline B^{\bar m}$ obtained by collapsing each
$B_\ell(M)\times\{z\}$ to a point for $z\in\partial B^{\bar m}$
\cite{dm}. The suspension isomorphism gives
\begin{equation}\label{eq:relationbary}
 \widetilde H_q(A_{\ell,\bar m})
 \simeq \widetilde H_{q-\bar m}(B_\ell(M)),
 \qquad q\in\mathbb Z,
\end{equation}
with zero in negative degrees.
For $m\ge2$, Kallel--Karoui \cite[Corollary~1.4(a)]{kk} give
\begin{equation}\label{eq:barycenter-euler-formula}
 1-\chi(B_{m-1}(M))
 =\frac1{(m-1)!}\prod_{j=1}^{m-1}(j-\chi(M))=d_m^-.
\end{equation}
Together with \eqref{eq:relationbary}, it gives
$-\widetilde\chi(A_{m-1,\bar m})=(-1)^{\bar m}d_m^-$.
\section{Neighborhood at infinity and Lucia deformation}\label{eq:ninfty}
On the mean-zero space write
\begin{equation}\label{eq:Jt-I}
 J_t(u)=\|u\|^2-tI(u),\qquad
 I(u):=\kappa\log\int_MKe^{4u}\,dV_g
       -2\sum_{r=1}^{\bar m}\mu_r(u^r)^2 .
\end{equation}
Here $\rho_t=t\kappa$. The negative spectral term in $I$ enters the
exact change of density below. Lucia's deformation alternative uses
critical points at nearby parameters \cite[Proposition~1.1]{lu07}.
For our local blocks, Lemma~\ref{eq:localized-lucia} constructs the
field on a closed complement, with the quantitative descent and
finite stopping used in Sections~\ref{eq:topsublevel} and~\ref{eq:morseleminf}.

\begin{df}
Under $(ND)$ fix the decreasing field of Propositions
\ref{eq:conspseudograd} and~\ref{eq:global-handle-filtration}.
A \emph{critical point at infinity} is an equivalence class of
unbounded forward trajectories of finite limiting energy whose
tails remain in the natural neighborhood at infinity. Two such
trajectories are equivalent when their compactified reduced
coordinates have the same limit \cite{ccm,abl}.
\end{df}
\noindent
Choose $0<2\eta<\varrho$ and, for $m\ge2$, take $8\overline C\eta<\eta_K$ from
Lemma~\ref{eq:critical-configurations-compact}. On the compact set
$d_g(a_i,a_k)\ge4\overline C\eta$ choose $\Lambda_{\rm bal}>2$
strictly larger than four times the maximum of
$(\mathcal F_i^A(a_i)/\mathcal F_k^A(a_k))^{1/4}$ over all $i,k$.
This choice has a margin for nearby densities. For $m=1$ take any $\Lambda_{\rm bal}>2$. For small $\epsilon>0$ set
\begin{equation}\label{eq:natural-neighborhood}
\begin{split}
V(m,\epsilon,\eta):=\bigg\{u\in\mathring W^{2,2}(M):
&\ \|\nabla^P J(u)\|<\epsilon,\quad
\exists\ a_1,\ldots,a_m\in M,\ \lambda_i>\epsilon^{-1},\\
&\left\|u-\sum_{i=1}^m\varphi_{a_i,\lambda_i}\right\|<\epsilon,
\quad \frac2{\Lambda_{\rm bal}}<\frac{\lambda_i}{\lambda_j}<\frac{\Lambda_{\rm bal}}2,\\
&d_g(a_i,a_j)>4\overline C\eta\quad(i\ne j)\bigg\}.
\end{split}
\end{equation}
Here $\overline C$ is the constant in \eqref{eq:proua}.  The number
$\epsilon$ in \eqref{eq:natural-neighborhood} is independent of the
scale parameters.  Exact-sequence entry is tested in this family. Local reductions and
exit pairs use the enlarged open tube defined in Section~\ref{eq:findim}.

\emph{Blow-up input.} For smooth solutions of
\begin{equation}\label{low:eq:WZ-equation}
 P_g\eta_j+2b_j=2h_je^{4\eta_j},
 \quad b_j\to b_*\text{ in }C^1,
 \quad h_j\to h_*>0\text{ in }C^2,
\end{equation}
assume that the total mass has fixed positive lower and upper bounds:
\[
 0<c\le\int_Mh_je^{4\eta_j}\dd V_g
       =\int_Mb_j\dd V_g\le C.
\]
If $\norm{\eta_j}_{C^0}\to\infty$, then, after passage to a subsequence, there are $n\in\mathbb N^*$ distinct points $p_1,\ldots,p_n$ and local maxima $a_{i,j}\to p_i$ with $\eta_j(a_{i,j})\to+\infty$. The total mass tends to $8\pi^2n$, and $\eta_j-\av{\eta_j}$ converges in $C^4_{\mathrm{loc}}(M\setminus\{p_1,\ldots,p_n\})$. With
\[
 \epsilon_{i,j}=e^{-\eta_j(a_{i,j})},\qquad
 c_{i,j}=\frac{\sqrt{h_j(a_{i,j})}}{4\sqrt3},\qquad
 U_{i,j}(x)=-\log\left(\epsilon_{i,j}+
                \frac{c_{i,j}d_g(a_{i,j},x)^2}{\epsilon_{i,j}}\right),
\]
for each fixed $\alpha\in(0,1)$ there is a fixed $\delta>0$ such that
\begin{equation}\label{low:eq:WZ-profile}
 |\eta_j(x)-U_{i,j}(x)|\le C d_g(a_{i,j},x)^\alpha
 \quad\text{on }B(a_{i,j},\delta).
\end{equation}
This is the concentration theorem of Druet--Robert \cite{dr} with
the profile estimate of Weinstein--Zhang \cite[equation (1.6)]{zw}.

\emph{Normalization of exact solutions.}
More generally, replace $\kappa$ in $I$ by a geometric parameter $\rho>0$.
At an exact critical point of $\|u\|^2-t(\rho\log Z+2\|\Pi_-u\|^2)$
write $Z=\int_MKe^{4u}\,dV_g$, $d\nu_u=Ke^{4u}dV_g/Z$ and $z=\Pi_-u$.
Testing the Euler equation on $v_r$ gives
\[
 (2t-1)\mu_r(u,v_r)_{L^2}=2t\rho\int_M v_r\,d\nu_u .
\]
Thus $z$ is bounded in every $C^q$ norm for $t,\rho$ in compact
subsets of $(1/2,\infty)$ and $(0,\infty)$, respectively. Set
\begin{equation}\label{low:eq:exact-change}
 v=u-2(1-t)z,\quad \widetilde K=Ke^{8(1-t)z},\quad
 \eta=v-\tfrac14\log Z.
\end{equation}
The Euler equation becomes \eqref{low:eq:WZ-equation} with
$b=t\rho/\Vol_g(M)$ and $h=t\rho\widetilde K$, and
\begin{equation}\label{low:eq:normalized-mass}
 \int_Mhe^{4\eta}\,dV_g=t\rho,\qquad
 d\nu_u=(t\rho)^{-1}he^{4\eta}\,dV_g .
\end{equation}
Adams' inequality and elliptic regularity give smoothness for smooth
data. Along any sequence with $t,\rho$ in the indicated compact sets
and $K$ convergent in $C^2$ to a positive density, the coefficients
have the convergences required above after extraction. A uniform
$C^0$ bound on $\eta$ bounds $P_gv$ in $L^2$, hence $v$ in $H^4$ by
the mean-zero inverse. Thus $\|u_j\|\to\infty$ forces bubbling and
quantization of the limiting $t_j\rho_j$.

\begin{pro}[Qualitative profile for the exact reinforced family]
\label{eq:escape}
Let $t_j\to1$, $t_j>1/2$, and $DJ_{t_j}(u_j)=0$ on the
mean-zero space. A nonprecompact sequence has, after extraction,
distinct limiting centers $a_{i,j}\to a_i$ and comparable scales
$\lambda_{i,j}\to\infty$ such that
\begin{equation}\label{eq:nearby-family-profile}
 \left\|u_j-\sum_{i=1}^m\varphi_{a_{i,j},\lambda_{i,j}}\right\|
       =o(1),\qquad \|\nabla^P J(u_j)\|=o(1).
\end{equation}
For each fixed $\alpha\in(0,1)$,
\begin{equation}
 |1-t_j|=O(\lambda_{1,j}^{-\alpha}),\qquad J_{t_j}(u_j)=O(1),
 \qquad |1-t_j|\,|I(u_j)|=o(1).
\end{equation}
In particular $J(u_j)-J_{t_j}(u_j)\to0$. The separation and scale-ratio bounds here pertain to the extracted subsequence.
Corollary~\ref{cor:exact-terminal-entry} gives the fixed entry bounds.
\end{pro}
\begin{pf}
A bounded exact sequence is precompact since $2u_j=t_j\nabla^PI(u_j)$
and $\nabla^PI$ is compact on bounded sets by Lemma~\ref{low:lem:compact-gradient}.
Apply \eqref{low:eq:exact-change} with $\rho=\kappa$ on a subsequence
with divergent norm. Quantization and $t_j\to1$ give $m$ points.
At the boundary of each fixed small bubble ball, exterior convergence
and \eqref{low:eq:WZ-profile} yield
\begin{equation}\label{low:eq:height-balance}
 \av{\eta_j}=\log\epsilon_{i,j}+O(1).
\end{equation}
Thus the $\epsilon_{i,j}$ are comparable. Set
$M_j=-\log\epsilon_{1,j}$ and $\lambda_{i,j}=\sqrt{c_{i,j}}/\epsilon_{i,j}$.
The numbers $c_{i,j}$ stay in a compact subset of $(0,\infty)$.
Weinstein--Zhang \cite[Remark~4.1]{zw} and
\eqref{low:eq:normalized-mass} give
$|1-t_j|\le C_\alpha e^{-\alpha M_j}$, for each $\alpha\in(0,1)$.

Denote the probability source in
\eqref{eq:bubble-green-representation} by $d\mu_{i,j}=q_{i,j}dV_g$.
On a fixed small ball about $a_{i,j}$ the profile estimate,
$h_j(x)-h_j(a_{i,j})=O(r)$, and
$d_{g_{a_{i,j}}}(a_{i,j},x)/d_g(a_{i,j},x)=1+O(r^2)$ give
\begin{equation}\label{eq:profile-source-error}
 \left|h_je^{4\eta_j}-8\pi^2q_{i,j}\right|
 \le C r^\alpha\epsilon_{i,j}^{-4}
           (1+c r^2/\epsilon_{i,j}^2)^{-4}
       +C\epsilon_{i,j}^{4}\epsilon_{i,j}^{-4}
           (1+c r^2/\epsilon_{i,j}^2)^{-4}.
\end{equation}
Here the second term accounts for source normalization. Indeed its
normalizing integral is $8\pi^2/3+O(\lambda_{i,j}^{-4})$ by
Lemma~\ref{eq:intbubbleest}, and $48c_{i,j}^2=h_j(a_{i,j})$.
The factors $e^{4u_{a_{i,j}}}=1+O(r^2)$ are included in the first
term. Choose $p>1$ so close to one that
$\beta=\alpha-4+4/p>0$. Taking the $L^p$ norm and changing variables
$r=\epsilon_{i,j}s$ bounds the first term by $C\epsilon_{i,j}^\beta$;
the radial integral converges because $p(8-\alpha)>4$.
The second term has $L^p$ norm $O(\epsilon_{i,j}^{4/p})$.
Sources of the other bubbles are $O(\lambda_{1,j}^{-4})$ on this
ball. On the complement of all the balls, exterior convergence and
\eqref{low:eq:height-balance} give $h_je^{4\eta_j}=O(e^{-4M_j})$;
all bubble sources have the same bound. Hence
\[
 \left\|h_je^{4\eta_j}-8\pi^2\sum_iq_{i,j}\right\|_{L^p}
       \le C\epsilon_{1,j}^{\beta}.
\]
The mean-zero function
$w_j=v_j-\sum_i\varphi_{a_{i,j},\lambda_{i,j}}$ satisfies
\[
 P_gw_j=2\left(h_je^{4\eta_j}-8\pi^2\sum_iq_{i,j}\right)
            +\frac{2(1-t_j)\kappa}{\Vol_g(M)}.
\]
The right-hand side has integral zero. The elliptic estimate for
the inverse on mean-zero functions and
$W^{4,p}(M)\hookrightarrow W^{2,2}(M)$, $p>1$, imply
$\|w_j\|\le C\epsilon_{1,j}^{\beta}$. The bounded negative
component $z_j$ satisfies
$u_j-v_j=2(1-t_j)z_j=O(\epsilon_{1,j}^\alpha)$ in this norm.
This proves the first assertion of \eqref{eq:nearby-family-profile}.

Since $\bar v_j=0$, \eqref{low:eq:height-balance} gives
$\log Z(u_j)=4M_j+O(1)$. On the $i$th ball the profile differs from
$M_j-\log(1+c_{i,j}r^2/\epsilon_{i,j}^2)$ by $O(1)$.
Its logarithmic term has bounded $\nu_{u_j}$ integral, since
$\int_0^\infty s^3\log(1+Cs^2)(1+cs^2)^{-4}\,ds<\infty$.
The exterior has mass $O(e^{-4M_j})$ and $\eta_j=-M_j+O(1)$ there.
Consequently $\int\eta_j\,d\nu_{u_j}=M_j+O(1)$ and
$\int u_j\,d\nu_{u_j}=2M_j+O(1)$.
Testing the critical equation on $u_j$ gives
\[
 J_{t_j}(u_j)=t_j\kappa\bigl(2\textstyle\int u_j\,d\nu_{u_j}
                                      -\log Z(u_j)\bigr)=O(1).
\]
Now $I(u_j)=4\kappa M_j+O(1)$ and $\|u_j\|=O(\sqrt{M_j})$.
The parameter rate proves the energy transfer and, since
$\nabla^P J(u_j)=2(1-t_j^{-1})u_j$, the gradient estimate.

There is also a direct location equation for these exact solutions.
Write $A_j=(a_{1,j},\ldots,a_{m,j})$ for the peak locations.
In the notation of \cite[equation (1.7)]{zw}, the Green and regular
kernels are $G/(16\pi^2)$ and $B_g/(16\pi^2)$, respectively.
The background potential $\phi_j$ vanishes because $b_j$ is spatially
constant and $G$ has zero volume mean. Moreover
$D\log h_j=D\log K+8(1-t_j)Dz_j$, with $Dz_j$ uniformly bounded.
Using symmetry of $G$ and the diagonal gradient in
\eqref{eq:diagonal-H-two-jet}, the left side of that estimate becomes
$|D_{a_i}\mathcal F_K(A_j)+8(1-t_j)Dz_j(a_{i,j})|$.
Consequently, for fixed $0<\tau<1$,
\begin{equation}\label{eq:direct-peak-location}
 |D\mathcal F_K(A_j)|\le
 C_\tau\bigl(\lambda_{1,j}^{-\tau/2}+|1-t_j|\bigr)\longrightarrow0 .
\end{equation}
For the geometric family $h_j=\rho_j K$, so the term involving
$Dz_j$ is absent. The canonical centers have the same limits by
Proposition~\ref{eq:canonical-parametrization}. Thus the limiting
configuration is critical independently of any differentiated
stationary reduction.
\end{pf}

\begin{cor}[Exact entry and the signed scale equation]
\label{cor:exact-terminal-entry}
Every sequence of exact critical points of $J_{t_j}$ with
$t_j\to1$ and $\|u_j\|\to\infty$ enters, after extraction, the logarithmic mass-balanced tube used in
Proposition~\ref{prop:stationary-mass-reduction}. Its centers tend to $A\in\Crit(\mathcal F_K)$ and
\begin{equation}\label{eq:exact-Lucia-rate}
 t_j-1=\frac{l_K(A)}{8m\Lambda_j^2}+o(\Lambda_j^{-2}).
\end{equation}
Under $(ND)$ the exact sequences with $t_j<1$ therefore enter the
inner end blocks belonging to $\mathcal F_\infty$.
The same conclusions, with $t_j-1$ replaced by
$\rho_j/\kappa-1$, hold for the geometric family.
At the wall, $(ND)_0$ gives a compact solution set and a uniform
a priori bound for all positive densities sufficiently close to $K$
in $C^4$.
\end{cor}
\begin{pf}
Fix $1/2<\sigma<\alpha<1$ and then $p>1$ so close to
one that $\alpha-4+4/p>\sigma$. The exact source difference in
\eqref{eq:profile-source-error}, inverted on mean-zero functions,
gives
\[
 \left\|u-\sum_i\varphi_{a_i,\lambda_i}\right\|
       =O(\lambda_{\min}^{-\sigma}).
\]
For the geometric family take $t=1$, $\rho=\rho_j$ and $h_j=\rho_jK_j$.
Remark~4.1 of \cite{zw} gives $|\rho_j-\kappa|=O(\lambda_{\min}^{-\alpha})$.
At an exact solution $\rho_j\nabla^P\log Z_j=2(u_j-2\Pi_-u_j)$,
where $Z_j(u)=\int_M K_je^{4u}\,dV_g$. Thus the resonant gradient
for the same density $K_j$ is $O(|\rho_j-\kappa|\sqrt{M_j})=o(1)$.
This also covers $K_j\to K$ in $C^4$; the mass tests below are made
with $K_j$ at stage $j$.
First use a chart with separation and ratio bounds taken from the
extracted profile, with strict margins. The parametrization and mass
test of Section~\ref{eq:findim} apply with these provisional constants.
The local lower Lipschitz bound of
Proposition~\ref{eq:canonical-parametrization} gives
\begin{equation}\label{eq:exact-family-small-parameters}
 \sum_i\sqrt{\log\lambda_i}|\alpha_i-1|
    +|\beta|+\|w\|=O(\lambda_{\min}^{-\sigma}).
\end{equation}
Consequently $|\alpha_i-1|\log\lambda_i\to0$.
For mass balance apply the scale tests in Lemma~\ref{eq:tauiest}
with the actual quantities $\|\nabla J(u_j)\|$, $\|w_j\|$,
$|\alpha_j-1|$ and $\lambda_{\min,j}^{-1}$, all tending to zero.
They give $p_i^0\to1/m$ and $r_i\to0$. By
\eqref{eq:leading-core-masses},
$\gamma_i^0=(\pi^2/6)\lambda_i^4\mathcal F_i^A(a_i)(1+o(1))$,
with the density at that stage. Hence
\[
 \frac{\lambda_i}{\lambda_k}
 =\left(\frac{\mathcal F_k^A(a_k)}{\mathcal F_i^A(a_i)}\right)^{1/4}
 (1+o(1)).
\]
The peak equation \eqref{eq:direct-peak-location} places the limit in
$\Crit(\mathcal F_K)$. Thus the canonical centers and scales satisfy
the fixed bounds of \eqref{eq:natural-neighborhood}. Replacing the
canonical amplitudes by one costs $o(1)$ in norm by
\eqref{eq:exact-family-small-parameters} and
$\|\varphi_i\|=O(\sqrt{\log\lambda_i})$.
Moreover the weak profile rate and scale comparability give
$|t_j-1|\le\Lambda_j^{-1/4}$ eventually; the same holds for
$|\rho_j/\kappa-1|$ in the geometric family. This is the preliminary
parameter region of Proposition~\ref{prop:stationary-mass-reduction}.
For a reinforced solution write $z_j=\Pi_-u_j$ and use
\eqref{low:eq:exact-change}. The resulting $v_j$ is an exact geometric
solution with parameter $t_j\kappa$ and density
$K'_j=K e^{8(1-t_j)z_j}$. The bounded negative moments give
$K'_j\to K$ in $C^4$. Proposition~\ref{prop:exact-family-fiber-comparison}
shows that $(u_j,K)$ and $(v_j,K'_j)$ have exactly the same centers,
scales and leading log masses. For a geometric sequence take its
given density $K'_j$ and solution directly. In both cases the exact
point is stationary in the fast variables for this geometric problem.
By uniqueness in Proposition~\ref{prop:stationary-mass-reduction} it
lies on the geometric stationary graph. Set $\mu_j=t_j-1$ or
$\mu_j=\rho_j/\kappa-1$, respectively. Holding $K'_j$ fixed in
\eqref{eq:coarse-stationary-scale} and using
$D\mathcal F_{K'_j}(A_j)\to0$ and $l_{K'_j}(A_j)\to l_K(A)$ gives
\[
 0=-4\kappa\mu_j+4\pi^2\Lambda_j^{-2}l_K(A)
       +o(|\mu_j|+\Lambda_j^{-2}).
\]
The scale equation first gives $|\mu|=O(\Lambda^{-2})$ by absorption;
substitution gives \eqref{eq:exact-Lucia-rate}, since
$\kappa=8\pi^2m$. Formula \eqref{eq:la} identifies the sign
at the limiting critical configuration.

At $\mu=0$ an unbounded exact sequence would have
$0=l_K(A)+o(1)=4\mathcal L_K(A)+o(1)$, contradicting $(ND)_0$.
This proves boundedness in the Hilbert norm. Adams' inequality,
the mean-zero elliptic inverse and bootstrapping give uniform
higher regularity and compactness in $C^{4,\vartheta}$,
$0<\vartheta<1$. Failure of a common bound on a $C^4$ neighborhood would give
$K_j\to K$ in $C^4$ and unbounded solutions. The same estimates
give a limiting $A\in\Crit(\mathcal F_K)$ with $\mathcal L_K(A)=0$.
The contradiction and the elliptic estimates apply in particular to
the $C^r$ densities, $r\ge6$, used below. \end{pf}

\begin{lem}[Angle field and finite residence in a closed complement]
\label{eq:localized-lucia}
Let $H$ be a Hilbert space, let $I\in C^2(H,\R)$ have compact
gradient on bounded sets, and set $J_t(u)=\|u\|^2-tI(u)$,
$J=J_1$. Fix $0<\delta<1$ and a closed subset
$\mathcal K\subset\{a\le J\le b\}$. Assume
\begin{equation}\label{eq:angle-exclusion}
 \mathcal K\cap\bigcup_{t\in[1-\delta,1]}\Crit(J_t)=\varnothing.
\end{equation}
There is a bounded locally Lipschitz field $V$ on $H$, independent of
$\mathcal K$, such that
\begin{equation}\label{eq:angle-control}
 DJ[V]\le0,\qquad DI[V]\le\delta^{-1}(-DJ[V]),\qquad
 DJ[V]<0\quad\hbox{on }\mathcal K.
\end{equation}
For every $R<\infty$, $-DJ[V]$ has a positive lower bound on
$\mathcal K\cap\{\|u\|\le R\}$ if that set is nonempty.
No forward trajectory can remain in $\mathcal K$ for all positive
time.
\end{lem}
\begin{pf}
Choose a smooth $\omega:[0,\infty)\to[0,1]$ which is zero on
$[0,\delta]$, positive on $(\delta,\infty)$, and one on
$[2\delta,\infty)$. Write $X=\nabla J(u)$, $Y=\nabla I(u)$,
$x=\|X\|$, $y=\|Y\|$, and define
\[
 Z=-\omega(x/y)X-yX-xY,\qquad V=\frac{Z}{1+\|Z\|}.
\]
When $y=0$, define $Z=-X$, including $Z=0$ at $X=Y=0$.
This convention is continuous. The only quotient derivatives occur
where $\delta\le x/y\le2\delta$; there, the derivatives of
$\omega(x/y)X$ with respect to both vectors are bounded by constants
depending on $\omega,\delta$. Near the origin this term is homogeneous
of degree one and Lipschitz. The other two terms are locally
Lipschitz. Thus $V$ is locally Lipschitz and $\|V\|\le1$.
Direct calculation gives
\begin{align*}
 -\langle X,Z\rangle&=\omega x^2+x(xy+\langle X,Y\rangle)\ge0,\\
 \langle Y,Z\rangle&\le\omega xy
                  \le\delta^{-1}(-\langle X,Z\rangle).
\end{align*}
For the last inequality, $\omega>0$ implies $x>\delta y$; when
$\omega=0$ its left upper bound is zero. The first expression vanishes
exactly when $X=-cY$ for some $c\in[0,\delta]$ (with the evident
interpretation when $Y=0$). Since $X=2u-Y$, this is
$\nabla J_{1-c}(u)=0$. Division by $1+\|Z\|$ proves
\eqref{eq:angle-control} and strictness on $\mathcal K$.

Suppose that $u_j\in\mathcal K$, $\|u_j\|\le R$, and
$-DJ(u_j)[V(u_j)]\to0$. Compactness gives, after extraction,
$Y_j\to Y$ and $x_j\to x$. Both nonnegative terms in the first
display tend to zero, since $Z_j$ is bounded. If $x=0$, then
$X_j\to0$. If $x>0$ and $Y=0$, then $\omega(x_j/y_j)\to1$,
a contradiction. If $x>0$ and $Y\ne0$, equality in the limiting
Cauchy--Schwarz inequality gives
$X_j\to-xY/\|Y\|$; this also follows by expanding the squared norm
of $X_j/x_j+Y_j/y_j$. Consequently $u_j=(X_j+Y_j)/2$ converges
strongly to a point of $\mathcal K$ where the descent expression
vanishes. This contradicts \eqref{eq:angle-exclusion}.

Bounded speed gives a global forward flow: at any finite maximal
time the trajectory is Cauchy, and local existence at its Hilbert
limit extends it. If a trajectory stays in $\mathcal K$, then
\[
 I(u(t))\le I(u(0))+\delta^{-1}(J(u(0))-J(u(t)))
             \le I(u(0))+\delta^{-1}(b-a).
\]
Hence $\|u(t)\|^2=J(u(t))+I(u(t))$ remains bounded by a number
depending on its starting point. The lower bound just proved would
make $J(u(t))$ decrease at a fixed positive rate, contradicting
$J(u(t))\ge a$. This proves finite residence.
\end{pf}

At a transverse first hit, the scalar face function decreases at a
rate bounded away from zero locally. Continuous dependence gives
continuity of the hitting time, including time zero on the face;
before a neighborhood of the hit the compact orbit segment is
disjoint from the closed target. We apply this observation to the
level and block faces below.

\section{Finite-dimensional reduction}\label{eq:findim}

\begin{pro}[Canonical parametrization]\label{eq:canonical-parametrization}
For $0<2\eta<\varrho$ there exists $\epsilon_0(\eta)>0$ such that, for
$0<\epsilon\leq\epsilon_0$ and $u\in V(m,\epsilon,\eta)$, the
minimization problem
\begin{equation}\label{eq:mini}
 \min_{(\bar\alpha,A,\bar\lambda,\bar\beta)}
 \left\|u-\overline u-\sum_{i=1}^m\alpha_i
 \varphi_{a_i,\lambda_i}-\sum_{r=1}^{\bar m}\beta_rv_r\right\|
\end{equation}
has a unique solution up to permutation.  The parameters range in a
fixed chart in which the points are $2\overline C\eta$-separated, the
scales are $\Lambda_{\rm bal}$-comparable and larger than
$(2\epsilon)^{-1}$, while $|\alpha_i-1|$ and $|\beta_r|$ are smaller
than a fixed constant.  Thus
\begin{equation}
 u-\overline u=\sum_{i=1}^m\alpha_i\varphi_{a_i,\lambda_i}
 +\sum_{r=1}^{\bar m}\beta_rv_r+w,
\end{equation}
where
\begin{equation}\label{eq:ortho}
\begin{aligned}
&\int_Mw\,dV_g=0,\\
&\langle\varphi_{a_i,\lambda_i},w\rangle_P
=\left\langle\partial_{\lambda_i}\varphi_{a_i,\lambda_i},w\right\rangle_P
=\left\langle\partial_{a_i}\varphi_{a_i,\lambda_i},w\right\rangle_P=0,
&&i=1,\ldots,m,\\
&\langle v_r,w\rangle=0,&&r=1,\ldots,\bar m.
\end{aligned}
\end{equation}
Uniformly in the scales,
\begin{equation}\label{eq:afpara}
 \sum_{r=1}^{\bar m}|\beta_r|
 +\sum_{i=1}^m|\alpha_i-1|\sqrt{\log\lambda_i}
 +\|w\|\leq C\epsilon.
\end{equation}
\end{pro}
\begin{pf}
We use the bubble projection of \cite[(45)--(50)]{nddeg}; compare
\cite[Lemma~3.1]{ccm}. We give the uniformity argument for the
volume-normalized family on the stated chart. At a reference point
$p^0$ use increments
$(\sqrt{\log\lambda_i^0}\,\delta\alpha_i,\,
\lambda_i^0(\exp_{a_i^0}^g)^{-1}a_i,\,\log(\lambda_i/\lambda_i^0),\,
\delta\beta)$. In a fixed small ball in these coordinates,
\begin{equation}\label{eq:uniform-tubular-derivatives}
 \|DU\|+\|D^2U\|\le C,\qquad \|DU\,z\|\ge c|z|.
\end{equation}
Indeed the normalized amplitude Gram matrix tends to $32\pi^2 I$
by \eqref{eq:self-order-two-proved} and separation. The first and second
geometric source derivatives have mass zero and, in core variables,
density bounded by $C(1+|y|^2)^{-4}$, by differentiation of
\eqref{eq:projbubble}. Thus the constant $2\log\lambda_i$ cancels
in their double Green integrals; the remaining logarithm is integrable
and the exterior contributes $O(\lambda_i^{-4}\log\lambda_i)$.
The five first derivatives at a pole limit to the first spherical
harmonics, whose inverse Paneitz form is positive. Separated geometric
cross terms vanish, amplitude--geometric terms are
$O((\log\lambda_{\min})^{-1/2})$, and the spectral modes have fixed
positive Hilbert Gram matrix. This proves \eqref{eq:uniform-tubular-derivatives}.
Consequently the squared distance to $u$ is strictly convex on a fixed
small parameter ball about its defining bubble and larger on its
boundary than at its center.

For global uniqueness, suppose a sequence $\epsilon\downarrow0$ admits
competitors outside the convex ball with error at most $2\epsilon$.
The defining pure bubble sum approximates $u$ to $\epsilon$, so the
two sums differ by at most $3\epsilon$ and all their scales diverge. Test their Paneitz
sources against bounded-energy dilates $\psi(\lambda_i\exp_{a_i}^{-1}x)$,
$\psi\in C_c^\infty(\mathbb R^4)$. After dividing by the common source constant, the first sum has
limiting density $\alpha_i k(y)$, $k(y)=(1+|y|^2)^{-4}$. Separation
allows at most one matching pole from the second sum. A scale ratio tending to zero gives zero locally, an infinite ratio gives zero or an
atom, and an escaping center gives zero. Thus the limiting density
from that pole is $\alpha'_j q^4 k(q(y-b))$, $0<q<\infty$.
Equality with the first density fixes its mass, center and width,
hence its limiting amplitude, $b=0$ and $q=1$.
After permutation, the scaled center and log-scale differences tend
to zero. Align them using the upper bound in
\eqref{eq:uniform-tubular-derivatives}. With the centers and scales
aligned, the difference is linear in the amplitudes and spectral
coefficients. Their normalized Gram matrix is uniformly positive,
so these remaining scaled differences also tend to zero. This
contradicts the choice of competitors. The minimum on the closed
local parameter ball is interior and unique by strict convexity,
and all competitors with smaller error belong to that ball. The
normal equations give \eqref{eq:ortho}; Taylor's formula and both bounds in
\eqref{eq:uniform-tubular-derivatives} give
$\|U(p)-U(p^0)\|\ge(c/2)|p-p^0|$ in the normalized increments
on a smaller fixed ball. This proves \eqref{eq:afpara}.
\end{pf}

Write $U(p)=\sum_i\alpha_i\varphi_{a_i,\lambda_i}+\sum_r\beta_rv_r$,
so that $u=U(p)+w$ on the mean-zero slice. Define the leading masses by
\begin{equation}\label{eq:leading-core-masses}
 \begin{aligned}
 \gamma_i^0={}&C(\alpha_i)\lambda_i^{8\alpha_i-4}K(a_i)e^{s_i},\\
 s_i={}&4\alpha_iH(a_i,a_i)+4\sum_{j\ne i}\alpha_jG(a_j,a_i)
                   +4\sum_r\beta_rv_r(a_i),\\
 C(\alpha)={}&\frac{\pi^2}{2(4\alpha-1)(2\alpha-1)}.
 \end{aligned}
\end{equation}
Put $\Gamma^0=\sum_i\gamma_i^0$ and $p_i^0=\gamma_i^0/\Gamma^0$.
Let $\mathcal V_*=V(m,\epsilon_*,\eta)$ for a fixed, sufficiently small
$\epsilon_*>0$.

Fix the enlarged chart $\mathcal P_*$ modulo permutations by
$d_g(a_i,a_j)>2\overline C\eta$, $\lambda_i>\lambda_*$,
$\Lambda_{\rm bal}^{-1}<\lambda_i/\lambda_j<\Lambda_{\rm bal}$,
and
\[
 \sum_i|\alpha_i-1|\sqrt{\log\lambda_i}+|\beta|<\epsilon_0,
 \qquad \max_i|mp_i^0-1|<\epsilon_0.
\]
Take $\epsilon_0$ small and $\lambda_*$ large as in
Proposition~\ref{eq:expansionJ1}; then choose $\epsilon_*$ so that
the canonical parameters of $\mathcal V_*$ belong to $\mathcal P_*$
by Lemma~\ref{eq:tauiest}.
For the terminal construction we use its logarithmic subdomain
$\max_i|\alpha_i-1|\log\lambda_i<\epsilon_0$.
Corollary~\ref{cor:exact-terminal-entry} proves entry into this
logarithmic subdomain.

\begin{lem}[Balance in the fixed natural neighborhood]\label{eq:tauiest}
For $u=U+w\in\mathcal V_*$ in canonical parameters,
\[
 \max_i|mp_i^0-1|\le C\epsilon_*
\]
with $C$ independent of the scales.
\end{lem}
\begin{pf}
Put $Z_i=\lambda_i\partial_{\lambda_i}\varphi_i$. These vectors
have uniformly bounded Hilbert norm. The differentiated core
profile and the exterior expansion give
\[
 2\langle P_gU,Z_i\rangle=32\pi^2\alpha_i+O(\lambda_{\min}^{-1}),
 \qquad \|Z_i\|_{L^\infty}\le C.
\]
Indeed test the exact bubble source against $Z_i$; its core average
of $2/(1+|z|^2)$ is one, and the other separated sources have
average $O(\lambda_i^{-2})$. The negative-mode contribution has
the same smaller order by the differentiated smooth source moments.
Fiber orthogonality gives $\langle P_gw,Z_i\rangle=0$.
The radial beta integral at exponent $4\alpha_i$ yields
\[
 \frac{\int 2(1+|z|^2)^{-4\alpha_i-1}\,dz}
      {\int (1+|z|^2)^{-4\alpha_i}\,dz}
       =2-\alpha_i^{-1}.
\]
The core and fiber mass estimates, including the uniform bound
for $Z_i$, therefore show that
\[
 DJ(u)[Z_i]=32\pi^2\{\alpha_i-mp_i^0(2-\alpha_i^{-1})\}
                    +O(\|w\|+\lambda_{\min}^{-1}).
\]
The natural gradient restriction bounds the left side by
$C\epsilon_*$. Canonical parametrization gives
$|\alpha_i-1|+\|w\|\le C\epsilon_*$ and
$\lambda_{\min}^{-1}\le2\epsilon_*$. The coefficient $2-\alpha_i^{-1}$ is bounded away from zero, and
$\alpha_i-(2-\alpha_i^{-1})=(\alpha_i-1)^2/\alpha_i$.
The estimate follows.
\end{pf}

Write $E_{A,\bar\lambda}$ for the closed subspace given by
\eqref{eq:ortho}, and set
\begin{equation}
 \mathcal E_{\rm fib}:=
 \sum_i\frac{|\nabla_g\mathcal F_i^A(a_i)|}{\lambda_i}
 +\sum_i|\alpha_i-1|
 +\lambda_{\min}^{-1}\sum_r|\beta_r|+\sum_i\frac{\log\lambda_i}{\lambda_i^2}.
\end{equation}

\begin{pro}[Fiber reduction]\label{eq:expansionJ1}
For $p\in\mathcal P_*$ write $E_p=E_{A,\bar\lambda}$ and let
$E_U$ denote expectation with respect to $Ke^{4U}dV_g/\int_M Ke^{4U}dV_g$.
Uniformly on a fixed ball in $E_p$,
\begin{equation}\label{eq:exparoundbubble}
 J(U+w)=J(U)-f(w)+Q_U(w)+O(\|w\|^3),
\end{equation}
where $f(w)=4\kappa E_U(w)$ and
$Q_U(w)=\|w\|^2-8\kappa\operatorname{Var}_U(w)$.
Here $\|f\|\le C\mathcal E_{\rm fib}$, $Q_U(w)\ge c\|w\|^2$,
and the fiber Hessian is uniformly Lipschitz.
There is a unique minimizer $\bar v(p)$ on this ball, with
\begin{equation}
 \|\bar v\|\le C\mathcal E_{\rm fib}.
\end{equation}
In $C^2$ fiber coordinates centered at $\bar v$,
\begin{equation}\label{eq:expjv}
 J(U+w)=J(U+\bar v)+\|\zeta\|^2.
\end{equation}
The coordinates cover a common $\zeta$-ball with uniformly bounded
inverse fiber derivative, also for $K$ in a small positive $C^2$
neighborhood.
\end{pro}
\begin{pf}
For the transverse minimization and splitting see
\cite[Lemma~4.1, Corollary~4.2 and (65)--(66)]{nddeg}.
In the present gauge $\langle P_gU,w\rangle=0$ on $E_p$ by
\eqref{eq:ortho}. Lemma~\ref{lem:quadratic-core-residual} bounds $f$.
The centered exponential moments of Lemma~\ref{lem:uniform-centered-moments}
and the relative $L^2$ density bound in Lemma~\ref{lem:coarse-core-profile}
bound the third derivative of $\log E_U(e^{4w})$ on a fixed fiber ball.
Its Taylor polynomial gives \eqref{eq:exparoundbubble}.
Balance, \eqref{eq:coarse-density-functional} and
$N_i=8\pi^2/3+O(\lambda_i^{-4})$ give
\[
 8\kappa E_U(w^2)
 =24\sum_i\int_M w^2 e^{4\hat\delta_i}\,dV_{g_{a_i}}
       +O(\epsilon_0+\lambda_{\min}^{-1})\|w\|^2 .
\]
Apply Lemma~\ref{eq:positiveg} with separation parameter $\eta/2$
on the enlarged chart. Choose an upper bound for the tube width and
a lower bound for the scales so that the error is absorbed.
The positive Hessian and its uniform Lipschitz constant give a common
ball of strict convexity. Narrow the amplitude and spectral widths
and increase the scale threshold so that $C\mathcal E_{\rm fib}$ lies
inside this ball. The uniform implicit function theorem for the fiber gradient gives
the unique minimizer and its $C^2$ dependence in smooth finite-parameter
charts. Uniform coercivity gives $c\|\bar v\|\le\|f\|$.

For $h=w-\bar v$, set
$A_p(h)=\int_0^1(1-t)D_w^2J(U+\bar v+th)\,dt$.
The Morse coordinate $\zeta=A_p(h)^{1/2}h$ gives \eqref{eq:expjv}
by Taylor's formula. The spectrum of $A_p$ lies in a fixed compact
subinterval of $(0,\infty)$ and $\|D_hA_p\|\le C$, so
$\|D_h\zeta-A_p(0)^{1/2}\|\le C\|h\|$. The quantitative inverse
function theorem gives the common image ball. All estimates above
are uniform in the stated density neighborhood.
\end{pf}

Set $\mathcal J(p)=J(U(p)+\bar v(p))$. In a smooth finite-parameter
fiber chart write $j(p,z)=J(U(p)+T_pz)$ and $L=j_{zz}$ at the
stationary point. Differentiating $j_z=0$ gives
\[
 z_X=-L^{-1}j_{zX},\qquad \mathcal J_X=j_X,\qquad
 \mathcal J_{XY}=j_{XY}-\langle L^{-1}j_{zX},j_{zY}\rangle .
\]
Here the derivatives include those of $T_p$. Inertia adds under each
invertible Schur elimination. By Proposition~\ref{eq:expansionJ1} the
inverse fiber charts have a common radius. After decreasing $\epsilon_*$,
they contain $\mathcal V_*$ since $\|w\|+\|\bar v\|\le C\epsilon_*$ there.
Within that tube, the contraction $\zeta\mapsto(1-s)\zeta$ lowers the
energy to $\mathcal J(p)$ by \eqref{eq:expjv} and preserves the
terminal blocks of Section~\ref{eq:morseleminf}.

\section{Topology of very negative sublevels}\label{eq:topsublevel}
On $H=\mathring W^{2,2}(M)$ write $u=w+z\in E^+\oplus E^-$. Put
\[
 \Q(u)=\norm u^2,\qquad Z(u)=\int_MKe^{4u}\dd V_g,
 \qquad\nu_u=Z(u)^{-1}Ke^{4u}\dd V_g.
\]
Then $J(u)=\norm w^2-\norm z^2-\kappa\log Z(u)$ and
$I(u)=\kappa\log Z(u)+2\norm z^2$.
For functions not necessarily of mean zero, write
\begin{equation}
 P[u,v]=\langle P_gu,v\rangle
 =\int_M\Delta_gu\Delta_gv\dd V_g+
   \int_M A_g(\nabla u,\nabla v)\dd V_g,
 \qquad A_g=\tfrac23R_gg-2\operatorname{Ric}_g.
\end{equation}

Put $k=m-1$. When $\bar m>0$, let $S(E^-)=\{z\in E^-:\norm z=1\}$.
For $k\geq1$ use the model
\[
 Y=\begin{cases}B_k(M),&\bar m=0,\\
 B_k(M)*S(E^-)=A_{k,\bar m},&\bar m>0.
 \end{cases}
\]
In the join coordinates $[\sigma,t,\xi]$, the sphere coordinate is
forgotten at $t=0$ and the barycenter coordinate at $t=1$.
When $m=1$ and $\bar m>0$, put $Y=S(E^-)$.

\begin{lem}[Homotopy type of very negative sublevels]
\label{eq:topnegative}
There is $L_0$ such that for every $L\geq L_0$,
\begin{equation}
 J^{-L}\simeq
 \begin{cases}
 B_{m-1}(M),&m\geq2,\ \bar m=0,\\
 A_{m-1,\bar m}=B_{m-1}(M)*S(E^-),&m\geq2,\ \bar m>0,\\
 S(E^-),&m=1,\ \bar m>0.
 \end{cases}
\end{equation}
Both compositions are homotopic to the corresponding identities in the
stated spaces. If $m=1$ and $\bar m=0$, sufficiently negative sublevels
are empty. Any inclusion of two sufficiently negative sublevels is a
homotopy equivalence.
\end{lem}
\subsection{Auxiliary critical values}
For the family \eqref{eq:Jt-I},
\[
 J_t(w+z)=\|w\|^2-(2t-1)\|z\|^2-t\kappa\log Z(w+z).
\]
All gradients use the $P_g^+$ metric.

\begin{lem}\label{low:lem:compact-gradient}
The functional $I$ is $C^2$, its gradient is locally Lipschitz, and $\nabla I$ maps bounded subsets of $H$ into relatively compact subsets.
\end{lem}
\begin{proof}
Adams' inequality bounds every fixed exponential power uniformly on an $H^2$ ball. Indeed, for a fixed ball radius, Young's inequality bounds $p|u|$ by a sufficiently small multiple of $u^2$ plus a constant. Compact Sobolev convergence in each finite $L^p$, followed by uniform integrability, gives strong $L^p$ convergence of the exponentials along a subsequence. Also $Z(u)\ge(\min K)\Vol(M)$ by Jensen. The mean-zero inverse of $P_g^+$ applied to
$Ke^{4u}/Z(u)-\Vol_g(M)^{-1}$ therefore has relatively compact
image in $H$. Differentiation under the integral, with the same exponential bounds and H\"older's inequality, proves the asserted local regularity. The remaining terms in \eqref{eq:Jt-I} are finite rank.
\end{proof}

\begin{lem}[Uniform auxiliary critical values]\label{low:lem:critical}
Fix $\widehat t$ with
\[
 \max\{(m-1)/m,1/2\}<\widehat t<1.
\]
There is $C_0$ such that
\begin{equation}
 DJ_t(u)=0,\quad \widehat t\le t\le\theta\le1
 \quad\Longrightarrow\quad |J_\theta(u)|\le C_0.
\end{equation}
Furthermore $|J_t(u)|+(1-t)|I(u)|$ is uniformly bounded on these critical sets.
\end{lem}
\begin{proof}
Suppose the assertion fails. Pass to a sequence of auxiliary critical
points with $t_j\to t_*\in[\widehat t,1]$ and $t_j\le\theta_j\le1$.
On bounded Hilbert balls Adams' inequality bounds $I$ and hence all
$J_\theta$, so we may assume $\|u_j\|\to\infty$.
By \eqref{low:eq:exact-change}--\eqref{low:eq:normalized-mass},
quantization forces $mt_*\in\mathbb N^*$. Since $m-1<mt_*\le m$,
we have $t_*=1$. Proposition~\ref{eq:escape} now gives
$J_{t_j}(u_j)=O(1)$ and $(1-t_j)|I(u_j)|=o(1)$.
The identity $J_{\theta_j}=J_{t_j}-(\theta_j-t_j)I$ gives the
contradiction.
\end{proof}

\subsection{Level deformations with continuous finite stopping}
Choose $\widehat t<t_1<1$ and put $\tau=t_1^{-1}-1$. Choose them sufficiently close to one that
\begin{equation}\label{low:eq:tau}
 (1+\tau)k<m,\qquad 0<\tau<1.
\end{equation}
For large $A>0$ define
\[
 X_A=\{J\le-A\},\qquad V(A)=\{J+\tau\Q\le-A\}.
\]

\begin{pro}\label{low:prop:deformations}
For every sufficiently large $A$, $V(A)$ is a strong deformation retract of $X_A$. For every $B>A$ above the same fixed threshold, $X_B$ is a strong deformation retract of $X_A$.
\end{pro}
\begin{proof}
Choose $0<2\delta<t_1-\widehat t$ and use the normalized angle field
$V=Z(X,Y)/(1+\|Z(X,Y)\|)$ from Lemma~\ref{eq:localized-lucia}.
Its vector inequalities hold for any pair $X,Y$:
\begin{equation}\label{low:eq:angle2}
 \langle X,V\rangle\le0,\qquad
 \langle Y,V\rangle\le-\delta^{-1}\langle X,V\rangle.
\end{equation}
The first pairing vanishes precisely when $X=-aY$ for $0\le a\le\delta$.

Take $A>\max\{I(0),0,C_0/t_1\}$ and set
\[
 r(u)=\frac{\Q(u)}{I(u)-A}\quad\text{on }X_A.
\]
Then $I-A\ge\Q>0$, $r\le1$, and $\Q$ is bounded away from zero on $X_A$ by continuity of $J$ at zero. Moreover
\begin{equation}
 J_{r(u)}(u)=-r(u)A,\qquad
 \{r\le t_1\}=V(A).
\end{equation}
On $t_1\le r\le1$ use the field above with $Y=\nabla I$ and $X=2u-rY$. Since $Dr=X/(I-A)$, failure of strict descent would imply
\[
 DJ_{r-a}(u)=0,\qquad \widehat t<r-a\le r\le1,
 \qquad J_r(u)=-rA<-C_0,
\]
contradicting Lemma~\ref{low:lem:critical}. Thus $Dr[V]<0$ throughout this strip. Equation \eqref{low:eq:angle2} gives
\[
 DI[V]\le-\frac{I-A}{\delta}Dr[V].
\]
As long as a trajectory remains in the strip,
\begin{equation}\label{low:eq:trajectory}
 I(u(s))-A\le(I(u(0))-A)
       \exp\left(\frac{r(u(0))-r(u(s))}{\delta}\right).
\end{equation}
Hence $\Q=r(I-A)$ remains bounded along that trajectory. The normalized vector field is bounded, so it cannot escape in finite time.

On a bounded part of the strip, $I-A$ is bounded above and bounded
away from zero. If $-Dr[V]\to0$, extract $Y_j\to Y$ by compactness
and $r_j\to r$. The equality argument of
Lemma~\ref{eq:localized-lucia} gives a subsequence with
$X_j\to-aY$ for $0\le a\le\delta$. Then $u_j=(X_j+r_jY_j)/2$
converges strongly to an excluded critical point. This positive
lower bound for $-Dr[V]$ and \eqref{low:eq:trajectory} give finite
arrival at $r=t_1$.

Transversality at $r=t_1$ gives a continuous first hitting time.
Stopping there fixes $V(A)$ and stays in $X_A$. For the second
assertion, Lemma~\ref{low:lem:critical} with $\theta=1$ excludes
nearby exact critical points on $-B\le J\le-A$.
Lemma~\ref{eq:localized-lucia} gives finite residence and strict
descent there; stopping at the regular lower level fixes $X_B$.
\end{proof}

\begin{lem}[Contractibility of high sublevels]\label{eq:tophigh}
For every sufficiently large $L$, $J^L$ is a strong deformation retract
of $H$. In particular $J^L$ is contractible.
\end{lem}
\begin{pf}
For $L>C_0$, Lemma~\ref{low:lem:critical} with $\theta=1$
excludes all $J_t$-critical points on each band $L\le J\le B$,
$B>L$, for $\widehat t\le t\le1$. The fixed field of
Lemma~\ref{eq:localized-lucia} is independent of $B$.
Starting above $L$, apply finite residence with $B=J(u_0)$:
the only accessible exit is $J=L$. The field is transverse there,
so its continuous first hitting time gives a strong deformation
retraction by stopping. Contractibility follows from that of $H$.
\end{pf}

\subsection{Concentration, barycenters, and extraction}
Use the bounded-Lipschitz metric $d_*$ on probability measures. This metrizes weak convergence on compact $M$.

\begin{lem}\label{low:lem:ANR}
For $k\ge1$, the space $B_k(M)$ is a compact finite polyhedron and admits a retraction from an open neighborhood in the space of probability measures. Given such a retraction $\pi_k$, continuous maps $P,Q$ from a common space into probability measures, with $Q$ taking values in $B_k(M)$, satisfy
\[
 \pi_kP\simeq Q
\]
whenever $d_*(P(x),Q(x))$ is uniformly sufficiently small. The homotopy is $\pi_k((1-s)P+sQ)$.
\end{lem}
\begin{proof}
Realize a finite triangulation of $M$ as a polyhedron $P\subset\mathbb R^N$.
Let $\mathfrak m$ record all monomial moments through degree $2k-1$.
It separates $B_k(P)$: the difference of two barycenters has at most
$2k$ support points, and a product of at most $2k-1$ affine functions
separates any one of these points from the others. The image $S$ of
$B_k(P)$ is the polynomial image of $P^k\times\Delta_{k-1}$, hence
compact semialgebraic. By compatible triangulation
\cite[Theorem~9.2.1]{bcr}, $S$ is a subcomplex of a surrounding cube and,
after subdivision, retracts from its open star by barycentric
normalization. Composing this retraction with $\mathfrak m$ on
probabilities and $(\mathfrak m|_{B_k(P)})^{-1}$ gives $\pi_k$.
A fixed $d_*$-neighborhood of this compact polyhedron lies in the domain of $\pi_k$. The metric is convex under interpolation of measures, so the displayed straight segment stays in that domain. At $s=1$ the retraction is the identity. This proves the last assertion.
\end{proof}

\begin{lem}\label{low:lem:concentration}
Fix $R>0$. If $k\ge1$ and $\mathcal N$ is a neighborhood of $B_k(M)$, then for sufficiently large $L$,
\[
 u\in V(4L),\quad\norm{\Pi_-u}\le2R
 \quad\Longrightarrow\quad\nu_u\in\mathcal N.
\]
If $m=1$, then for sufficiently large $L$ every $u\in V(4L)$ satisfies $\norm{\Pi_-u}>2R$.
\end{lem}
\begin{proof}
Assume first $k\ge1$. A compact set of probability measures disjoint from $B_k(M)$ admits uniform constants $\gamma,r>0$ such that every measure in it assigns mass at least $\gamma$ to $k+1=m$ sets with mutual distance at least $r$. Indeed each limiting measure has at least $m$ support points; choose disjoint small balls with positive mass, take the corresponding open conditions on measures, and use compactness to obtain common lower bounds.

The localized Adams inequality then gives, for every $\eta>0$,
\begin{equation}\label{low:eq:improved}
 \log Z(w+z)\le\frac{\norm w^2}{8\pi^2m-\eta}+C_{\eta,r,\gamma,R},
 \qquad\norm z\le2R.
\end{equation}
Indeed the weight $Ke^{4z}$ is bounded above and below in terms
of $R$ and $K$. Thus each of the same separated sets retains a fixed
positive fraction of $e^{4w}dV_g$. Apply
\cite[Lemma~2.2]{dm} to $w\in E^+$, for which
$\langle P_gw,w\rangle=\|w\|^2$.
Choose $\eta$ so that $t_1\kappa/(8\pi^2m-\eta)<1$. Since
$J+\tau\Q=(1+\tau)J_{t_1}$, \eqref{low:eq:improved} bounds $J_{t_1}$ below when $\norm z\le2R$. This contradicts membership in $V(4L)$ for large $L$. For $m=1$ use the ordinary one-set inequality.
\end{proof}

Fix $R=1$ if $E^-=\{0\}$. Otherwise choose
$R>2\kappa\max_{\xi\in S(E^-)}\|\xi\|_\infty$. Then for all $v\in E^+$
and $r\ge R$,
\begin{equation}\label{low:eq:ray}
 \partial_r J(v+r\xi)=-2r-4\kappa\int_M\xi\,d\nu_{v+r\xi}<0 .
\end{equation}
Choose a smooth nondecreasing $\chi:[0,\infty)\to[0,1]$, equal to zero on $[0,R]$ and one on $[2R,\infty)$. On $V(4L)$ define
\begin{equation}
 p_0(u)=[\pi_k(\nu_u),\chi(\norm z),z/\norm z],
 \qquad z=\Pi_-u,
\end{equation}
when $k\ge1$ and $\bar m>0$. At $z=0$ the sphere coordinate is forgotten. For $\norm z\ge2R$ the barycenter coordinate is forgotten, so the formula extends continuously there without evaluating $\pi_k$. For $k\ge1$ with no negative space take $p_0=\pi_k\nu$. When $m=1$, $\bar m>0$, take $p_0(u)=z/\norm z$; Lemma~\ref{low:lem:concentration} makes this defined at low levels.

\subsection{Uniform preparations on all barycenter faces}
Fix $k\ge1$ and an energy tolerance $\eps>0$. We construct the source data on the finite polyhedron $\B=B_k(M)$, of dimension $d$. All families below are fixed finite families; their number does not depend on a family of input functions. Write
\[
 \E(v)=\int_M(\Delta_gv)^2\dd V_g,
 \qquad U(v)=\norm v_{H^2}^2.
\]

\subsubsection{Mass and radius hierarchies}
An integer $N$, chosen below using a uniform annular estimate, is fixed before constructing the covers. Put
\begin{equation}
 \beta_j=\frac1{100}(16k)^{j-d},\qquad
 \alpha_j=\frac{\beta_j}{2k},\qquad 0\le j\le d.
\end{equation}
Then $\beta_j<\alpha_\ell/2$ for $j<\ell$. Choose $q_{\rm rad}>e^{8N+12}$. Source balls have outer radius $R_B=q_{\rm rad}r_B$ and retained cores $B(a_B,2r_B)$. At successive levels impose
\begin{equation}\label{low:eq:radius-gap}
 R_{\max,\ell}<r_{\min,j}/100\quad(j<\ell).
\end{equation}
The initial upper radius $r_0$ can be arbitrarily small.

For each level $j$ and reference measure $\sigma$, discard support points of weight less than $\alpha_j$, losing less than $\beta_j/2$ mass. The remaining points can be grouped in at most $k$ components contained in disjoint outer balls, with all their points in $B(a_B,r_B/2)$ and with a uniform positive lower bound for $r_B$ at that level. To construct these balls, fix a radius bound $0<s\le r_0$, subject to the already chosen coarser-level restrictions in \eqref{low:eq:radius-gap}. With $p=k(k-1)/2$ and $C=100kq_{\rm rad}$, the $p+1$ pairwise disjoint intervals
\[
 [t_\nu,Ct_\nu],\qquad t_\nu=sC^{-2\nu-2},\quad0\le\nu\le p,
\]
include one interval containing none of the at most $p$ pair distances. For its value $t$, form graph components using edges of length less than $t$. Their diameters are at most $(k-1)t$ and their mutual distances exceed $Ct$. Choose a member of each component as center, set $r_B=8kt$ and $R_B=q_{\rm rad}r_B$. The outer balls are disjoint, $R_B\le s$, and $r_B\ge8ksC^{-2p-2}>0$.

Choose smooth cutoffs $0\le\phi_B\le1$, equal to one on $B(a_B,r_B/2)$ and supported in $B(a_B,r_B)$. They satisfy the strict inequalities
\begin{equation}
 \int\phi_B\dd\sigma>\alpha_j/2,
 \qquad\int\Phi\dd\sigma>1-\beta_j,
 \qquad\Phi=\sum_B\phi_B\le1.
\end{equation}
The inequalities persist on a neighborhood of each reference measure. Compactness gives a finite cover $\mathcal U_j$ with fixed data on each member. Construct the covers successively to enforce \eqref{low:eq:radius-gap}.

Take a sufficiently fine triangulation and then its barycentric subdivision so that each closed star is subordinate to the common refinement of $\mathcal U_0,\ldots,\mathcal U_d$. A vertex $v$ of this subdivision corresponds to a simplex in the preceding triangulation; color it by that simplex's dimension $c(v)$. Its piecewise linear coordinate $\theta_v$ has closed support inside the assigned cover member. At any point at most one positive coordinate has each color, because the vertices of a simplex correspond to a strictly nested chain of faces. In particular
\[
 \sum_v\theta_v=1,\qquad \#\{v:\theta_v(\sigma)>0\}\le d+1.
\]
Assign to $v$ the source family $\mathcal F_v$ from $\mathcal U_{c(v)}$.

\begin{lem}[Nesting and a common retained set]\label{low:lem:source}
At every $\sigma$, active source balls are nested or disjoint. A ball at a finer active level lies in the retained core of a unique ball at each coarser active level. There is a union $K_\sigma$ of at most $k$ retained cores and a number $\gamma>0$ such that
\begin{equation}
 d_*(\mu,\sigma)<\gamma\quad\Longrightarrow\quad
 \mu(K_\sigma)\ge3/4.
\end{equation}
It lies in every active family's retained union and has volume at least a fixed $v_*>0$.
\end{lem}
\begin{proof}
A fine ball $B(b,R')$ at level $\ell$ has $\sigma(B(b,r'))>\alpha_\ell/2>\beta_j$. The mass outside the coarse $B(a,r)$ union is less than $\beta_j$. Thus its fine core meets a coarse core. For any $y\in\overline B(b,R')$,
\[
 d_g(y,a)<R'+r'+r\le2R'+r<2r.
\]
This places the entire fine outer ball in $B(a,2r)$; uniqueness follows from disjointness of the coarse outer balls. The statement holds simultaneously on all multiple overlaps.

Let $v_{\max}$ be the vertex of largest color with $\theta_{v_{\max}}(\sigma)>0$, and take $K_\sigma$ to be the union of its closed $2r_B$ cores. Each lies in all its ancestor cores. Since the catalog of the functions $\Phi_v=\sum_{B\in\mathcal F_v}\phi_B$ is finite, choose $\gamma$ so that $d_*(\mu,\sigma)<\gamma$ changes each integral of $\Phi_v$ by less than $1/100$. Then
\[
 \mu(K_\sigma)\ge\int\Phi_{v_{\max}}\dd\mu
 >1-\beta_{c(v_{\max})}-1/100\ge98/100.
\]
Every family is nonempty and its radii come from a finite positive collection; hence $\Vol(K_\sigma)\ge v_*>0$. The set $K_\sigma$ is used only in estimates and need not vary continuously. The output maps below are continuous finite formulas.
\end{proof}
Denote the retraction neighborhood by $\mathcal N_k$. Shrink it in Lemma~\ref{low:lem:ANR} so that
\begin{equation}
 \mu\in\mathcal N_k\quad\Longrightarrow\quad d_*(\mu,\pi_k\mu)<\gamma.
\end{equation}
This is possible by compactness of $\B$ and continuity of the retraction: a contrary sequence approaching $\B$ has the same subsequential limit as its retracted image.

\subsubsection{Good annuli without discontinuous selection}
For $B=B(a,R_B)$ define, for $1\le j\le N$,
\[
 R_{B,j}=R_Be^{-8j-2},\qquad
 A_{B,j}=\{e^{-4}R_{B,j}<d_g(a,x)<eR_{B,j}\}.
\]
Let $\chi_{B,j}$ be a smooth cutoff supported on $A_{B,j}$, equal to one on a neighborhood of $e^{-3}R_{B,j}\le d_g(a,x)\le R_{B,j}$, with scaled derivative bounds. The retained core lies strictly inside the inner boundary of every such annulus. Annuli associated to distinct simultaneously active balls are disjoint by Lemma~\ref{low:lem:source}.

For $w\in H^2$ let $m_{B,j}(w)$ be its annular average and set
\[
 e_{B,j}(w)=\int_{A_{B,j}}\left(
 |\nabla^2w|^2+d_g(a,x)^{-2}|\nabla w|^2+
 d_g(a,x)^{-4}|w-m_{B,j}(w)|^2\right)\dd V_g.
\]
Scaled Poincar\'e and the four-dimensional Hardy inequality applied to the first derivatives give
\begin{equation}\label{low:eq:Hardy}
 \sum_{j=1}^Ne_{B,j}(w)\le C_H U(w),
\end{equation}
with $C_H$ independent of $N$, the small outer radius, and the center. To see the uniformity, apply Euclidean Hardy to a fixed coordinate cutoff of each first derivative; compactness supplies uniform chart constants. The last integrand is bounded by the gradient integrand using annular Poincar\'e, and the annuli are disjoint.

Define
\begin{equation}
 p_{B,j}(w)=
 \frac{\bigl(2-Ne_{B,j}(w)/(C_H(1+U(w)))\bigr)_+}
 {\sum_{i=1}^N\bigl(2-Ne_{B,i}(w)/(C_H(1+U(w)))\bigr)_+}.
\end{equation}
The denominator is at least one, and positive probability implies $e_{B,j}<2C_H(1+U(w))/N$. These probabilities are continuous.

Put $b=1/(d+1)$ and choose continuous functions $a_0,g_0$ on $[0,1]$ with
\[
 \begin{gathered}
 a_0=0\text{ on }[0,b/4],\quad a_0=1\text{ on }[b/2,1],\quad 0\le a_0\le1,\\
 g_0=0\text{ on }[0,b/2],\quad g_0>0\text{ above }b/2.
 \end{gathered}
\]
Define
\[
 a_v=a_0(\theta_v),\qquad q_v=\frac{g_0(\theta_v)}{\sum_wg_0(\theta_w)}.
\]
The denominator has a positive lower bound, $\sum_vq_v=1$, and $q_v>0$ implies $a_v=1$.

An index $\alpha$ chooses one annular index for every tagged ball in the entire catalog. Set
\begin{align}
 \omega_\alpha(w)&=\prod_Bp_{B,\alpha(B)}(w),\qquad
 \sum_\alpha\omega_\alpha=1,\notag\\
 P_\alpha(w,\sigma)&=w+\sum_v a_v(\sigma)
 \sum_{B\in\mathcal F_v}\chi_{B,\alpha(B)}
           (m_{B,\alpha(B)}(w)-w).
\end{align}
For positive-probability branches, disjoint supports, the product rule, and \eqref{low:eq:Hardy} give
\begin{equation}\label{low:eq:prep-est}
 \E(w+s(P_\alpha-w))\le\E(w)+\frac{Ck(d+1)}N(1+U(w)),\quad0\le s\le1.
\end{equation}
Choose $N$ large enough to make this coefficient smaller than any prescribed preliminary tolerance. The constants determining $N$ are uniform before constructing the source covers.

When $q_v>0$, $P_\alpha$ is constant on the corresponding collar
and has zero normal derivative there. Every preparation equals $w$
on $K_\sigma$, since this set lies inside the cores of all families
with $a_v>0$.

Near a face
where $\theta_v=0$, the operations of $v$ vanish and summing its
annular probabilities gives one. This applies simultaneously on
intersecting faces. We compress each prepared branch before averaging
to preserve its constant collars.

\subsection{Nested compression and the common transported identity}
Choose a smooth nonnegative function supported in $(-1,1)$ with integral one and let $F$ be its distribution function. For $D\ge0$ set
\[
 h_D(t)=2\int_0^D F(t-s-2)\dd s.
\]
Then $h_D=0$ for $t\le1$, $h_D=2D$ for $t\ge D+3$, and
\begin{equation}\label{low:eq:cap-bounds}
 \int(h_D')^2\dd t\le4D,\qquad \int(h_D'')^2\dd t\le C.
\end{equation}
If $v=c$ is constant on the prepared collar at radius $R_{B,j}$, define inside that ball
\begin{equation}\label{low:eq:neck}
 \mathcal D_{a,R_{B,j},D}v(x)=c+(v-c)(\exp_a(e^D\exp_a^{-1}x))
       +h_D\left(\log\frac{R_{B,j}}{d_g(a,x)}\right),
\end{equation}
and leave $v$ unchanged outside. Here $v-c$ is extended by zero in normal coordinates when its argument exits the ball. It vanishes near the original spherical boundary; the caps match both value and first derivative. Hence \eqref{low:eq:neck} is an $H^2$ operation and equals the identity at $D=0$.

For $d_g(a,y)\le e^{-3}R_{B,j}$ its contraction is
\begin{equation}\label{low:eq:contraction}
 H_{a,D}(y)=\exp_a(e^{-D}\exp_a^{-1}y),\qquad
 \mathcal D_{a,R_{B,j},D}v(H_{a,D}y)=v(y)+2D.
\end{equation}
The map $H_{a,D}$ is independent of the annular index.

Apply depth $q_vT$ to each ball of $\mathcal F_v$, proceeding from larger colors to smaller colors. The finer operations leave every coarser collar unchanged. Denote the branch output by $C_\alpha(w,\sigma,T)$ and its average by
\[
 C(w,\sigma,T)=\sum_\alpha\omega_\alpha(w)C_\alpha(w,\sigma,T).
\]
Zero-depth operations are identities without a collar requirement. Only positive-depth operations use a collar, which is then fully prepared.

\begin{lem}\label{low:lem:transport}
There are maps $A_{\sigma,T}$ on the components of $K_\sigma$, independent of $\alpha$, with disjoint images, such that
\begin{align}
 C_\alpha(w,\sigma,T)(A_{\sigma,T}y)&=w(y)+2T,\label{low:eq:transport}\\
 c e^{-4T}\le\operatorname{Jac}_g A_{\sigma,T}&\le C e^{-4T}.
 \label{low:eq:Jac}
\end{align}
The identity also holds for the averaged output. All output maps are strongly $H^2$ continuous at finite depths, jointly with their inputs and $\sigma$.
\end{lem}
\begin{proof}
Each finest retained core lies in the core of one ball in every active family. Compose the contractions of this chain from inside to outside. Each image remains inside its source ball and thus inside the next ancestor's retained core. Equation \eqref{low:eq:contraction} applies at every stage, and the chain depths sum to $T$. The initial preparation equals $w$ on $K_\sigma$, proving \eqref{low:eq:transport}. Injectivity of each contraction and disjointness of sibling balls preserve disjoint images. A local Jacobian is
$e^{-4D}J_a(e^{-D}x)/J_a(x)$, where $J_a$ is the normal-coordinate volume density. Its ratio is bounded above and below uniformly in depth. There are at most $d+1$ contractions in a chain, giving \eqref{low:eq:Jac}.

Strong continuity of dilation on $H^2_0$ follows first for smooth compactly supported functions and then by density and locally uniform operator bounds. The finite cap profiles are continuous in depth. Near the activation threshold $q_v=0$, the preparation is already full whenever $q_v$ becomes positive; its collar space is fixed. Thus this continuity extends through activation. The finite sums, compositions, and probabilities are continuous, including zero probabilities. Since all branches have the same value in \eqref{low:eq:transport}, averaging preserves it exactly.
\end{proof}

\subsubsection{Energy and the number of compressed components}
In a Euclidean four-ball the nonconstant retained core and the neck have disjoint derivative supports. The critical dilation preserves the core's squared Laplacian norm, and the radial identity gives the neck cost
\begin{equation}\label{low:eq:neck-cost}
 2\pi^2\int_{\R}\bigl((h_D'')^2+4(h_D')^2\bigr)\dd t
 \le32\pi^2D+C.
\end{equation}
For any $\eta>0$, sufficiently small source radii give the local metric estimate
\begin{equation}\label{low:eq:metric-neck}
 \E(\mathcal D_Dv)\le(1+\eta)\E(v)+(32\pi^2+\eta)D+C_\eta.
\end{equation}
Indeed the principal coefficients in normal coordinates differ from their Euclidean values by $O(r_0^2)$. For the zero-extended retained function, $\int|D^2f|^2=\int(\Delta f)^2$ and
$\norm{\nabla f}_2\le Cr_0\norm{D^2f}_2$. These estimates control all coordinate errors before and after dilation. The neck has uniformly bounded gradient $L^2$ norm; its principal error has arbitrarily small relative size, while the derivative supports of the core and neck remain disjoint. Outside the source ball the function is unchanged. This proves \eqref{low:eq:metric-neck}.

There are at most $k(d+1)$ operations. If $n_v\le k$ is the number of balls in $\mathcal F_v$, their total assigned depth satisfies
\begin{equation}\label{low:eq:branch-count}
 \sum_vn_vq_vT\le kT.
\end{equation}
Choose the preliminary $\eta$ small enough to absorb the bounded number of multiplicative metric losses, use \eqref{low:eq:prep-est}, and average by convexity. We obtain
\begin{equation}\label{low:eq:principal-global}
 \E(C(w,\sigma,T))\le\E(w)+\eps U(w)+(32\pi^2+\eps)kT+C_\eps.
\end{equation}
The factor $d+1$ affects constants and preliminary tolerances but not the leading coefficient $32\pi^2k$.

\subsubsection{Reference profiles and the retained function}
Starting from zero, perform the same ordered neck construction with annular index $1$ at every ball, and call the result $S_{T,\sigma}$. Every ancestor collar is still zero when used, so this is defined and continuous, with $S_{0,\sigma}=0$. Lemma~\ref{low:lem:transport} gives
\begin{equation}\label{low:eq:S-core}
 S_{T,\sigma}(A_{\sigma,T}y)=2T\quad(y\in K_\sigma).
\end{equation}

\begin{lem}\label{low:lem:retained}
Uniformly for $w\in H^2(M)$, $\sigma\in B_k(M)$ and $T\ge0$,
\begin{align}
 C(w,\sigma,T)&=R_{w,\sigma,T}+S_{T,\sigma},\qquad
 \norm{R_{w,\sigma,T}}_{H^2}^2\le C_\eps(1+U(w)),\label{low:eq:Rbound}\\
 \E(S_{T,\sigma})&\le(32\pi^2+\eps)kT+C_\eps,\label{low:eq:Senergy}\\
 \norm S_{L^1}+\norm{\nabla S}_{L^2}&\le C_\eps.\label{low:eq:Slow}
\end{align}
The root balls are the maximal source balls among all families with $\theta_v(\sigma)>0$. They are disjoint and have radii at most $r_0$. Moreover $R-w$ is supported in their union, has both zero boundary traces there, and
\begin{equation}\label{low:eq:small-support}
 \norm{R-w}_{L^2}\le Cr_0^2(1+\sqrt{U(w)}),\qquad
 \norm{\nabla(R-w)}_{L^2}\le Cr_0(1+\sqrt{U(w)}).
\end{equation}
The constants in these last inequalities can be fixed independently of the initial small radius $r_0$ once the annular number and maximal number of operations are fixed.
\end{lem}
\begin{proof}
For a branch $\alpha$, let $L_\alpha w$ be the prepared function
after the linear part of every compression, and $S_\alpha$ the
output at zero in the same branch. Descendant profiles vanish on
ancestor collars. Linearity of their collar averages therefore gives
$C_\alpha=L_\alpha w+S_\alpha$. Disjoint annuli,
the product rule and \eqref{low:eq:Hardy} give
$\E(P_\alpha w)\le C U(w)$ for every branch. If $v=c$ on a
collar, the zero extension of $v-c$ from its ball belongs to $H^2_0$.
Critical dilation preserves its flat squared Laplacian norm.
The metric estimate used in \eqref{low:eq:metric-neck}, applied at
most $k(d+1)$ times, gives
\begin{equation}\label{low:eq:retained-principal}
 \E(L_\alpha w)\le C U(w)
\end{equation}
uniformly in depth and in the initial radius bound.

For a single ball, changing the annular index replaces $h_D(t)$
by $h_D(t+a)$, $|a|\le8(N-1)$. For their difference $\psi$,
\[
 \|\psi'\|_2\le |a|\,\|h_D''\|_2,\qquad
 \|\psi''\|_2\le2\|h_D''\|_2 .
\]
The first inequality follows by integrating translates of $h_D''$.
Both right sides are uniformly bounded by \eqref{low:eq:cap-bounds}.
The plateau heights cancel, so $\psi$ has zero boundary traces
on the outer ball. The radial identity \eqref{low:eq:neck-cost}
bounds its clamped $H^2$ norm independently of depth and radius.
Descendant profiles lie in every permissible ancestor core. Their
transport is the same dilation for every annular index. Summing
the differences through at most $d+1$ such dilations, which preserve
the flat principal energy and contract the lower norms, gives
$\|S_\alpha-S\|_{H^2}\le C_N$ by uniform metric comparison.

Set $\delta_\alpha=L_\alpha w-w+S_\alpha-S$. It is supported
in the disjoint root balls, with both traces zero on their boundaries.
By \eqref{low:eq:retained-principal} and this bound,
$\|\Delta_g\delta_\alpha\|_2\le C(1+\sqrt{U(w)})$.
On each such ball of radius $r$, scaling the clamped-ball estimate
and absorbing the normal-coordinate metric error gives
\[
 \|\nabla^2 f\|_2+r^{-1}\|\nabla f\|_2+r^{-2}\|f\|_2
       \le C\|\Delta_g f\|_2,\qquad f\in H^2_0(B(a,r)).
\]
Square and sum on the balls, use $r\le r_0$, and average with
$\omega_\alpha$. Since $R-w=\sum_\alpha\omega_\alpha\delta_\alpha$,
this proves \eqref{low:eq:Rbound} and \eqref{low:eq:small-support}
with constants uniform before the final source catalog is chosen.

\emph{Estimates for the pure profile.}
Equation \eqref{low:eq:Senergy} follows from \eqref{low:eq:branch-count} with zero input. For the remaining estimates, the definition of $h_D$ gives
\[
 0\le h_D(t)\le2\min\{D,(t-1)_+\},\qquad |h_D'(t)|\le2.
\]
For a profile at radius $R$, radial integration and uniform coordinate comparison therefore give
\[
 \int |h_D(\log(R/r))|\dd V_g\le CR^4,
 \qquad
 \int |\nabla h_D(\log(R/r))|^2\dd V_g\le CR^2.
\]
An ancestor contraction multiplies the $L^1$ norm by at most $Ce^{-4D}$ and the squared gradient norm by at most $Ce^{-2D}$. Summing at most $k(d+1)$ transported profiles proves \eqref{low:eq:Slow}.

\end{proof}

\subsection{The full Paneitz estimates and removal of the remainder}
For a requested depth $D\ge0$ put
\begin{equation}
 T=(D-1)_+,\qquad \Gamma_{D,\sigma}=\Pi^+S_{T,\sigma}.
\end{equation}
Thus $\Gamma_{D,\sigma}=0$ for $0\le D\le1$, and the reference profile has depth $(D-1)_+$ throughout the construction.

\begin{pro}[Closed Paneitz compression]\label{low:prop:compression}
Fix $R>0$ and a tolerance $\eps>0$ sufficiently small relative to \eqref{low:eq:tau}. The preceding source data and retraction neighborhood can be chosen so that for
\[
 u=w+z\in E^+\oplus E^-,\quad\norm z\le2R,
 \quad\nu_u\in\mathcal N_k,\quad\sigma=\pi_k\nu_u,
\]
there is a jointly continuous path $\mathscr C(w,\sigma,s,D)\in E^+$, $0\le s\le1$, satisfying
\begin{align}
 \mathscr C(w,\sigma,0,D)&=w,\qquad
 \mathscr C(w,\sigma,s,0)=w,\\
 \mathscr C(w,\sigma,1,D)&=\mathcal R_{u,D}+\Gamma_{D,\sigma},\qquad
 \norm{\mathcal R_{u,D}}^2\le C_\eps(1+\Q(u)),\label{low:eq:Cend}\\
 \sup_{s\in[0,1]}J(\mathscr C(w,\sigma,s,D)+z)
 &\le J(u)+\eps\Q(u)+C_{\eps,R},\label{low:eq:Cpath}\\
 J(\mathscr C(w,\sigma,1,D)+z)
 &\le J(u)+\eps\Q(u)-cD+C_{\eps,R}.\label{low:eq:Cgain}
\end{align}
Here $c>0$ and all constants are independent of depth, weights, and collisions. The actual negative component is unchanged on this path.
\end{pro}
\begin{proof}
At full preparation write $C=w+\delta+S$ as in
Lemma~\ref{low:lem:retained}. The difference of the lower-order
terms in $P[C,C]-P[w,w]$ is bounded by
\[
 C(\|\nabla\delta\|_2+\|\nabla S\|_2)
   (2\|\nabla w\|_2+\|\nabla\delta\|_2+\|\nabla S\|_2)
 \le Cr_0U(w)+C_\eps(1+\sqrt{U(w)}).
\]
For each negative eigenfunction and for the constant function, the
coefficient of $C$ is bounded by
$C\|\delta\|_2+C\|S\|_1\le Cr_0^2(1+\sqrt{U(w)})+C_\eps$,
since $w\in E^+$. Dropping the negative projection adds its squared
norm to $P[C,C]$. Choose the initial radius bound $r_0$ and
the tolerance in \eqref{low:eq:principal-global} small, and apply
Young's inequality. With $f_C=C-\Pi^+C$ this gives
\begin{align}
 \|\Pi^+C\|^2&\le(1+\eps)\|w\|^2+
             (32\pi^2+\eps)kT+C_\eps,\label{low:eq:projected-quadratic}\\
 \|f_C\|_\infty&\le Cr_0^2(1+\sqrt{U(w)})+C_\eps .
                  \label{low:eq:projection-C0}
\end{align}
On $K_\sigma$ use \eqref{low:eq:transport}. Since $h_z=Ke^{4z}$ has positive lower and upper bounds depending only on $R$, changing variables gives
\[
 \int_MKe^{4(C+z)}\dd V_g
 \ge c_R e^{4T}\int_{K_\sigma}Ke^{4(w+z)}\dd V_g
 \ge\tfrac34c_R e^{4T}Z(u).
\]
Thus \eqref{low:eq:projection-C0} and Young's inequality imply
\begin{equation}\label{low:eq:projected-mass}
 \log Z(\Pi^+C+z)\ge\log Z(u)+4T-\eps\norm w^2-C_{\eps,R}.
\end{equation}
The constants can absorb the factor $\kappa$ by a preliminary choice of tolerance. Spectral orthogonality leaves the negative energy exactly $-\norm z^2$. Combining \eqref{low:eq:projected-quadratic} and \eqref{low:eq:projected-mass} gives a strict gain because $4\kappa>32\pi^2k$.

It remains to define the entire path, including depth zero. Put $\lambda(D)=\min\{D,1\}$ and $\bar P=\sum_\alpha\omega_\alpha P_\alpha$. On $0\le s\le1/2$ take
\[
 \mathscr C(w,\sigma,s,D)=\Pi^+\bigl(w+2s\lambda(D)(\bar P-w)\bigr).
\]
For $D\le1$ hold this endpoint on the second half. For $D\ge1$ use
\[
 \mathscr C(w,\sigma,s,D)=
 \Pi^+C(w,\sigma,(2s-1)(D-1)),\qquad1/2\le s\le1.
\]
At the seam the second formula is exactly $\Pi^+\bar P$. The formulas agree also at $D=1$, and for $D=0$ the whole path is $w$. Along the preparation part, every branch remains $w$ on $K_\sigma$, so the relative mass loses at most a fixed constant. Its squared Laplacian bound is \eqref{low:eq:prep-est}; the same support and projection estimates just proved apply, with $S=0$. Along the compression part use the established gain at its current nonnegative depth. This proves \eqref{low:eq:Cpath}; replacing $(D-1)_+$ by $D$ in a linear energy bound costs only a constant, giving \eqref{low:eq:Cgain}.

At the endpoint set $\mathcal R_{u,D}=\Pi^+R_{w,\sigma,T}$ for $D\ge1$. For $D\le1$ set it equal to the prepared endpoint; then $\Gamma=0$. Lemma~\ref{low:lem:retained} proves \eqref{low:eq:Cend}. The continuity established in Lemma~\ref{low:lem:transport}, together with the explicit seams above, proves joint continuity. All constants were chosen in the order: preliminary energy tolerances, $N$, small outer-radius bound, finite source catalog, and retraction neighborhood.
\end{proof}

\begin{pro}[Removal with an arbitrary negative component]\label{low:prop:removal}
For the endpoint of Proposition~\ref{low:prop:compression}, there are $c,a>0$ and constants $C_1,C_2$ such that, for every $\zeta\in E^-$ and $0\le s\le1$,
\begin{align}
 J((1-s)\mathcal R_{u,D}+\Gamma_{D,\sigma}+\zeta)
 &\le-cD+C_1(1+\Q(u))-a\norm\zeta^2,
 \label{low:eq:removal}\\
 J(\Gamma_{D,\sigma}+\zeta)+\tau\Q(\Gamma_{D,\sigma}+\zeta)
 &\le-cD+C_2-a\norm\zeta^2.\label{low:eq:pure}
\end{align}
The second inequality holds for every $D\ge0$ and $\sigma\in B_k(M)$.
\end{pro}
\begin{proof}
Let $T=(D-1)_+$. Before projection, \eqref{low:eq:transport} and \eqref{low:eq:S-core} give the exact identity
\[
 R_{w,\sigma,T}(A_{\sigma,T}y)=w(y)\quad\text{a.e. on }K_\sigma.
\]
For $D\le1$ the partially prepared remainder also equals $w$ on $K_\sigma$, and use $T=0$, $A=\Id$. Let $f_R=R-\Pi^+R$ and $f_S=S-\Pi^+S$. By the finite-dimensional estimates and \eqref{low:eq:Rbound},
\[
 \norm{f_R}_\infty\le C_\eps(1+\norm w),\qquad
 \norm{f_S}_\infty\le C_\eps,
 \qquad\norm\zeta_\infty\le C\norm\zeta.
\]
Change variables on $A(K_\sigma)$ and apply Jensen on the original set. Since $\Vol(K_\sigma)\ge v_*$ and
$|\Vol(K_\sigma)^{-1}\int_{K_\sigma}w|\le v_*^{-1/2}\norm w_2$, this yields
\begin{equation}\label{low:eq:Jensen-core}
 \log\int_MKe^{4((1-s)\mathcal R_{u,D}+\Gamma_{D,\sigma}+\zeta)}\dd V_g
 \ge4T-C_\eps(1+\norm w+\norm\zeta).
\end{equation}

Equations \eqref{low:eq:Senergy}--\eqref{low:eq:Slow} and bounded spectral corrections give
\[
 \begin{aligned}
 \norm{\Gamma_{D,\sigma}}^2
 &=P[S,S]+\norm{\Pi_-S}^2\le\E(S)+C_\eta\\
 &\le(32\pi^2+\eta)kT+C_\eta.
 \end{aligned}
\]
For any $\delta>0$, positivity on $E^+$ gives
\[
 \norm{(1-s)\mathcal R+\Gamma}^2
 \le(1+\delta)\norm\Gamma^2+(1+\delta^{-1})\norm\mathcal R^2.
\]
The principal tolerance $\eta$ is chosen at the source-construction stage using the already fixed $\tau$. Choose it and a fixed $\delta>0$ so small that
\[
 (1+\tau)(1+\delta)(32\pi^2+\eta)k<4\kappa.
\]
This is possible by \eqref{low:eq:tau}. For $v\in E^+$, $\zeta\in E^-$ and $b\in\{0,\tau\}$, the quadratic part of $(J+b\Q)(v+\zeta)$ is $(1+b)\|v\|^2-(1-b)\|\zeta\|^2$.
Combine this formula, \eqref{low:eq:Jensen-core}, and \eqref{low:eq:Cend}. Young's inequality absorbs the linear $\norm\zeta$ term into half its negative quadratic term, and the linear $\norm w$ term into $C(1+\Q(u))$. This proves \eqref{low:eq:removal}. For the pure profile use $S(Ay)=2T$ directly and omit $R,w$ from the Jensen calculation, giving \eqref{low:eq:pure}. The bounded shift between $T$ and $D$ is absorbed into the constants.

There is also a source-free zero-depth convention needed at the sphere end:
set $\Gamma=0$ and $\mathcal R=w$ for any $w\in E^+$.
Jensen on $M$ gives
\[
 J((1-s)w+\zeta)\le\norm w^2-\norm\zeta^2
                  -\kappa\log((\min K)\Vol(M)).
\]
After enlarging $C_1$, this is precisely \eqref{low:eq:removal} at $D=0$,
without a barycenter or concentration hypothesis. The pure zero-depth
estimate follows in the same way.
\end{proof}

\subsection{The standard test map and its first composition}
Let $\chi_0(d_g(a,x))$ agree with distance near $a$ and be smoothly truncated to a constant before the cut locus. Define
\[
 G_{\Lambda,\sigma}(x)=\frac14\log\left(
 \sum_i t_i(\Lambda^{-2}+\chi_0(d_g(a_i,x))^2)^{-4}\right),
 \qquad B_{\Lambda,\sigma}=\Pi^+G_{\Lambda,\sigma},
 \quad \sigma=\sum_it_i\delta_{a_i}.
\]
These are functions of the measure and are continuous at all its faces. The uniform test estimate of Djadli--Malchiodi \cite[Lemma 4.2]{dm}, after a sufficiently small fixed distance cutoff, gives for any prescribed $\eta>0$
\begin{equation}\label{low:eq:standard-energy}
 \norm{B_{\Lambda,\sigma}}^2
 \le(32\pi^2k+\eta)\log\Lambda+C_\eta.
\end{equation}
The removal of the negative projection changes this bound by a bounded amount. To verify that fact, observe that $\norm{G_{\Lambda,\sigma}}_{L^1}\le C$: bound it above by the largest of the single-center logarithms and below by a fixed constant. Each single-center logarithm has bounded $L^1$ norm uniformly in $\Lambda,a$. Hence
\begin{equation}\label{low:eq:standard-correction}
 B_{\Lambda,\sigma}=G_{\Lambda,\sigma}+a_{\Lambda,\sigma},
 \qquad\norm{a_{\Lambda,\sigma}}_{C^2}\le C.
\end{equation}
Radial integration gives
\begin{equation}\label{low:eq:standard-mass}
 \log\int_MKe^{4B_{\Lambda,\sigma}}\dd V_g
 =4\log\Lambda+O(1).
\end{equation}
The constants are uniform on all of $B_k(M)$.

For a smooth function $f$ define the support-preserving reweighting
\[
 \mathcal T_f(\sigma)=\frac{e^f\sigma}{\int e^f\dd\sigma}.
\]
For $v\in E^-$ with $\norm v\le2R$, kernel integration gives
\begin{equation}\label{low:eq:standard-return}
 d_*\left(\nu_{B_{\Lambda,\sigma}+v},
 \mathcal T_{\log K+4a_{\Lambda,\sigma}+4v}(\sigma)\right)
 \le C_R/\Lambda.
\end{equation}
Indeed, in a test integral the $i$th summand is a radial kernel with total mass $c_4\Lambda^4+O(\Lambda^2)$ and first distance moment $O(\Lambda^3)$, uniformly in its center. Multiplication by a function with uniformly bounded $C^1$ norm and a positive lower bound changes its normalized weak limit to its value at that center. Equations \eqref{low:eq:standard-correction} and finite-dimensionality of $E^-$ provide precisely these uniform bounds. Summing with $t_i$ preserves the estimate independently of collisions and small weights.

\begin{pro}\label{low:prop:first}
For large $L$ there is a continuous $f_L:Y\to V(4L)$ such that $p_0f_L\simeq\Id_Y$.
\end{pro}
\begin{proof}
For $k\ge1$, $\bar m=0$, take $f_L(\sigma)=B_{\Lambda,\sigma}$. Equations \eqref{low:eq:standard-energy}--\eqref{low:eq:standard-mass} and \eqref{low:eq:tau} place it in $V(4L)$ for large $\Lambda$. Lemma~\ref{low:lem:ANR}, \eqref{low:eq:standard-return}, and the path $\mathcal T_{s(\log K+4a_{\Lambda,\sigma})}(\sigma)$ give the first composition.

Suppose $\bar m>0$. Choose $q:[0,1]\to[0,1]$ equal to one on $[0,1/2]$ and zero near one, and put
\begin{equation}
 f_L([\sigma,r,\xi])=q(r)B_{\Lambda,\sigma}+Nr\xi.
\end{equation}
It descends to the join. On $r\le1/2$, \eqref{low:eq:standard-energy}--\eqref{low:eq:standard-mass} give
\[
 (J+\tau\Q)(f_L)\le-c\log\Lambda+C
                  -(1-\tau)(Nr)^2+C Nr
 \le-c\log\Lambda+C'.
\]
Choose $\Lambda$ to make this below $-4L$ and to meet the uniform return threshold in \eqref{low:eq:standard-return} for $\norm v\le2R$. On $r\ge1/2$, the positive part for this fixed $\Lambda$ has bounded norm, and Jensen gives $Z(f_L)\ge(\min K)\Vol(M)$ since $f_L$ has mean zero. Choose $N\ge4R$ sufficiently large that
\[
 (J+\tau\Q)(f_L)\le C_\Lambda-(1-\tau)N^2/4\le-4L.
\]
These choices are sequential and compatible.

The returned join coordinate is exactly $\chi(Nr)$, and its sphere direction is $\xi$ whenever it matters. If $\chi(Nr)<1$, then $Nr<2R$ and $r<1/2$, so the positive part is the full $B_{\Lambda,\sigma}$. Equations \eqref{low:eq:standard-return} and Lemma~\ref{low:lem:ANR} homotope the returned barycenter to
$\mathcal T_{\log K+4a_{\Lambda,\sigma}+4Nr\xi}(\sigma)$ while keeping $\chi(Nr)$ fixed. Interpolating the exponent in this reweighting to zero then returns it to $\sigma$. At $\chi(Nr)=1$ the barycenter is forgotten, so these homotopies extend continuously over the collapsed region. At $r=0$ they are independent of $\xi$. Finally
\[
 [\sigma,\chi(Nr),\xi]\longmapsto
 [\sigma,(1-s)\chi(Nr)+sr,\xi]
\]
is a homotopy to the identity on the join, with both quotient ends respected.

For $m=1$, $\bar m>0$, take $f_L(\xi)=N\xi$. Jensen and the negative quadratic term give its inclusion for large $N$, and $p_0f_L=\Id$ exactly.
\end{proof}

\subsection{The reverse homotopy on the reinforced sublevel}
Put $V_L=V(4L)$ and $X=J^{-4L}$. In this section we construct
\begin{equation}\label{low:eq:Hgoal}
 H_L:V_L\times[0,1]\longrightarrow J^{-2L},\qquad
 H_L(u,0)=u,\quad H_L(u,1)=s_L(p_0u),
\end{equation}
for a test map $s_L:Y\to V_L$ formed from $\Gamma$.

Fix $0<\eps<\tau/2$ in Proposition~\ref{low:prop:compression}, then choose its source data and neighborhood. Increase $L$ to meet Lemma~\ref{low:lem:concentration}, Proposition~\ref{low:prop:deformations}, and $C_{\eps,R}\le L$.

Choose continuous $a,b:[0,1]\to[0,1]$ with
\[
 a=1\text{ on }[0,1/3],\quad a=0\text{ on }[2/3,1],
 \qquad b(0)=0,\quad b=1\text{ on }[1/3,1].
\]
Take $b$ identically zero near zero. In particular, $a(t)<1$ implies $b(t)=1$. Let $c,a_*>0$ and $C_1,C_2$ be common constants in Proposition~\ref{low:prop:removal}, using $J\le J+\tau\Q$ for the pure profile. Choose
\begin{equation}\label{low:eq:choices}
 A_0\ge 2C_1/c+1,\qquad
 a_*C_*^2/4\ge C_1+C_2+4,
\end{equation}
and choose $T_L,N_L$ large enough that
\begin{equation}\label{low:eq:test-choices}
 cT_L/2\ge4L+C_2+1,\qquad
 a_*N_L^2\ge4L+C_2+1.
\end{equation}
The pure estimate proves that
\begin{equation}
 s_L([\sigma,t,\xi])=
 \Gamma_{a(t)T_L,\sigma}+N_Lb(t)\xi
\end{equation}
lies in $V_L$. Indeed, the upper bound in \eqref{low:eq:pure} is
at most $-cT_L/2+C_2$ when $a(t)\ge1/2$, and at most
$-a_*N_L^2+C_2$ otherwise since then $b(t)=1$.
The formula respects both join identifications. With no negative space set $s_L(\sigma)=\Gamma_{T_L,\sigma}$.

Fix $u=w+z\in V_L$. In the join case write $p_0u=[\sigma,t,\xi]$ and set $q=a(t)$. When $E^-=0$, set $q=1$ and omit the angular data. In both cases put
\begin{equation}
 U=\Q(u),\qquad T(u)=T_L+A_0(1+U),\qquad D=qT(u).
\end{equation}
In the join case, $q>0$ implies $t<2/3<1$, so $\norm z<2R$ and the source data are defined. With $E^-=0$, Lemma~\ref{low:lem:concentration} supplies the source data directly. If $q=0$ no barycenter is used and the compression is the identity.

First compress $w$ at fixed $z$ by Proposition~\ref{low:prop:compression}.
Throughout this path $J\le-4L-(\tau-\eps)U+C_{\eps,R}\le-3L$.
At the endpoint write the positive part as $\mathcal R_u+\Gamma_{D,\sigma}$,
with $(\mathcal R_u,\Gamma)=(w,0)$ if $q=0$.

When $\bar m>0$, put $r=\|z\|$ and
$S=\max\{r,C_*\sqrt{L+1+U}\}$.
Increase the negative radius linearly to
$r_* =r+(1-q)(S-r)$ along $z/r$, keeping the positive part fixed.
This is continuous at $z=0$ since $q=1$ near zero, and descends
by \eqref{low:eq:ray} whenever $q<1$, since then $r>R$.
With no negative space use $q=1$ and $r_*=0$.

At this radius contract $\mathcal R_u$ linearly to zero. If $q\ge1/2$,
\eqref{low:eq:removal} bounds $J$ by
$-cT_L/2+(C_1-cA_0/2)(1+U)\le-2L$. If $q<1/2$, then $r_*\ge S/2$
and the corresponding bound is
$C_1(1+U)-a_*C_*^2(L+1+U)/4\le-2L$.
Next vary the pure-profile depth linearly from $qT(u)$ to $qT_L$,
and finally vary the radius linearly from $r_*$ to $N_L b(t)$.
For $q\ge1/2$ the depth on both paths is at least $T_L/2$.
For $q<1/2$ it is the negative radius that controls both paths:
$b(t)=1$ and the radius is at least $\min\{S/2,N_L\}$.
Thus \eqref{low:eq:pure} and \eqref{low:eq:choices}--\eqref{low:eq:test-choices}
keep both paths in $J^{-2L}$. Their endpoint is $s_L(p_0u)$.
Near the sphere end $q=0$ and all profile maps are independent of
$\sigma$. At a transition to $q=0$, $D=qT(u)\to0$ for converging
inputs. On $D\le1$ only the preparation is used, multiplied by $D$,
with locally bounded norm by \eqref{low:eq:prep-est} and the
clamped-ball estimate. Near $z=0$, $q=1$, $r_*=r$ and $b(t)=0$,
so the final radius change is scalar multiplication of $z$.
This proves continuity of \eqref{low:eq:Hgoal}.
\medskip\noindent\emph{The one-bubble case.}
Suppose $\bar m>0$. For sufficiently large $L$, Lemma~\ref{low:lem:concentration} gives $r=\norm z>2R$ throughout $V_L$. Increase $r$ to
\[
 S(u)=\max\{r,C\sqrt{L+1+\norm w^2}\}
\]
along its ray; this decreases $J$ by \eqref{low:eq:ray}. Remove $w$ linearly. Jensen on $M$ gives the uniform bound
\[
 J((1-s)w+S(u)\xi)
 \le\norm w^2-S(u)^2-\kappa\log((\min K)\Vol(M))\le-2L
\]
for sufficiently large fixed $C$. Finally move the radius from $S(u)$ to a fixed $N_L$ with $(1-\tau)N_L^2$ sufficiently large. With positive component zero the same Jensen estimate controls this path, and $s_L(\xi)=N_L\xi$ lies in $V_L$. This gives \eqref{low:eq:Hgoal}.

If $\bar m=0$, the ordinary subcritical Adams inequality makes $J+\tau\Q=(1+\tau)J_{t_1}$ bounded below, so $V(A)$ is empty for large $A$. Proposition~\ref{low:prop:deformations} then forces $X_A$ to be empty as well.

\subsection{Both compositions and stability of the level}
\begin{proof}[Proof of Lemma~\ref{eq:topnegative}]
The case $m=1$, $\bar m=0$ was settled above. In the other cases
let $R_L:X=J^{-4L}\to V_L$ and $D_L:J^{-2L}\to X$ be the
strong deformation retractions of Proposition~\ref{low:prop:deformations}.
Put $p=p_0R_L$, and view $s_L,f_L$ as maps into $X$.
Since $R_L$ fixes $V_L$, Proposition~\ref{low:prop:first} gives
$pf_L\simeq\Id_Y$. Applying $D_L$ to \eqref{low:eq:Hgoal} fixes
both endpoints, so after precomposition by $R_L$ we obtain
$\Id_X\simeq s_Lp$. Hence
$f_L\simeq s_Lpf_L\simeq s_L$ and $ps_L\simeq pf_L\simeq\Id_Y$.
Renaming $4L$ proves the asserted homotopy type at every sufficiently
negative level. Stability under inclusion is the second assertion of
Proposition~\ref{low:prop:deformations}.
\end{proof}

\section{Morse lemma at infinity for \texorpdfstring{$J$}{J}}
\label{eq:morseleminf}
We compare the reduced energy with a quadratic form at finite
scale, following \cite{ccm,abl}. The end blocks lie in the open,
separated tube of Section~\ref{eq:findim}; the smaller natural
neighborhood tests entry of exact sequences.

\begin{lem}[Morse lemma at infinity]\label{eq:morleminf}
Assume $(ND)$ and let $A^0\in\Crit(\mathcal F_K)$.
On a sufficiently small finite-scale neighborhood there are $C^2$
coordinates
\begin{equation}
 (\alpha,A,\lambda,\beta,w)
       \longmapsto(\xi,\eta_0,B,b),\qquad b>0,
\end{equation}
with exact expression
\begin{equation}
 J=c_\infty-|\xi|^2+\|\eta_0\|^2+|B|^2
                         -\operatorname{sgn}l_K(A^0)b^2.
\end{equation}
The negative variable $\xi$ comprises the negative location, relative
mass and spectral directions; $B\in\R^m$ is the amplitude variable
and $\eta_0$ comprises the other location directions and the positive
fiber. One has $b\asymp\Lambda^{-1}$ and
\begin{equation}\label{eq:fullindex}
 \dim\xi=4m-\Morse(\mathcal F_K,A^0)+(m-1)+\bar m
                  =i_\infty(A^0)+\bar m.
\end{equation}
The domains include nested blocks with
$(1+\theta)|B|^2$ bounded by a sufficiently small fixed number,
where $\theta=\log\Lambda$. No extension of the coordinate
derivatives to $b=0$ is used.
\end{lem}
\begin{pf}
First use the positive-fiber Morse change and then the finite
stationary blocks of Proposition~\ref{prop:stationary-mass-reduction}.
The ordinary parameter-dependent Morse lemma at each finite scale
splits the amplitude, spectral and relative variables exactly.
Their normalized Hessians have uniform inverses. Taylor's integral
formula and its square-root factorization therefore give changes
with uniformly comparable finite radii. The amplitude graph has
$|\alpha-1|\log\lambda=o(1)$; its displacement fits inside nested
logarithmic tubes. This leaves $j_\kappa(A,\theta)$.
Choose linear location coordinates $x=(x_-,x_+)$ which put the
quadratic Taylor polynomial of $-8\pi^2\mathcal F_K$ at $A^0$
in the form $-|x_-|^2+|x_+|^2$, and put
$b=(2\pi^2|l_K(A^0)|)^{1/2}e^{-\theta}$.
The scalar error relative to
$c_\infty-|x_-|^2+|x_+|^2-\operatorname{sgn}l_K(A^0)b^2$
satisfies, with $d=|x|^2+b^2$,
\begin{equation}
 |R|+|D_\theta R|+|DR[W_c]|\le\varepsilon d,
 \qquad |D_xR|\le\varepsilon\sqrt d,
\end{equation}
where $W_c=(x_-,-x_+,-\epsilon b)$ and
$\epsilon=-\operatorname{sgn}l_K(A^0)$.
Indeed the location Taylor error is $O(|x|^3)$ with derivative
$O(|x|^2)$, and the errors in
\eqref{eq:stationary-scalar-errors} are
$O(e^{-2\theta}|x|^2+(1+\theta)^2e^{-3\theta})$;
replacing $l_K(A)$ by $l_K(A^0)$ contributes
$O(|x|e^{-2\theta})$. Their first derivatives have the stated
bounds by \eqref{eq:stationary-center-errors}.
Shrink the coordinate radii first and then increase the scale
threshold. Proposition~\ref{eq:C2-end-expansion} now gives the
exact scalar comparison. It fixes the already split amplitude,
spectral, relative and fiber variables. Its logarithmic displacement
is bounded, so the nested amplitude radii remain admissible.
At finite scale the integral Hessians of the fiber and fast blocks
have two continuous parameter derivatives: their location dependence
comes from the smooth transported forms and the $C^{3,\nu}$ leading
mass coordinates. Proposition~\ref{eq:C2-end-expansion} applies to the
$C^2$ stationary scalar. The signs give \eqref{eq:fullindex}.
We record bounds needed in the global argument. If $\Psi_s$ is
the flow of $W_c$, write the comparison as
$\Phi(u)=\Psi_{T(u)}u$. Implicitly differentiating
$J_c(\Psi_Tu)=F_0(u)$, whose $T$ derivative has magnitude at
least $cd$, gives
\begin{equation}\label{eq:comparison-time-derivatives}
 |T|+|D_\theta T|\le C\varepsilon,
 \qquad |D_xT|\le C\varepsilon/\sqrt d.
\end{equation}
Thus an ordinary center derivative may grow like $b^{-1}$.
No uniform ordinary second derivative at the omitted face follows
or is needed.
\end{pf}

\begin{pro}[Local descending fields and their ends]
\label{eq:conspseudograd}
In the coordinates of Lemma~\ref{eq:morleminf}, let
\begin{equation}
 W_0=(\xi,-\eta_0,-B,-\epsilon b),\qquad
 \epsilon=-\operatorname{sgn}l_K(A^0).
\end{equation}
Push this field to the Hilbert space and multiply it by
$\Theta=(1+\|D\Xi W_0\|)^{-1}$, where $\Xi$ is the inverse
finite-scale chart. The resulting field $W$ is bounded and locally
Lipschitz, and
\begin{equation}\label{eq:pseudoexact}
 -DJ[W]=2\Theta
       (|\xi|^2+\|\eta_0\|^2+|B|^2+b^2)>0.
\end{equation}
Its unbounded trapped positive trajectories occur precisely when
$l_K(A^0)<0$ and $\xi=0$. They tend to $A^0$ in the reduced
coordinates and eventually belong to every sufficiently small
natural neighborhood. If $l_K(A^0)>0$, every forward trajectory exits the local block in finite coordinate time.
\end{pro}
\begin{pf}
All charts are $C^2$ at finite scale, so the pushforward and its
normalization are locally Lipschitz. The chain rule proves the
descent identity. In coordinate time $\sigma$ the equations are
\[
 \xi=e^\sigma\xi(0),\quad
 (\eta_0,B)=e^{-\sigma}(\eta_0(0),B(0)),\quad
 b=e^{-\epsilon\sigma}b(0).
\]
For $\epsilon=1$, a nonzero unstable coordinate leaves the block
in finite coordinate time; if it is zero all stable coordinates
tend to zero and $b\to0$. The weighted amplitude radius decreases
once the scale threshold is large. For $\epsilon=-1$, $b=e^\sigma b(0)$ reaches the upper scale
bound in finite coordinate time unless a different face is reached first. A finite interval of coordinate time has finite positive
Hilbert time, because its trajectory is contained in a finite-scale
chart and the normalization has a positive minimum on that compact
orbit segment. Conversely $\Theta\le1$ prevents $b=0$ in finite
Hilbert time. If a trapped orbit had bounded coordinate time, its
finite-scale limit would give a positive lower bound for $\Theta$,
a contradiction. Thus the formulas describe its full positive tail.
We verify entry in the ambient Hilbert norm. On a trapped orbit
$b=b(0)e^{-\sigma}$ and $d=e^{-\theta}\asymp b$. The split fast
coordinates are $O(e^{-\sigma})$. At fixed $(A,\theta)$ their
stationary values in the normalized variables of
Proposition~\ref{prop:stationary-mass-reduction} are $O(d)$.
The definite Hessian in each successive block bounds displacement
from its partial stationary graph by the norm of its split variable;
the graphs have bounded slopes in the remaining normalized fast
variables by implicit differentiation and the uniform block inverses.
Working backwards through the blocks, using the residual bound in Proposition~\ref{eq:expansionJ1}, gives
\[
 \sqrt{1+\theta}\,|\alpha-1|+|r|+|\beta|+\|w\|
       \le C(d+e^{-\sigma}).
\]
Since $\|\varphi_i\|\le C\sqrt{1+\theta}$, this gives convergence
to the pure bubble sum in norm.

For $\|h\|=1$, let $m_i(h)=\int h\,d\mu_i$. The source equation
gives $|m_i(h)|\le C\sqrt{1+\theta}$.
On each core split $h=m_i(h)+(h-m_i(h))$. The probability of
the core is $p_i^0+O(d+\|w\|)$ by \eqref{eq:coarse-mass-with-fiber},
where $p_i^0=e^{r_i}/\sum_j e^{r_j}$. For the centered term
the normalized density comparison in Lemma~\ref{lem:coarse-core-profile}
and \eqref{eq:centered-Lp-bound} give an error
$O(d+|\alpha-1|+\|w\|)$ relative to the source integral:
use Cauchy--Schwarz for the density difference and
H\"older with \eqref{eq:centered-exponential-bound} for the tilt
$e^{4w}-1$. The source tails and the exterior exponential mass cost
$O(d^2\sqrt{1+\theta})$ by the same core estimates and ordinary Adams.
Subtracting the source terms $32\pi^2\sum_i\alpha_i m_i(h)$
in $DJ(u)[h]$, and bounding the spectral and fiber terms by
$C(|\beta|+\|w\|)$, gives
\[
 \|\nabla^P J(u)\|\le C\sqrt{1+\theta}
        (d+|r|+|\alpha-1|+|\beta|+\|w\|)\longrightarrow0 .
\]
Together with separation and scale comparability this gives natural
entry on the trapped tail.
\end{pf}

\begin{cor}\label{eq:loccritinf}
Under $(ND)$, the critical points at infinity of the descending field
constructed below are indexed by $A\in\mathcal F_\infty$. Their
levels and indices are
\begin{equation}
 c_\infty(A)=C_m-8\pi^2\mathcal F_K(A),\qquad
 \iota_\infty(A)=i_\infty(A)+\bar m.
\end{equation}
\end{cor}
Proposition~\ref{eq:conspseudograd} gives the local statement.
The excursion estimate in the proof of
Proposition~\ref{eq:global-handle-filtration} gives exhaustion,
including when genuine critical points are degenerate.

For the blocks below put $\vartheta=\log(b_0/b)$, where
$b_0=(2\pi^2|l_K(A^0)|)^{1/2}$ is fixed. This new logarithmic
scale differs from the original mass coordinate $\theta$ by a
uniformly bounded quantity. Its directional derivatives have the
bounds in \eqref{eq:comparison-time-derivatives}. In the normal
field one has exactly $\vartheta'=1$ at a negative-sign end.

\begin{cor}[Local topological jump at infinity]
\label{eq:local-jump-infinity}
For $A^0\in\mathcal F_\infty$ the local exit pair has homology
\begin{equation}
 H_q(B,B^-)\simeq
 \begin{cases}\Z_2,&q=\iota_\infty(A^0),\\0,&q\ne \iota_\infty(A^0).
 \end{cases}
\end{equation}
It has the homotopy type of
$(D^{\iota_\infty(A^0)},S^{\iota_\infty(A^0)-1})$.
\end{cor}
\begin{pf}
Put $d_u=\dim\xi=\iota_\infty(A^0)$. Write
$J-c=-|\xi|^2+\|\eta_0\|^2+|B|^2+b^2$ and set
\begin{equation}\label{eq:fixed-terminal-block}
 h=|\xi|^2,\qquad
 g=\|\eta_0\|^2+(1+\vartheta)|B|^2+b^2,
 \quad B_{R,r}=\{h\le R^2,\ g\le r^2,\ b>0\}.
\end{equation}
Choose $R>r$ and $0<\delta<R^2-r^2$.
The local pair is the intersection of this block with
$J-c\le\delta$, with exit set the union of its lower level
$J-c\le-\delta$ and $h=R^2$. Contracting the amplitude $B$ to zero decreases
both the energy and $g$, and preserves that exit set. Thereafter
the stable fiber $v=(\eta_0,b)$ ranges over a half-ball.
For $\rho=|\xi|$ set $a(v)=\min(R,\sqrt{\delta+\|v\|^2})$;
membership in the exit set is exactly $\rho\ge a(v)$.
Choose a continuous nondecreasing $\psi$ which is zero on
$[0,1/2]$ and one on $[1,\infty)$. The radial homotopy
\[
 \rho_t=\rho+t\psi(\rho/a(v))(R-\rho)
\]
is continuous at $\xi=0$, decreases the energy and sends the
exit set to $|\xi|=R$. Next contract $v$ linearly to
$v_0=(0,\epsilon_0)$ with $0<\epsilon_0<\min\{r,\sqrt\delta\}$.
For fixed $\xi$ its allowed set is an intersection of two balls
and the open half-space $b>0$, hence convex. This gives maps and
inverse homotopies of pairs to $(D_R^{d_u},S_R^{d_u-1})$.
For $d_u=0$ the exit set is empty and the half-ball is contractible.
For the exit collar, on the neighborhood $\rho>a(v)/2$
use $\rho_t=(1-t)\rho+t\max\{\rho,a(v)\}$, keeping $v$
fixed. It fixes the exit set pointwise and retracts this neighborhood
onto it. With the amplitude present replace $\|v\|^2$ in $a$
by $\|\eta_0\|^2+|B|^2+b^2$ and keep all stable coordinates
fixed. Radial increase preserves the upper sublevel and the block.
A cutoff supported in $\rho>a(v)/2$ gives the associated
neighborhood deformation pair; hence the exit inclusion is a
cofibration. These constructions
remain within the weighted amplitude tube because that variable
was contracted first.
\end{pf}

\begin{pro}[Global finite Morse filtration]
\label{eq:global-handle-filtration}
Assume $(ND_M)$. Let $a<b$ avoid all genuine and infinite critical levels. There is a finite filtration
\begin{equation}\label{eq:finite-morse-filtration}
 J^a=F_0\subset F_1\subset\cdots\subset F_N\simeq J^b
\end{equation}
whose successive relative attachments are the ordinary Morse cells
and the local exit pairs above. At a level containing several
objects the relative homology is the direct sum of their local
groups. The same construction gives a single bounded descending
field throughout a fixed bounded energy range.
\end{pro}
\begin{pf}
We construct the deformation on the complement of the local blocks. Compactness follows from
Corollary~\ref{cor:exact-terminal-entry}; under $(ND_M)$ the
genuine critical set is finite. The set of reduced ends is finite
by separation and $(ND)$. Choose disjoint ordinary Morse blocks
and, at every negative-sign end, three nested blocks
$B_i^0\subset B_i^-\subset B_i^+$ of
\eqref{eq:fixed-terminal-block}, with strict margins at their finite
faces. In coordinate time their fields obey
\begin{equation}\label{eq:block-face-control}
 h'=2h,\qquad g'\le-g,\qquad J'=-2d,
 \quad d=|\xi|^2+\|\eta_0\|^2+|B|^2+b^2.
\end{equation}
Indeed $\vartheta'=1$ and
$((1+\vartheta)|B|^2)'=(-2+(1+\vartheta)^{-1})(1+\vartheta)|B|^2$.
Choose a window $[c-2e,c+2e]$ and radii so that
$R_-^2>2e+r_+^2$ and $R_0^2+r_0^2<e/2$.
Every unstable exit from $B_i^-$ is below $c-2e$, whereas
$B_i^0$ has energies within $e/2$ of $c$. The other faces point
strictly inward. Ordinary blocks have the identical signs with
the scale and amplitude weight omitted.

\emph{An adapted auxiliary height.}
For the second-order construction see \cite[Sections~5.4--5.6]{ahwz}.
Write $Q=\|u\|^2$. Choose $R$ with all genuine critical points
in $\{\|u\|<R\}$, and choose smooth $f$ with $f'=0$ on
$[0,4R^2]$, $f'=1$ on $[9R^2,\infty)$, $0\le f'\le1$ and
$f(s)\ge1+s$. Increase the end thresholds beyond $3R$.
In a negative-sign end patch put $k_0=32\pi^2m$ and use the
\emph{original} common mass coordinate $\theta$ of
Proposition~\ref{prop:stationary-mass-reduction}. With $V$ the exact
positive-fiber variable, set
\[
\begin{aligned}
 q_i&=k_0\theta+\|V\|^2, &
 Q_*&=f(Q)+C_*+\sum_i\chi_i\Delta_i,\\
 \Delta_i&=q_i-Q
   =k_0\theta-Q(U)+\|V\|^2-\|w\|^2 .
\end{aligned}
\]
Use disjoint supports, with smooth finite cutoffs in
$A,r,\beta,(1+\theta)(\alpha-1)$ and a lower scale cutoff, and
a separate cutoff in $\|w\|^2$. Take them equal to one on nested
smaller patches containing $B_i^+$. Here the raw and split patches
can be nested uniformly. In fact split amplitudes first at fixed
$(A,\theta,r,\beta)$: their raw Hessian is uniformly comparable to
$(1+\theta)I$ and their gradient at $\alpha=1$ is
$O(|\beta|+(1+\theta)^C e^{-\theta})$ by the fixed-mass formula
and the fiber bounds below. Taylor's positive square root gives
$|B|\asymp\sqrt{1+\theta}\,|\alpha-\alpha_*|$ relative to that
amplitude graph. Thus the raw weighted amplitude is bounded by
$C(\sqrt{1+\theta}|B|+|\beta|+o(1))$, and the converse bound
holds with the same terms interchanged. The spectral and relative
blocks have bounded inverses and value changes comparable to squared
displacements by their signed Hessians; they can be split successively,
keeping $B$ fixed. Their stationary centers tend to zero at
$r=\beta=0$ by the estimates of Proposition~\ref{prop:stationary-mass-reduction}.
The scalar comparison changes the logarithmic scale by a bounded
amount and changes each location coordinate by a bounded factor.
Choosing nested small radii in this order gives the asserted supports.
The fiber cutoff is constant on a ball containing all fiber stationary
points with a fixed margin. All choices are made before sending
$\theta$ to infinity.

Write $a=\alpha-1$ and $d=e^{-\theta}$. Substitution of
\eqref{eq:mass-compensated-directions} and the leading masses into the
quadratic source energy gives, at fixed raw $(A,r,\beta,\alpha)$,
\begin{equation}\label{eq:auxiliary-end-height}
 Q(U)=32\pi^2\theta\sum_j\frac{\alpha_j^2}{2\alpha_j-1}
                +B_Q(A,r,\beta,\alpha)+O((1+\theta)^C d^2).
\end{equation}
Here $B_Q$ and its first derivatives are bounded on the raw patch.
The finite spectral correction from $P_g^+$ is a sum of squares
of smooth source moments. The error estimate holds after a first
raw derivative, allowing a larger fixed power of $1+\theta$:
the differentiated kernel and normalized mass calculations in
Proposition~\ref{prop:stationary-mass-reduction} apply at nonunit
amplitudes with the integrable log weight there. In particular
$k_0\theta-Q(U)$ is bounded because $\theta|a|$ is bounded.
Both squared fiber norms in $\Delta_i$ are bounded, so a fixed
$C_*$ gives $1+Q\le Q_*\le C(1+Q)$.
Near each block $Q_*=q_i+\mathrm{constant}$. Along $W_0$,
$|Dq_i[W_0]|\le C(1+\|V\|^2)$: the fast splittings preserve
$\theta$, and \eqref{eq:comparison-time-derivatives} gives
$|D\theta[W_0]|\le C$ since the location velocity is $O(|x|)$
and $|x|/\sqrt{|x|^2+b^2}\le1$. For this computation identify the moving positive fibers isometrically
with a reference fiber at finite parameters. Such identifications
are obtained by parallel transport of their smooth orthogonal
projections along parameter paths in the coordinate patch
(the generator is $[\dot\Pi,\Pi]$). They preserve the exact squared
norm and its radius. In these coordinates $V'=-V$. This proves the height bound on every gluing collar.

Consider the actual modified family $J_t^*=tJ+(1-t)Q_*$.
It has compactness for bounded approximate-critical sequences,
uniformly for $t$ close to one. To verify this, use
$\Delta_i=k_0\theta-\mathcal J(p)-I(u)$. On bounded parts of a chart, the scales and finite parameters range
over a compact set. To see that their gradients have relatively
compact image, differentiate the nearest-point equations
$\langle u-U(p),U_j(p)\rangle_P=0$, where $U_j=\partial_jU$.
Their parameter matrix is
$M_{jk}=\langle U_j,U_k\rangle_P-\langle w,U_{jk}\rangle_P$.
On the chosen tube its inverse is uniformly bounded in normalized
coordinates by \eqref{eq:uniform-tubular-derivatives} and the small
fiber radius. Therefore $\nabla p_j=\sum_k(M^{-1})_{jk}U_k$
has relatively compact range on each bounded part of the chart,
by compactness of the tangent-vector families there. The last term has
compact gradient by Lemma~\ref{low:lem:compact-gradient}.
A derivative of the fiber cutoff can add a bounded scalar multiple
of $u$, because $\|w\|^2=Q-Q(U)$. Consequently
\[
 \nabla J_t^*=2\{t+(1-t)a(u)\}u+K_t(u),
\]
where $a$ is bounded below and the $K_t$ are collectively compact
on bounded sets. For $t$ sufficiently close to one the scalar
coefficient is bounded below by a positive number. This proves
the stated compactness by extraction and solving for $u$.

Consider exact critical points of $J_t^*$ with $t\uparrow1$ and
$\|u\|\to\infty$. We prove entry into the inner blocks. Outside the height-cutoff supports the
critical equation is a positive multiple of the original reinforced
equation, with effective parameter
$t/[t+(1-t)f'(Q)]$; on unbounded sequences it is exactly $t$.
Corollary~\ref{cor:exact-terminal-entry} applies there.
Inside a support we already have a negative-sign end chart.
Set $c_t=1-t$. Coercivity first solves its fiber equation uniquely.
This includes the fiber-cutoff region: its additional term is
$c_t\Delta_iD_w\chi_i$, with uniformly bounded first derivative
on the fixed fiber ball. Coercivity gives
$\|w_t-\bar v\|\le Cc_t$ there. Since $\bar v$ lies in a
strictly smaller ball, this puts every such solution where the
fiber cutoff is identically one, for $t$ sufficiently close to one.
All remaining cutoffs depend only on the finite parameters.
Using $\|V\|^2=J(U+w)-\mathcal J(p)$, that equation is
\[
 (t+c_t\chi)\Pi_E DJ(U+w)+2c_t(1-\chi)w=0.
\]
Put $H(p)=Q(U)+\chi(k_0\theta-Q(U))$, $a=\alpha-1$,
$d=e^{-\theta}$ and $u_0=|a|+d$. At $w=0$ the fiber gradient
in the displayed equation is $O(u_0)$ by Proposition~\ref{eq:expansionJ1}.
Uniform coercivity gives $\|w\|+\|\bar v\|\le Cu_0$ at a fiber
critical point. In the coordinates $w=T_pz$ of
Proposition~\ref{prop:stationary-mass-reduction} write
$D(p,z)=J(U+w)-J(U)$ and $D_*(p)=\mathcal J(p)-J(U)$.
In this chart the full functional is, up to a constant,
\[
 J_t^*=tJ(U)+c_tH(p)+(t+c_t\chi)D(p,z)
          -c_t\chi D_*(p)+c_t(1-\chi)\|T_pz\|^2 .
\]
At a critical point we take partial derivatives at fixed $z$.
This is also valid in the material coordinates: the projected fiber
equation has an elliptic principal part, a smooth finite-dimensional
constraint term and an exponential source in every finite $L^p$
by Adams' inequality. Thus the stationary fiber vector is in $W^{4,p}$
for each finite $p$, and its pullback can be differentiated in $H^2$.

Denote the last three terms by $R_t$. We claim
\[
 |\partial_\theta R_t|\le Cu_0^2,\qquad
 |D_{A,r,\beta}R_t|\le Cu_0,\qquad
 |D_\alpha R_t|\le C\{u_0+(1+\theta)u_0^2\}.
\]
Indeed, Taylor expansion of $D(p,z)$ at $z=0$ gives a linear
residual $f_p[z]$ and an integral Hessian applied to $(z,z)$.
The centered-density estimates in
Proposition~\ref{prop:stationary-mass-reduction} give
$\|f_p\|+\|\partial_\theta f_p\|=O(u_0)$ and
$\|D_{A,r,\beta}f_p\|=O(1)$.
A raw amplitude derivative inserts an integrable radial logarithm
and individual log-scale derivatives with coefficients $O(1+\theta)$
by \eqref{eq:mass-compensated-directions}. In the relative radial
factor $(1+|y|^2)^{-4(\alpha_i-1)}$, a log-scale derivative at fixed
$\xi$ inserts $-8(\alpha_i-1)|y|^2/(1+|y|^2)$, where
$y=\lambda_i\xi$. The normalization subtracts its mean, and the
smooth spatial errors have weighted $L^2$ size $O(d)$ by the
same kernel bounds as in \eqref{eq:local-amplitude-comparison}. Thus $\|D_\alpha f_p\|=O(1+(1+\theta)u_0)$.
The integral Hessian and the transported squared norm have form
derivatives $O(1)$ in the first directions and $O(1+\theta)$
in raw amplitudes. At $\|z\|=O(u_0)$ these bounds prove the stated
orders for $D$ and, by fiber stationarity, for $D_*$. Both values
are $O(u_0^2)$. Derivatives of $\chi$ cost respectively
$O((1+\theta)^{-1})$, $O(1)$ and $O(1+\theta)$, proving the bounds for $R_t$.
Finally \eqref{eq:auxiliary-end-height} gives
$H_\theta=k_0+O(|a|^2+(1+\theta)^{-1})+o(1)$, uniformly positive.

In the resonant bare energy the mass logarithm cancels the term
$k_0\theta$, leaving
\[
 J(U)=32\pi^2\theta\sum_i\frac{a_i^2}{2\alpha_i-1}
              +B_J(A,r,\beta,\alpha)+O((1+\theta)^C d^2),
\]
where $B_J$ has bounded derivatives,
$D_\alpha B_J(A,r,0,1)=0$, and
\[
 B_J(A,r,\beta,1)=C_m-8\pi^2\mathcal F_K(A)
       -\kappa\log\big(m^{-1}\textstyle\sum_i e^{r_i}\big)
       +\sum_j\mu_j\beta_j^2 .
\]
These follow by substitution in $P_0-\kappa\log\sum e^{x_i}$.
At an unbounded auxiliary critical sequence the scale equation
$0=t\partial_\theta J(U)+c_t H_\theta+\partial_\theta R_t$
and $|a|\le C/(1+\theta)$
therefore give $c_t=O((1+\theta)^{-2})$. In particular
$c_t(1+\theta)\to0$, even in the amplitude-cutoff transition.
The other equations can now be passed to the limit. The height
derivatives there are bounded in $A,r,\beta$ and $O(1+\theta)$
in $\alpha$. The spectral equations give $\beta\to0$ by
invertibility of $\operatorname{diag}(\mu_j)$. The relative
equations on $\sum r_i=0$ give $r\to0$ since equal softmax
probabilities imply equal components. The center equations give
$D\mathcal F_K(A)\to0$, hence $A\to A^0$ in the chosen isolated
patch. The amplitude equations give
$64\pi^2\theta a_i=o(1)$, since
$D_\alpha B_J\to0$. Also $\|w_t\|\to0$. Thus all raw cutoffs
are eventually one, and the block comparison above puts the
sequence in $B_i^0$.

Bounded exact sequences with $t\to1$ have a subsequence converging
to a genuine critical point; on the central ball
$J_t^*=tJ+\mathrm{constant}$. The bounded and unbounded alternatives
therefore give a fixed $\delta>0$ such that every exact auxiliary
critical point for $1-\delta\le t\le1$ lies inside a smallest
block $B_i^0$. In the exterior of the central ball this conclusion
uses only the end blocks and $(ND)$.

\emph{Convex gluing and finite stopping.}
Use the angle construction of Lemma~\ref{eq:localized-lucia} with
$X=\nabla J$ and $Y=\nabla(Q_*-J)$. The algebra is unchanged:
its zeros are precisely exact critical points of $J_t^*$ for
$1-\delta\le t\le1$, and
\[
 D\log Q_*[V_0]\le C(-DJ[V_0]).
\]
On a bounded closed complement the preceding gradient estimates bound
$X,Y$ and the normalizing denominator. If the descent tends to zero,
pass to a subsequence on which $x=\|X\|$ and $y=\|Y\|$ converge.
When $x\to0$ this is an approximate critical sequence for $J$.
Otherwise $x$ is bounded below. The angle formula gives
$\omega(x/y)\to0$ and $xy+\langle X,Y\rangle\to0$. Thus $y$ is
bounded below and $x/y\to c$ with $0<c\le\delta$. Since
\[
 \|X+(x/y)Y\|^2=2(x/y)(xy+\langle X,Y\rangle),
\]
we get $X+cY=\nabla J^*_{1-c}\to0$. In both cases bounded
approximate-critical compactness gives an exact auxiliary critical
point in the closed complement, contradicting its exclusion there.
On the central ball $Q_*$ is constant, so the angle field is
the normalized negative gradient (take $2\delta<1$).
Glue it by convex combinations to the normalized local fields,
with coefficient one near $B_i^-$ and support in $B_i^+$. These
cutoffs extend by zero in the ambient Hilbert space. Indeed, for a
converging sequence in an end support the height bound and
\eqref{eq:auxiliary-end-height} bound $\theta$. After extraction the
finite parameters converge, and $w=u-U(p)$ then converges strongly.
The strict chart margins put the limit in the larger coordinate patch.
Thus the extensions are locally Lipschitz.
On an end collar outside $B_i^0$,
$d\ge c/(1+\vartheta)$ and $Q_*\asymp1+\vartheta+\|V\|^2$.
Equations \eqref{eq:block-face-control} and
\eqref{eq:auxiliary-end-height} imply
\begin{equation}\label{eq:global-height-growth}
 D\log Q_*[W]\le C(-DJ[W])
                \quad\hbox{outside } \bigcup_i\operatorname{int} B_i^0.
\end{equation}
This inequality survives convex gluing. It remains to check the descent bound where the local coefficient can
equal one. Fix an ambient Hilbert ball. On its intersection with an
end collar, $Q_*\asymp1+\theta+\|V\|^2$ bounds $\theta$, and
$b$ has a positive lower bound. The finite parameters then lie in a
compact subpatch. There $\|D\Xi W_0\|$ is uniformly bounded even
as the fiber vector varies: the bubble maps and the isometric
trivializations have bounded first derivatives on the compact parameter
set. On the fixed fiber ball the integral Hessian in the square-root
change has spectrum in $[c,C]$. Its first fiber and parameter
derivatives are bounded by the exponential moment estimates (at these
bounded scales ordinary Adams suffices). Differentiating the inverse
fiber change uses the uniform inverse of
Proposition~\ref{eq:expansionJ1}. The remaining changes
are finite dimensional on a compact subpatch. Hence $\Theta$ is
bounded below, and \eqref{eq:pseudoexact} gives a positive lower
bound for the local descent. In ordinary charts shrink the ball
about its center so that both chart derivatives are bounded; outside
the inner block the local quadratic norm is bounded below. The
minimum of these finitely many bounds and the angle-field bound
controls the convex combination. Bounded speed and local Lipschitz
continuity give completeness.

A trajectory with bounded energy drop which avoids all $B_i^0$ has bounded $Q_*$ by integration of
\eqref{eq:global-height-growth}. It cannot remain in a closed
energy band outside them forever, by the positive bounded-set
slope. It therefore reaches the lower level or a block in finite
time. Above the lower level, a first entry into $B_i^-$ can occur only
at $g=r_-^2$ with $h<R_-^2$, since the entire $h=R_-^2$ face is
below the window. There $Dg[W]<0$. At a meeting of $g=r_-^2$
with $J=c-e$, both scalar crossing times are continuous by
transversality; the target is their union locally, so its hitting
time is their minimum (zero on the target). The same argument with
the stable norm applies in an ordinary chart. Before a first hit,
each compact initial time segment has positive distance from the
closed target. This proves continuity of the first hitting time
and gives a strong deformation by stopping the flow.

Once a trajectory meets $B_i^0$, it either stays in $B_i^-$,
where the local equations give convergence to its point or end,
or exits $B_i^-$ across its unstable face below $c_i-2e_i$.
Since $J>c_i-e_i/2$ on $B_i^0$, the latter trajectory can never
meet $B_i^0$ again. There are finitely many such blocks.

For classification of unbounded trajectories with finite limiting
energy, $(ND)$ alone suffices. Keep the normalized negative gradient
throughout the central ball, which contains the compact genuine
critical set by Corollary~\ref{cor:exact-terminal-entry}, and use
only the end blocks outside. There the same exclusion and height
estimates apply: bounded auxiliary critical sequences converge to
genuine critical points inside the ball, and unbounded ones enter the
inner end blocks. Suppose an unbounded trajectory of finite energy
drop avoids capture. Each visit to an inner end block must then be
followed by an exit from its middle block, after which return to that
inner block is impossible. Beyond some time $s_0$ the trajectory
therefore avoids all inner end blocks. On each subsequent excursion
outside the central ball integrate \eqref{eq:global-height-growth}
from $s_0$ or the last departure from the ball. The starting height
is bounded by $\max\{Q_*(u(s_0)),\sup_{\|u\|\le R_c} Q_*(u)\}$,
where $R_c$ is the radius of the central ball. The total energy drop
bounds the exponent, hence $Q_*$ stays bounded on the tail. Since
$Q_*\ge1+\|u\|^2$, this contradicts unboundedness.
Proposition~\ref{eq:conspseudograd} classifies its tail. This proves
Corollary~\ref{eq:loccritinf}. Under $(ND_M)$ the ordinary Morse
blocks also give the attachments at genuine critical points.

For a closed window $[a,b]$ and any block with $c_i\notin[a,b]$,
the portion of $B_i^0$ in the window has
$d\ge |J-c_i|\ge\operatorname{dist}(c_i,[a,b])>0$ by the quadratic
normal form (use the ordinary quadratic norm at a finite point).
On an end block the pure field has $-DJ[W_0]=2d$ and the height
derivative is bounded by $C(1+\|V\|^2)$ before speed normalization.
Thus \eqref{eq:global-height-growth} and the bounded-set descent
bound extend across these portions, with window-dependent constants.
The preceding stopping argument retains only blocks whose value is
in the window; on a regular window it deforms to the lower level.
On an elementary window the stopped target is the lower sublevel
together with the disjoint $B_i^-\cap J^{c+e}$ at that level.
Each meets the lower sublevel in its exit set, since the unstable
face already lies below $c-e$. The exit inclusions are cofibrations,
so this union attaches the local pairs of
Corollary~\ref{eq:local-jump-infinity} and the ordinary Morse pairs. Order the
finitely many levels to obtain \eqref{eq:finite-morse-filtration}.
One height, one sufficiently small $\delta$ and one set of cutoffs
serve the whole finite collection of windows.
\end{pf}

\section{Proof of the results}\label{eq:proofresults}
\begin{pfn}{of Theorem \ref{eq:morse-inequalities}}
Choose $L$ beyond all critical levels and the thresholds in
Lemmas~\ref{eq:tophigh} and \ref{eq:topnegative}. Since $J^L$
is contractible, the exact sequence of the pair and
\eqref{eq:relationbary} give $\dim H_q(J^L,J^{-L})=b_q^{m,\bar m}$.
For $(m,\bar m)=(1,0)$ the lower sublevel is empty and only $H_0$
survives. In the filtration of Proposition~\ref{eq:global-handle-filtration}
let $e_{j,q}$ denote the rank of the connecting map from
$H_q(F_j,F_{j-1})$ to $H_{q-1}(F_{j-1},F_0)$, with $e_{j,0}=0$.
Summing the rank identity of the exact triples gives
\[
 \nu_q+\nu_q^\infty=b_q^{m,\bar m}+\sum_j(e_{j,q}+e_{j,q+1}).
\]
This proves \eqref{eq:strong-morse-identity} with
$Q_L(t)=\sum_{j,q}e_{j,q+1}t^q$, and hence both the weak and the
strong inequalities. At $t=-1$ the correction vanishes.
The relative Euler characteristic is $(-1)^{\bar m}d_m^-$ by
\eqref{eq:barycenter-euler-formula} and suspension; for $m=1$
use the empty lower sublevel or $S^{\bar m-1}$ directly.
\end{pfn}
\begin{pfn}{of Corollary \ref{cor:resonant-obstructions}}
In the absence of solutions $(ND_M)$ holds and all $\nu_q$ vanish.
Coefficients below degree $\bar m$ in \eqref{eq:strong-morse-identity}
then force $t^{\bar m}\mid Q_L$. Cancel this factor to obtain
$M_\infty(t)=P(t)+(1+t)R(t)$ with $R\in\mathbb Z_{\ge0}[t]$,
where $P=1$ for $m=1$ and $P=\mathcal P_m^{\rm bar}$ otherwise.
For $m=1$ the coefficients of $R$ solve the system in (i).
If $m_l^1=0$, then $k_{l-1}=k_l=0$ and the partial alternating
sum equals one. For $m\ge2$ the polynomial identity forces both
the ordinary and alternating lower bounds in (ii). Evaluation
at $-1$ gives the equality excluded in (iii).
\end{pfn}
\begin{pfn}{of Theorem \ref{thm:resonant-compactness}}
Apply Corollary~\ref{cor:exact-terminal-entry} at $\rho=\kappa$.
Under $(ND)_0$ its scale equation excludes bubbling, and its
elliptic compactness conclusion gives the asserted topology.
\end{pfn}

\begin{pfn}{of Corollary \ref{cor:resonant-degree}}
In the mean-zero gauge one has the exact identity
\begin{equation}\label{eq:degree-gradient-identity}
 \mathcal T_{8\pi^2m}(u)
 =\frac12\nabla^P J(u).
\end{equation}
Assume first $(ND_M)$.  Compactness makes the zero set finite and the
local Leray--Schauder degree at a nondegenerate zero is
$(-1)^{\Morse(J,u)}$; multiplication by the positive scalar $1/2$ in
\eqref{eq:degree-gradient-identity} does not change it.  Hence
\begin{equation}
 d_{8\pi^2m}=\sum_{u\in\Crit(J)}(-1)^{\Morse(J,u)}.
\end{equation}
The Euler identity \eqref{eq:morse-euler-identity} now gives
\[
 d_{8\pi^2m}+
 \sum_{A\in\mathcal F_\infty}(-1)^{\bar m+i_\infty(A)}
 =(-1)^{\bar m}d_m^-,
\]
which is exactly \eqref{eq:resonant-degree-formula}.

For general $(ND)$ work in $C^r_+(M)$, $r\ge6$, near $K$. The uniform resonant
compactness just proved makes regularity open there: at a regular
density the solution set is compact and discrete, hence finite;
the implicit-function theorem continues these solutions, and
compactness excludes additional ones. Lemma~\ref{lem:separable-genericity}
gives a regular density in this neighborhood. Approximate it by a
smooth density inside that open regular set, obtaining $K_\epsilon$
with $(ND_M)$. Join $K$ to $K_\epsilon$ by a sufficiently small
positive straight path.  The critical
configurations of $\mathcal F_K$ have unique continuations, with
no additional critical configurations and the same Morse indices
and signs of $\mathcal L_K$, by
Lemma~\ref{lem:uniform-reduced-configurations}. The uniform a priori bound of
Corollary~\ref{cor:exact-terminal-entry} puts all normalized
solutions along the path strictly inside one Hilbert ball. Hence
Leray--Schauder homotopy invariance transfers the formula from
$K_\epsilon$ to $K$.  This proves the corollary.  The Euler expression has the form of \cite[Theorem~1.5]{nddeg}. In Ndiaye's ordered notation the factor
$1/m!$ is cancelled here by the $m!$ representatives of each unordered
configuration in $\mathcal C_m(M)$.
\end{pfn}

\subsection{Homological selection across the resonant wall}

Here we work with the geometric family \eqref{eq:geometric-nearby-family}.
\begin{lem}[Nonresonant formal-barycenter model]

Let $\ell\geq1$ and
$8\pi^2\ell<\rho<8\pi^2(\ell+1)$.  For $K$ in a sufficiently small
positive $C^4$--neighborhood of a fixed density, there is $L_0>0$ such
that, for $L\geq L_0$,
\begin{equation}\label{eq:nonresonant-low-model}
 \mathscr J_{\rho,K}^{-L}\simeq A_{\ell,\bar m},
 \qquad \mathscr J_{\rho,K}^{L}\simeq\{\mathrm{pt}\}.
\end{equation}
The choice of $L_0$ is uniform when $\rho$ ranges in a compact
subinterval of $(8\pi^2\ell,8\pi^2(\ell+1))$.
The class \eqref{eq:barycenter-top-class}, joined with the negative
eigensphere when $\bar m>0$, gives a nonzero class in degree
$5\ell-1+\bar m$ in the first space and hence a nonzero relative class
\begin{equation}\label{eq:nonresonant-top-relative-class}
 0\neq\Theta_{\ell,\bar m}\in
 H_{5\ell+\bar m}(\mathscr J_{\rho,K}^{L},
                  \mathscr J_{\rho,K}^{-L};\mathbb Z_2).
\end{equation}
\end{lem}

\begin{pf}
Fix a compact subinterval $[\rho_-,\rho_+]$ of this gap.
Choose $1/2<\widehat t<t_1<1$ so close to one that
\[
 8\pi^2\ell<\widehat t\rho_-,\qquad
 (1+\tau)8\pi^2\ell<\rho_-,\qquad
 \tau=t_1^{-1}-1<1.
\]
Use the normalization \eqref{low:eq:exact-change} for
$F_{t,\rho}=\Q-t I_\rho$ with $I_\rho=\rho\log Z+2\|\Pi_-u\|^2$.
Quantization excludes an unbounded exact critical sequence, since
$[\widehat t\rho_-,\rho_+]$ is contained in the open gap.
For varying $K$ in the stated neighborhood, compactness in $C^2$
follows from its uniform $C^4$ bound and the common positive lower
bound. Thus the auxiliary critical values are uniformly bounded.
Proposition~\ref{low:prop:deformations} and Lemma~\ref{eq:tophigh}
apply to $F_{1,\rho}$, giving the reinforced retraction and high-level
contractibility.

We check the two numerical margins needed to apply the low-sublevel
construction of Section~\ref{eq:topsublevel} with $k=\ell$.
Concentration on at most $\ell$ points follows from the improved
Adams estimate on $\ell+1$ separated mass sets, because
$t_1\rho_+<8\pi^2(\ell+1)-\eta$ for some $\eta>0$.
For compression and the test maps the required margin is
$(1+\tau)(32\pi^2+\eta)\ell<4\rho_-$, after decreasing $\eta$.
The source atlas is geometric. The constants in the mass estimates
are uniform by the common bounds for $K$ and $1/K$, and the return
estimate uses its uniform $C^1$ bound. The negative ray estimate
uses only $\rho\le\rho_+$. These choices give uniform thresholds
for the maps and both homotopies of Section~\ref{eq:topsublevel},
which prove \eqref{eq:nonresonant-low-model}. By \eqref{eq:relationbary},
the suspension of the top class has degree $5\ell-1+\bar m$.
The connecting isomorphism for the pair with contractible upper
sublevel gives \eqref{eq:nonresonant-top-relative-class}.
\end{pf}

\begin{lem}[Generic densities in separable Banach spaces]
\label{lem:separable-genericity}
Fix $\rho>0$, an integer $r\ge6$, and $p>4$. In the open cone
$C^r_+(M)$ the densities for which every normalized solution of
$\mathscr J_{\rho,K}$ is nondegenerate form a residual set.
If $\rho\notin8\pi^2\mathbb N^*$, this set is also open, its
members have finitely many normalized solutions, and smooth members
are dense in $C^r_+(M)$.
\end{lem}
\begin{pf}
Let $q=Ke^{4u}/\int Ke^{4u}$. On the mean-zero spaces consider
\[
 \mathscr F(K,u)=P_gu-2\rho(q-\Vol_g(M)^{-1}),
 \qquad \mathscr F:C^r_+(M)\times W^{4,p}_0(M)\to L^p_0(M).
\]
Its $u$-derivative is $P_g$ plus the compact operator
$v\mapsto-8\rho q(v-\int qv)$, hence Fredholm of index zero.
An annihilator $\psi$ of the density variations satisfies
$\int(\psi-\int q\psi)e^{4u}\dot K=0$ for all smooth $\dot K$,
so is constant and represents zero on $L^p_0$. The density derivative therefore surjects onto the finite-dimensional
cokernel of $D_u\mathscr F$. Choosing a finite-dimensional space
of density directions mapping isomorphically onto that cokernel
and a closed complement of $\ker D_u\mathscr F$ gives a bounded
right inverse for $D\mathscr F$. The zero-set projection to
$C^r_+(M)$ is smooth Fredholm of index zero on separable manifolds.
Its regular values are precisely the densities with invertible
linearization, or equivalently nondegenerate variational Hessian
by elliptic regularity. Apply \cite[Theorem~(1.3)]{smale}.

At any $\rho>0$ outside $8\pi^2\mathbb N^*$, quantization
\cite{mal,zw} excludes blow-up for a converging sequence of positive
$C^r$ densities, including $0<\rho<8\pi^2$. Elliptic estimates
then give compactness in $W^{4,p}_0$. A regular fiber is compact
and discrete, hence finite. Its implicit continuations exhaust all
nearby solutions by the same compactness. This gives openness, and
smooth approximation inside the regular set gives smooth density.
\end{pf}

\begin{pro}[Finite Morse filtration at a fixed nonresonant parameter]
\label{prop:nonresonant-filtration}
Fix $\rho>0$, $\rho\notin8\pi^2\mathbb N^*$, and a smooth positive $K$ such
that all critical points of $F:=\mathscr J_{\rho,K}$ are
nondegenerate. Between any two regular levels $a<b$, the sublevels
have a finite filtration whose relative groups at a critical level
$c$ are
\begin{equation}\label{eq:nonresonant-local-groups}
 H_q(F^{c+\eps},F^{c-\eps};\mathbb Z_2)
 \simeq\bigoplus_{u\in\Crit(F),\ F(u)=c}
 \begin{cases}\mathbb Z_2,&q=\Morse(F,u),\\0,&q\ne\Morse(F,u),\end{cases}
\end{equation}
for sufficiently small $\eps>0$. Intervals without a critical
value admit a strong deformation retraction to the lower sublevel.
In particular $H_q(F^b,F^a;\mathbb Z_2)\ne0$ implies the existence
of a critical point of index $q$ with value in $(a,b)$.
\end{pro}
\begin{pf}
Choose $t_0<1$ so that $t_0>1/2$ and $[t_0\rho,\rho]$ avoids the
quantized masses. For $F_t=\|u\|^2-tI_\rho$,
$I_\rho=\rho\log Z+2\|\Pi_-u\|^2$, \eqref{low:eq:exact-change}
and quantization give relative compactness of
$\bigcup_{t_0\le t\le1}\Crit(F_t)$; bounded sequences converge by
compactness of the nonlinear gradient. Thus $\Crit(F)$ is finite,
and the angle deformation of Lemma~\ref{eq:localized-lucia} applies
on every closed regular strip for $t$ sufficiently near one.

At a critical level use disjoint Hilbert Morse charts
\cite[\S7]{palais} with local field $(x,-y)$ for $F-c=-|x|^2+\|y\|^2$.
Take the block exit below $c-\eps$ and the stable faces incoming,
as in Proposition~\ref{eq:global-handle-filtration}. Choose the closed level window to contain no other critical value.
By compactness all $F_t$-critical points in that window belong to
the block interiors for $t$ sufficiently close to one. Patch to
the angle field on the complement. Outside the bounded union $O$
of the chart supports, $DI_\rho[V]\le-\delta^{-1}DF[V]$.
Integration from the last departure from $O$ (or time zero) gives
\[
 I_\rho(u(t))\le\max\{I_\rho(u(0)),\sup_O I_\rho\}+2\eps/\delta .
\]
Thus the trajectory is bounded and has uniform descent until it
hits the lower level or a block. The transverse entrance and
excision of Proposition~\ref{eq:global-handle-filtration} now give
the ordinary local pairs $(D^d,S^{d-1})$, including $d=0$.
This proves \eqref{eq:nonresonant-local-groups}; the exact
sequences of the filtration give the index assertion.
\end{pf}

\begin{lem}[Index bounds in the compact alternative]
\label{lem:compact-index-window}
Suppose $\rho_j\to\rho>0$, $K_j\to K$ uniformly with a positive
common lower bound, and normalized critical points $u_j\to u$
uniformly. If all $u_j$ have Morse index $r$, then
\[
 \Morse_-(\mathscr J_{\rho,K},u)\le r
       \le\Morse_+(\mathscr J_{\rho,K},u).
\]
Here the second index is the negative index plus the nullity.
\end{lem}
\begin{pf}
The probabilities $q_j=K_je^{4u_j}/\int K_je^{4u_j}$ converge
uniformly to $q$. The covariance form $C_q(v,w)=\int qvw-
(\int qv)(\int qw)$ is compact on $H$ by the compact embedding
in $L^2$. Its operator depends continuously on $q$ in $L^\infty$.
Thus $2(\Id-2\Pi_-)-16\rho_j C_{q_j}$ converges in norm to the
limiting Hessian, a compact perturbation of $2\Id$. The spectral
projections below and above a small interval isolating zero have
stable negative dimension and positive sign, respectively. The
remaining spectral subspace has dimension equal to the nullity.
\end{pf}

\begin{cor}[Index selection at a fixed nonresonant parameter]
\label{cor:fixed-gap-selection}
Let $\ell\ge1$ and $8\pi^2\ell<\rho<8\pi^2(\ell+1)$. For every
smooth positive $K$ there is a normalized critical point $u$ of
$\mathscr J_{\rho,K}$ such that
\[
 \Morse_-(\mathscr J_{\rho,K},u)\le5\ell+\bar m
                  \le\Morse_+(\mathscr J_{\rho,K},u).
\]
\end{cor}
\begin{pf}
For a regular density $K$, the relative class in
\eqref{eq:nonresonant-top-relative-class} and
Proposition~\ref{prop:nonresonant-filtration} give a critical point
of index $5\ell+\bar m$. For general $K$, take regular smooth
$K_j\to K$ in $C^6$ by Lemma~\ref{lem:separable-genericity} and
choose these critical points for $K_j$. Quantization at the fixed
nonresonant $\rho$ excludes concentration. Elliptic compactness
and Lemma~\ref{lem:compact-index-window} give the asserted limit.
\end{pf}

\begin{pfn}{of Theorems \ref{thm:selection-above} and \ref{thm:selection-below}}
Choose nonresonant $\rho_k\downarrow\kappa$ for selection from above
and $\rho_k\uparrow\kappa$ for selection from below. By
Lemma~\ref{lem:separable-genericity}, choose positive smooth $K_k$
with $\|K_k-K\|_{C^6}<1/k$ regular at $\rho_k$. By
Corollary~\ref{cor:fixed-gap-selection}, the geometric functional
$\mathscr J_{\rho_k,K_k}$ has a critical point $u_k$ of index
$r=5m+\bar m$ from above and $r=5m-5+\bar m$ from below.

If a subsequence has unbounded norm, Corollary~\ref{cor:exact-terminal-entry}
gives, after extraction, a limiting configuration
$A\in\Crit(\mathcal F_K)$. Its continuation for $K_k$ has the same
index and $\mathcal L$ sign by Lemma~\ref{lem:uniform-reduced-configurations}.
The side and index formulas of Lemma~\ref{lem:uniform-geometric-reduction}
then require
\[
 \begin{array}{c|c|c}
 &\mathcal L_K(A)&\Morse(\mathcal F_K,A)\\ \hline
 \rho_k>\kappa&>0&0\\
 \rho_k<\kappa&<0&4 .
 \end{array}
\]
These conditions contradict \eqref{eq:selection-sign-above} and
\eqref{eq:selection-sign-below}, respectively. The sequence is therefore
bounded. Adams' inequality and elliptic estimates give a subsequence
converging in $C^{4,\theta}$, $0<\theta<1$, to a normalized solution
$u$ at resonance. Lemma~\ref{lem:compact-index-window} gives
$\Morse_-(J,u)\le r\le\Morse_+(J,u)$. Formula~\eqref{eq:backtransform}
recovers the conformal metric.
\end{pfn}

\appendix
\section{Uniform expansions and spectral estimates}\label{eq:appendix}
\subsection{Expansion of the reduced functional and its gradient}

For the energy and gradient expansions in the curvature gauge see
\cite[Sections~3--4]{nddeg}; for the second-order equation see
\cite[Section~4 and Proposition~5.1]{ccm}. In the volume gauge
\eqref{eq:green-gauge-change} fixes the normalization. We compute
the common-scale coefficient and the derivatives of the stationary
remainder used in the index formula.
For $U=U(p)$ put $D=\int_MKe^{4U}\,dV_g$. With the leading
masses from \eqref{eq:leading-core-masses}, define
\begin{equation}\label{eq:appendix-gamma}
 \gamma_i=\gamma_i^0\exp\!\left(
 \frac{\alpha_i\Delta_{g_{a_i}}H(a_i,a_i)}{\lambda_i^2}
 +\sum_{j\ne i}\frac{\alpha_j\Delta_{g_{a_j}}G(a_j,a_i)}{\lambda_j^2}
 \right),\qquad \Gamma=\sum_i\gamma_i .
\end{equation}
Set $\mathcal A_i(A)=
 (\Delta_{g_{a_i}}\mathcal F_i^A/\mathcal F_i^A)(a_i)-2R_g(a_i)/3$.
The integrated core expansion gives
\begin{equation}\label{eq:mass-second-moment-expansion}
 \frac D\Gamma=1+\frac14\sum_i p_i^0\frac{\mathcal A_i(A)}{\lambda_i^2}
       +E_D,\qquad
 |E_D|\le C\left(\sum_i\frac{|\alpha_i-1|}{\lambda_i^2}
       +|\beta|\sum_i\lambda_i^{-2}+\sum_i\lambda_i^{-3}\right).
\end{equation}
\begin{pro}[Source energy and reduced value]

For separated comparable parameters in the balanced tube put
$\ell_i=\log\lambda_i$, $H_{ii}=H(a_i,a_i)$,
$G_{ij}=G(a_i,a_j)$, $d_i=\Delta_{g_{a_i}}H(a_i,a_i)$ and
$d_{ij}=\Delta_{g_{a_i},x}G(x,a_j)|_{x=a_i}$, $i\ne j$.
Define the leading quadratic energy
\begin{equation}
\begin{split}
 P_0={}&32\pi^2\sum_i\alpha_i^2\ell_i
  -\frac{40\pi^2}{3}\sum_i\alpha_i^2
  +16\pi^2\sum_i\alpha_i^2H_{ii}
  +16\pi^2\sum_{i\ne j}\alpha_i\alpha_jG_{ij}\\
 &+32\pi^2\sum_{i,r}\alpha_i\beta_rv_r(a_i)
  +\sum_r\mu_r\beta_r^2.
\end{split}
\end{equation}
Then the exact source integrals give
\begin{equation}\label{eq:quadratic-source-expansion}
\begin{split}
 \langle P_gU,U\rangle
 ={}&P_0+8\pi^2\sum_i\frac{\alpha_i^2d_i}{\lambda_i^2}
       +8\pi^2\sum_{i\ne j}
              \frac{\alpha_i\alpha_jd_{ij}}{\lambda_i^2}\\
 &+O\left(\sum_i\lambda_i^{-3}
                       +|\beta|\sum_i\lambda_i^{-2}\right).
\end{split}
\end{equation}
Moreover $\mathcal J=J(U)+O(\|\bar v\|^2)$.
At $\bar\alpha=1$, $\bar\beta=0$, the order-two terms in
$\langle P_gU,U\rangle-\kappa\log\Gamma$ cancel up to the
mass-imbalance error, giving
\begin{equation}\label{eq:unit-amplitude-order-two-value}
 J(U)=P_0-\kappa\log\Gamma^0
       -2\pi^2\sum_i\frac{\mathcal A_i(A)}{\lambda_i^2}
       +O\left(\sum_i\frac{|mp_i^0-1|}{\lambda_i^2}
                         +\sum_i\lambda_i^{-3}\right).
\end{equation}
These are value estimates; the scalar derivatives used later are
estimated from the exact integrals.
\end{pro}
\begin{pf}
The self formula \eqref{eq:self-order-two-proved} and the
interaction formula in Lemma~\ref{eq:interactest} give all
bubble terms in \eqref{eq:quadratic-source-expansion}. Testing
the source on $v_r$ gives
$\langle P_g\varphi_i,v_r\rangle
=16\pi^2v_r(a_i)+O(\lambda_i^{-2})$; spectral orthogonality
gives the remaining terms. Taylor expansion about the fiber minimizer, whose first fiber
derivative vanishes and whose Hessian is bounded, gives
$J(U)-\mathcal J=O(\|\bar v\|^2)$.

At unit amplitudes and zero negative coefficients,
$\log(\gamma_i/\gamma_i^0)
=d_i/\lambda_i^2+\sum_{j\ne i}d_{ji}/\lambda_j^2$.
Expanding $\log(\Gamma/\Gamma^0)$ with weights $p_i^0$ and using scale comparability gives
\[
 \kappa\log(\Gamma/\Gamma^0)
 =8\pi^2\left(\sum_i\frac{d_i}{\lambda_i^2}
           +\sum_{i\ne j}\frac{d_{ij}}{\lambda_i^2}\right)
 +O\left(\sum_i\frac{|mp_i^0-1|}{\lambda_i^2}
                         +\sum_i\lambda_i^{-4}\right).
\]
This cancels the displayed quadratic correction. Finally
\eqref{eq:mass-second-moment-expansion} gives
$\kappa\log(D/\Gamma)
=2\pi^2\sum_i\mathcal A_i/\lambda_i^2$
with the error in \eqref{eq:unit-amplitude-order-two-value}.
Subtracting proves that formula.
\end{pf}

\begin{pro}[Mass coordinates and stationary transverse reduction]
\label{prop:stationary-mass-reduction}
Fix a compact separated configuration set. Choose $\varepsilon>0$
sufficiently small and then a sufficiently large scale threshold.
Put $\ell_i=\log\lambda_i$, use the leading positive masses
$\gamma_i^0$ from \eqref{eq:leading-core-masses}, and define
$x_i=\log\gamma_i^0$ and
\[
 \theta=\frac1{4m}\sum_i x_i-\frac14\log(\pi^2/6),\qquad
 r_i=x_i-\frac1m\sum_jx_j,\qquad
 a_i^{\rm amp}=(\alpha_i-1)\sqrt{\ell_i}.
\]
Work in the logarithmic tube
\[
 \max_i|\alpha_i-1|\ell_i<\varepsilon,\qquad
 |\beta|+|r|<\varepsilon.
\]
Here $\sum_i r_i=0$ and $\Lambda=e^\theta$ is a coordinate defined
by the leading masses. The logarithmic tube makes $\lambda_i\asymp
\Lambda$ uniformly. These coordinates are $C^{3,\nu}$ at finite
scale, for every $\nu<1$, by Lemma~\ref{lem:green-diagonal-jets};
the order-two mass corrections remain in the functional. Set
$\mu=\rho/\kappa-1$. Suppose $|\mu|\le\Lambda^{-1/4}$. After minimization in the positive
fiber, the amplitude and negative spectral equations have a unique
small solution at fixed $(A,x)$. The remaining relative equations have
a unique small solution at fixed $(A,\theta)$. Denote the resulting
stationary value by $j_\rho(A,\theta)$ for the geometric family
$\mathscr J_{\rho,K}$.
On the stated parameter region,
\begin{equation}
 j_\rho=C_m-\mu\kappa\log(m\pi^2/6)-8\pi^2\mathcal F_K(A)
       -4\kappa\mu\theta-2\pi^2\Lambda^{-2}l_K(A)+E_\rho,
\end{equation}
where $C_m=-40m\pi^2/3-8m\pi^2\log(m\pi^2/6)$ and
\begin{equation}
 l_K(A)=\sum_i\sqrt{\mathcal F_i^A(a_i)}\mathcal A_i(A).
\end{equation}
The stationary remainder obeys the following estimates:
\begin{align}
 |\partial_\theta^kE_\rho|
 &\le C\{\Lambda^{-2}|D\mathcal F_K|^2
            +(1+\theta)^2\Lambda^{-3}+|\mu|\Lambda^{-2}\},
                 &&0\le k\le2,\label{eq:stationary-scalar-errors}\\
 |D_A\partial_\theta^kE_\rho|
 &\le C\{\Lambda^{-2}|D\mathcal F_K|
            +(1+\theta)^2\Lambda^{-5/2}+|\mu|\Lambda^{-2}\},
                 &&0\le k\le1.\label{eq:stationary-center-errors}
\end{align}
Also $D_A^2j_\rho\to-8\pi^2D_A^2\mathcal F_K$ uniformly.
The finite Hessian blocks have $m$ positive amplitude directions,
$\bar m$ negative spectral directions and $m-1$ negative relative
directions. In particular
\begin{equation}\label{eq:coarse-stationary-scale}
 \partial_\theta j_\rho=-4\kappa\mu+4\pi^2\Lambda^{-2}l_K(A)
 +O\big(\Lambda^{-2}|D\mathcal F_K|^2
       +(1+\theta)^2\Lambda^{-3}+|\mu|\Lambda^{-2}\big).
\end{equation}
\end{pro}

\begin{pf}
We give the calculation at fixed masses, as in the second-order
reduction of \cite[Sections 4--5]{abl} and
\cite[Lemma 5.4]{ccm}. The coefficients here are calculated with
$\kappa=8\pi^2m$ and the volume-normalized sources \eqref{eq:projbubble}.
For the corresponding first directional expansions in the curvature
gauge see \cite[Section~3, (51)--(55)]{nddeg}.

\emph{Coordinates and the leading finite blocks.}
The leading-mass definition \eqref{eq:leading-core-masses} gives
exactly
\[
 D_\ell x=\operatorname{diag}(8\alpha_i-4).
\]
It is uniformly invertible. Holding $x$ fixed therefore means using
the exact tangent vectors
\begin{equation}\label{eq:mass-compensated-directions}
 T_{\alpha_i}=\partial_{\alpha_i}
 -(D_\ell x)^{-1}D_{\alpha_i}x\cdot\partial_\ell,
 \qquad
 T_{\beta_r}=\partial_{\beta_r}
 -(D_\ell x)^{-1}D_{\beta_r}x\cdot\partial_\ell.
\end{equation}
In particular
$T_{\alpha_i}\ell_i=-2\ell_i/(2\alpha_i-1)+O(1)$,
and all other entries are bounded. For
$z(\alpha)=\log\{\pi^2/[2(4\alpha-1)(2\alpha-1)]\}$,
the leading mass is
\[
\begin{split}
 x_i={}&z(\alpha_i)+(8\alpha_i-4)\ell_i+4\alpha_iH_{ii}
       +4\sum_{j\ne i}\alpha_jG_{ij}
       +4\sum_r\beta_rv_r(a_i)+\log K(a_i).
\end{split}
\]
Substitute $\ell=\ell(x,A,\alpha,\beta)$ into
$P_0-\rho\log\sum_i e^{x_i}$. At $(\alpha,\beta)=(1,0)$
its amplitude and spectral first derivatives vanish, for every $x$.
Indeed $z'(1)=-10/3$ cancels the self-energy constant; each diagonal,
interaction and spectral linear term cancels its scale-compensation
term. Since
$\alpha^2/(2\alpha-1)=1+(\alpha-1)^2+O(|\alpha-1|^3)$,
its normalized Hessian is
\begin{equation}\label{eq:mass-fast-hessian}
 \operatorname{diag}(64\pi^2I_m,2\mu_1,\ldots,2\mu_{\bar m})
             +O(\theta^{-1/2})+O(|a^{\rm amp}|+|\beta|).
\end{equation}
At this center the remaining leading scalar is
\[
 C_m-\mu\kappa\log(m\pi^2/6)-8\pi^2\mathcal F_K(A)
 -4\kappa\mu\theta
 -\rho\log\left(m^{-1}\sum_i e^{r_i}\right).
\]
The last term has Hessian $-(\rho/m)\operatorname{Id}$ on
$\sum r_i=0$. This proves the signs of the limiting finite blocks.
It also shows why an uncompensated amplitude derivative is unsuitable:
it differentiates the local probabilities as well as the amplitude.

\emph{Transport of the fiber.}
The following construction is local at an arbitrary separated reference
configuration, including its finite scales. Constants are independent of
that reference and uniform for $K$ with a fixed positive lower bound
and bounded $C^4$ norm on the fixed smooth background. It implements the moment cancellation in the fiber
reduction of \cite[Section~5]{abl}; compare the boundary constructions
in \cite{akn}, \cite[Chapter~4]{aknfull} and
\cite[Section~2.3 and Appendix~A]{ahwz}.
On disjoint inner balls identify points by the coordinates
$\exp_{a_i}^{a_i}\xi$ in smoothly chosen orthonormal frames. Extend the
identification to a diffeomorphism supported on slightly larger balls
by cutting off its velocity along the straight parameter path. The
radii here are fixed physical radii. Vary $\ell_i$ with $\xi$ fixed,
in intervals of fixed small width about the reference values.
Metric and volume coefficients in these charts and their first two
center derivatives are bounded in every fixed spatial norm. The
pulled-back quadratic energy thus has bounded form derivatives on
$H^2$, including its finite spectral correction.

In these coordinates let $L_p$ be the row of all constraints: the
volume mean, the negative spectral moments, and, for each pole, the
moments against $\mu_i,\partial_{\ell_i}\mu_i,
\lambda_i^{-1}\partial_{a_i^k}\mu_i$. The pole derivative in this
list is taken before transport at fixed physical point, as required by
\eqref{eq:projbubble}. The kernels of these rows are exactly the
transported fibers. Choose a fixed column of tests $S$ consisting of
$1,v_r$ at the reference point and six compactly supported smooth
functions of $\lambda_{i,0}\xi$ per pole. Choose the latter dual
on a fixed rescaled ball to the restrictions of
\[
 k(y),\quad 4k(y)+y\cdot Dk(y),\quad -\partial_jk(y)
 \quad(1\le j\le4),\qquad k(y)=c(1+|y|^2)^{-4},\quad \int k=1 .
\]
They exist by parity and linear independence of the two radial
functions; for example invert their Gram matrix with a nonnegative
interior cutoff. The compact tests are bounded in $L^\infty$ and in
$H^2$ by four-dimensional scaling. The upper right block of $L_pS$
tends to zero by their shrinking supports. The global diagonal
block is invertible, the lower left block is bounded, and the lower
diagonal blocks converge to the moment matrices just chosen, up to
orthogonal frame changes. Indeed the pole derivative in normal
coordinates has leading velocity $-e_j+O(|\xi|)$ and the source
normalizer tends to its Euclidean value. This proves uniform
invertibility, also on a smaller fixed increment neighborhood.
If $z$ belongs to the reference fiber, its representative is
\[
 T_pz=z-S(L_pS)^{-1}L_pz .
\]
Both fibers are complements of $\operatorname{im}S$, which gives the
inverse by the reference projection. For $A$ and the individual
$\ell_i$, all derivatives of the rows needed below are bounded on
reference fiber tests. In fact on an inner ball each differentiated
density is a bounded multiple of the reference source: logarithmic
differentiation gives rational functions of $\lambda_i^2|\xi|^2$;
a transported center derivative differentiates the smooth Jacobian,
frame and coefficients. In the pole row the factor
$\lambda_i^{-1}\nabla_\xi\log k(\lambda_i\xi)$ is bounded, also
after these parameter derivatives. On the transition annuli and the
exterior the densities and their derivatives are $O(\lambda_i^{-4})$.
The global rows have smooth coefficients. The centered moment bound
of Lemma~\ref{lem:uniform-centered-moments} on the reference fiber
therefore bounds the derivatives of $L_pz$ by $C\|z\|$.
Consequently $T_p$ and its inverse have bounded norms; the differentiated
test corrections have both $H^2$ and $L^\infty$ norms at most
$C\|z\|$. No derivative of translation on the ambient Sobolev space
enters these assertions.

\emph{Differentiated core integrals.}
Write $d=\Lambda^{-1}$ and $T=(1+\theta)^{1/2}$. Below, a fixed
number of individual log derivatives may be applied at fixed
amplitudes. The local estimates follow by differentiating the
following kernels before integrating. In the same moving coordinates
for both arguments the singular part of $G$ is $-2\log|\xi-\eta|$
plus a bounded term. Its second-order expansion for the metric $g_a$
is \eqref{eq:two-point-log-distance}; the error and two transported
center derivatives are $O((|\xi|+|\eta|)^3)$. To see the derivative
bound, the smooth squared distance is the contraction of
$(\xi-\eta)^{\otimes2}$ with the integral second Taylor coefficient
of the squared distance at coinciding endpoints. Expand this smooth
coefficient in $(\xi,\eta)$, also differentiating its smooth
dependence on $a$. Division by $|\xi-\eta|^2$ retains the same
error order. Passing from $g_a$ to $g=e^{-2u_a}g_a$ adds to
$-2\log d_{g_a}$, to order two, the smooth polynomial
$2\int_0^1 u_a^{[2]}((1-t)\xi+t\eta)\,dt$, where $u_a^{[2]}$
is the quadratic Taylor polynomial. This follows by inserting
$e^{-2u_a}=1-2u_a^{[2]}+O(|\cdot|^3)$ into the segment-energy
expansion for squared distance. The direction-dependent curvature
quotient in \eqref{eq:two-point-log-distance} integrates to zero for
every $a$ against a radial source by $\operatorname{Ric}_{g_a}(a)=0$;
its derivative therefore integrates to zero as well. The nonradial
Jacobian error is $O(|\eta|^{13})$ with its center derivatives.
For the remaining kernel $B_g$ in Lemma~\ref{lem:green-diagonal-jets},
one transported center derivative leaves $C^{2,1/2}$ coefficients.
Its Taylor remainder after degree two is
$O((|\xi|+|\eta|)^{5/2})$. Two transported center derivatives leave
$C^1$ coefficients, so subtraction of the constant term leaves
$O(|\xi|+|\eta|)$. The same statements on distinct cores use the
smooth off-diagonal kernel. On a fixed annulus a source tail costs
$O(d^4)$; the logarithmic kernel there is locally integrable. Under
the simultaneous coordinate change the first two parameter derivatives
of its logarithmic singularity are bounded, by the same squared-distance
factorization. Thus tails, including one from the other variable in a
double integral, cost at most $C(1+\theta)d^4$ on the inner cores
and in the mass and energy integrals. Nested cutoffs may be used
to separate an inner observation ball from a source tail.

More explicitly, at $\alpha=1,\ \beta=0$ the signed local density
in \eqref{eq:local-unit-density-expansion} has linear part
$b_i\cdot\xi$, $b_i=D\log\mathcal F_i^A(a_i)$. Its residual after
the constant and linear terms is bounded by $C(|\xi|^2+d^2)$,
also after one transported center derivative or two log derivatives
or one of each. For two center derivatives a bounded residual suffices.
Indeed the preceding kernel bounds give these assertions after integration
in $\eta$; apply the product and quotient rules to the smooth density
factors and their local normalizers, with the leading constant factored
out. Log derivatives of a normalized radial density are bounded
multiples of that density and have total mass zero when the derivative
is nontrivial. The reference tests and their corrections have bounded
weighted moments. Subtract the constant multiple of $\mu_i$ at
\emph{every} parameter before differentiating; its pairing with $T_pz$
vanishes exactly. The first moment costs $Cd$ and the quadratic
moment against a unit test costs $CTd^2$, by the second and fourth
radial moments and Cauchy--Schwarz. For bare scalar integrals one
retains the quadratic terms instead: their coefficients are precisely
those in \eqref{eq:unit-amplitude-order-two-value}. The first
center derivative of the bare remainder is $O(d^{5/2})$, including
one log derivative, because the absolute radial moment of order $5/2$
is $O(d^{5/2})$. Its bare center Hessian after subtraction of the
leading term tends to zero by the preceding first-moment bound.
These statements differentiate exact source and local mass integrals,
including their normalizers.

\emph{Eliminating the fiber and finite variables.}
Use $h=(T(\alpha-1),\beta,r,z)$ with $\sum r_i=0$ and $w=T_pz$;
the scalar $T$ is held fixed for internal derivatives. This amplitude
normalization differs from $a_i^{\rm amp}$ by the smooth bounded
factor $T/\sqrt{\ell_i}$, bounded away from zero. Denote the full
functional in this chart by $F(A,\theta,h)$, put
$g=F_h(A,\theta,0)$, and set
\[
 E=d|D\mathcal F_K|+(1+\theta)d^2,\qquad D_1=d+(1+\theta)d^2 .
\]
At $h=0$ the external derivatives, taken at fixed $\rho$, satisfy
\begin{equation}\label{eq:scalar-residual-table}
\begin{gathered}
 \|\partial_\theta^jg\|\le CE\quad(0\le j\le2),\qquad
 \|D_A\partial_\theta^jg\|\le CD_1\quad(0\le j\le1),
 \qquad \|D_A^2g\|\le C .
\end{gathered}
\end{equation}
These estimates are uniform for $|\mu|\le d^{1/4}$. Indeed,
at fixed $(A,\theta)$ the fast gradient of $\log\Gamma^0$ vanishes
at $h=0$: this leading mass is independent of amplitudes, spectral
and fiber coordinates, and its relative derivative is constant
times $\sum_i dr_i=0$. Its fast gradient stays zero there under
external differentiation. The additional bare term is therefore
$-\kappa\mu\log(D/\Gamma^0)$ after subtraction of its leading
value. Its finite rows have the same geometric moment factors as
at $\rho=\kappa$. On a fiber test the linear term is exactly
$-4\rho E_U(T_pz)$, since $\langle P_gU,T_pz\rangle=0$.
Thus the parameter change multiplies the same centered residual
by a bounded scalar. In the signed-density estimate the pole coefficients satisfy $|b_i|\le C|D\mathcal F_K|$
by \eqref{eq:relationderivative}. For the finite components the
leading first derivative vanishes at $h=0$ by
\eqref{eq:mass-fast-hessian} and the relative-mass formula.
Each derivative in $T(\alpha-1)$ differentiates $\ell_i$ with
coefficient $O(T)$ and $\alpha$ with coefficient $O(1/T)$.
The $r,\beta$ derivatives have bounded scale coefficients. The
bare corrections have order $d^2$, with their log derivatives, so
the finite rows are $O(Td^2)$. The same counting after one center
derivative uses the differentiated quadratic moments above. For two
center derivatives the constant coefficient still cancels in a
finite row: the $C^1$ bound after these derivatives gives an error
$O(Td)$, which is bounded. Derivatives in the radial exponent
produce powers of $1+|\log(1+|y|^2)|$ after local normalization;
all fixed powers are integrable against $k(y)(1+|y|^2)^{1/2}$.
Thus they introduce no positive power of $\Lambda$.

We give details of the Hessian bounds used with
\eqref{eq:scalar-residual-table}. At $h=0$ the fiber block is uniformly positive by
Proposition~\ref{eq:expansionJ1}. In the geometric family its change
is $-16(\rho-\kappa)\operatorname{Var}_U$ as a quadratic form.
The centered moments bound its norm by $C|\rho-\kappa|$, preserving
the coercivity margin also for nearby densities on their balanced charts. A finite--fiber entry is a derivative of the signed
residual. Its amplitude bound is $C(T^{-1}+TE)$ by differentiation
of the normalized exponent and the compensated scale; its other rows
are $O(D_1+E)$. Thus this coupling tends to zero. For derivatives
in $A,\theta$ of the finite--fiber entries up to the two orders in
the Schur formula the same calculation gives a uniform bound:
for two center derivatives the smooth nonconstant factors are
$O(|\xi|+|\eta|)$ after subtracting the local constant, giving
$O(Td)$ even in a scale-compensated row. The leading finite Hessian is
\eqref{eq:mass-fast-hessian} together with the relative covariance
block. Its indicated external derivatives are bounded directly from
the leading mass formula. Two internal derivatives of a remaining
geometric moment cost at most $CT^2$; even after two center
derivatives the resulting error is $O(T^2d)$ by the same subtraction.
For fiber--fiber entries the differentiated terms are the transported
energy form and normalized moments of products of two tests. These
are bounded by H\"older's inequality and the centered moment bounds.
The assertions persist on $\|h\|\le C_1 E$ for every fixed $C_1$.
Indeed one additional internal derivative costs at most a fixed power
of $1+\theta$: log-scale and amplitude coefficients in the mass
coordinates are polynomially bounded, a radial exponent derivative
has the preceding logarithmic moments, and differentiation in $z$
inserts a centered test. Products under $e^{4T_pz}$ are bounded by
H\"older and Lemma~\ref{lem:uniform-centered-moments}; outside the
cores use the ordinary Adams inequality. The same proof bounds this
additional derivative after $AA,A\theta,\theta\theta$ derivatives,
using only two external center derivatives of the smooth coefficients.
The change of each block on the segment is thus $O((1+\theta)^kE)=o(1)$
for a fixed $k$. In particular $F_{hh}$ has a uniformly bounded
inverse there and $F_{hh,X},F_{hh,XY}$ are uniformly bounded for
$X,Y$ center or common-scale directions. The inverse follows by a
block perturbation of the invertible signed finite block and the
positive fiber block. Contraction with the inverse at zero gives a
unique stationary point $h_*$ on this ball for $C_1$ sufficiently large.
It agrees with the successive stationary eliminations. The same
argument with the relative variables held fixed solves the amplitude
and spectral equations: the leading first derivatives still vanish
at $(\alpha,\beta)=(1,0)$ for every admissible $r$. The relative
equations on $\sum r_i=0$ then have the negative covariance block,
up to a perturbation tending to zero as the tube narrows and the
scales increase. On the larger logarithmic tube the reduced finite Hessian
is uniformly close, after shrinking its radius, to its leading
invertible block. Indeed the bare finite errors are
$O(T^2d^2)$, and the normalized fiber residual at nonunit amplitudes
is $O(|\alpha-1|+d)$ by \eqref{eq:local-amplitude-comparison}.
One or two amplitude derivatives of it cost respectively
$O(T^{-1}+T(|\alpha-1|+d))$ and
$O(1+T^2(|\alpha-1|+d))$; the fiber Hessian costs $O(T)$ and
$O(T^2)$ there. The envelope identity then bounds the correction
to the finite Hessian by $O(T^{-2}+T^2d^2)$ on
$|\alpha-1|\le C/(1+\theta)$. The other directions cost less.
The leading covariance is restricted to $\sum r_i=0$ and is close
to its value at zero for small $|r|$. In the equivalent variables $(T(\alpha-1),r,\beta)$ these
estimates hold on a convex product box containing the tube,
enlarging its fixed constants if necessary since $\ell_i/\theta\to1$
uniformly there. Integration along a segment shows injectivity:
the difference of the gradient from the fixed invertible linear
map has Lipschitz constant smaller than its least singular value.
This excludes a second stationary point in the tube.

Let $R=F(A,\theta,h_*)-F(A,\theta,0)$ be the correction at the
stationary point. Taylor's formula gives $|R|\le CE^2$.
For external directions $X,Y$, stationarity gives
$R_X=F_X(h_*)-F_X(0)$ and
\[
 R_{XY}=F_{XY}(h_*)-F_{XY}(0)
       -F_{Xh}(h_*)F_{hh}(h_*)^{-1}F_{hY}(h_*).
\]
Taylor expansion of the first difference gives a bound
$C(E\|g_{XY}\|+E^2)$; the two mixed factors have bounds
$\|g_X\|+CE$ and $\|g_Y\|+CE$. Consequently
\[
 |R_\theta|+|R_{\theta\theta}|\le CE^2,\quad
 |D_AR|+|D_A R_\theta|\le C E(D_1+E),\quad
 |D_A^2R|\le C(E+D_1^2)=o(1).
\]
In particular $E D_1+E^2\le C(d^2|D\mathcal F_K|+
(1+\theta)^2d^3)$ on the separated set. At $h=0$ we have
$\lambda_i=\Lambda(\mathcal F_i^A(a_i))^{-1/4}$ exactly.
The cancellation in \eqref{eq:unit-amplitude-order-two-value}
therefore gives the coefficient $-2\pi^2l_K(A)d^2$.
The additional order-two term from replacing $\kappa$ by $\rho$
and its required derivatives are $O(|\mu|d^2)$. Adding the bare
estimates and the stationary correction proves
\eqref{eq:stationary-scalar-errors}, \eqref{eq:stationary-center-errors}
and $D_A^2j_\rho=-8\pi^2D_A^2\mathcal F_K+o(1)$.

The first scale derivative gives \eqref{eq:coarse-stationary-scale}
throughout $|\mu|\le d^{1/4}$. Here $T\|h_*\|=O(TE)=o(1)$,
so the stationary graph lies in the logarithmic tube.
\end{pf}

\begin{pro}[Finite-scale comparison lemma]\label{eq:C2-end-expansion}
Let $z=(z_-,z_+)$, $b>0$, and
$F_0=c-|z_-|^2+|z_+|^2+\epsilon b^2$, where
$\epsilon\in\{-1,1\}$. Put
$W_0=(z_-,-z_+,-\epsilon b)$ and $d=|z|^2+b^2$.
If a finite-scale $C^2$ function $F=F_0+R$ satisfies
\begin{equation}
 |R|+|DR[W_0]|\le\varepsilon d,
 \qquad 0<\varepsilon<1/4,
\end{equation}
then nested coordinate neighborhoods are related by a $C^2$
diffeomorphism $\Phi$ with $F\circ\Phi=F_0$.
It preserves $b>0$, each coordinate hyperplane and the end $b\to0$;
each nonzero coordinate changes by a bounded positive factor.
No differentiability at $b=0$ is required.
\end{pro}
\begin{pf}
Let $\Psi_s$ be the flow of $W_0$. Along its orbits
$DF[W_0]\le-(2-\varepsilon)d$ and
$d(\Psi_s u)\ge e^{-2|s|}d(u)$. On a smaller coordinate domain
$\Psi_su$ is defined for $|s|\le2\varepsilon$. At its two ends
$F(\Psi_su)-F_0(u)$ has opposite signs, since the change on either
half is at least
$2\varepsilon(2-\varepsilon)e^{-4\varepsilon}d(u)>\varepsilon d(u)$.
Thus $F(\Psi_{T(u)}u)=F_0(u)$ has a unique solution in this interval.
Its time derivative is nonzero, so $T$ is $C^2$ for $b>0$.
The inverse of $\Phi(u)=\Psi_{T(u)}u$ is given locally by solving
$F_0(\Psi_s v)=F(v)$ on the same orbit. The same bracketing on a
smaller domain gives existence, and strict monotonicity gives uniqueness. The coordinate factors are $e^{\pm T(u)}$, proving the
end and hyperplane assertions. Compare \cite[Lemma~5.4]{ccm}.
\end{pf}

\subsection{Bubble and spectral estimates}
The constants below are uniform for separated, comparable scales.

\begin{pro}[Transfer of the leading masses at an exact solution]
\label{prop:exact-family-fiber-comparison}
Let $J_{t,K'}$ denote \eqref{eq:jt1} with positive density $K'$,
and let $t$ be close to one. At a critical point $u=U+w$ of $J_{t,K'}$
in the interior of the chart, set $z=\Pi_-u$, $d=2(1-t)z$, $v=u-d$ and $K^\sharp=K'e^{4d}$.
Then $v$ is an exact critical point of $\mathscr J_{t\kappa,K^\sharp}$.
Whenever both parameter tuples lie in the chart, the canonical
decompositions of $u$ and $v$ have the same $A,\bar\lambda,\bar\alpha,w$.
Moreover
\begin{equation}\label{eq:exact-mass-transfer}
 \gamma_i^0(v;K^\sharp)=\gamma_i^0(u;K')\quad(1\le i\le m).
\end{equation}
In particular $r$ and the common scale $\Lambda=e^\theta$ agree.
\end{pro}
\begin{pf}
The Euler equation and $K^\sharp e^{4v}=K'e^{4u}$ give the geometric
equation for $v$ by \eqref{low:eq:exact-change}. Write $d=\sum_r d_rv_r$.
Subtracting $d$ changes the coefficients $\beta_r$ to $\beta_r-d_r$
and leaves the remainder orthogonal to the same tangent space.
Equivalently, at each choice of bubble parameters the squared
distance in \eqref{eq:mini} is identical after translating the
free spectral coefficients by $-d_r$. The two interior canonical
decompositions therefore correspond by uniqueness. In
\eqref{eq:leading-core-masses} the only factors affected have product
\[
 K^\sharp(a_i)\exp\!\left(4\sum_r(\beta_r-d_r)v_r(a_i)\right)
 =K'(a_i)\exp\!\left(4\sum_r\beta_rv_r(a_i)\right).
\]
This proves \eqref{eq:exact-mass-transfer}. Along an exact sequence
with $t\to1$, the negative moment estimate preceding
\eqref{low:eq:exact-change} gives $d\to0$ in every fixed smooth norm.
The strict chart margins from the profile thus apply to both tuples.
\end{pf}

\begin{lem}[Uniform reduction of the geometric family]
\label{lem:uniform-geometric-reduction}
Assume $(ND)$. For smooth positive $K'$ in a sufficiently small
$C^4$ neighborhood of $K$, let $A'=A_j(K')$ denote a continued reduced
critical configuration. Every exact geometric solution near this
end lies on one stationary branch. Such a branch exists precisely
on the side $(\rho-\kappa)\mathcal L_{K'}(A')>0$, and satisfies, for each pole $i$,
\begin{equation}\label{eq:appendix-geometric-scale}
 \frac\rho\kappa-1
 =\frac{\mathcal L_{K'}(A')}{2m}\Lambda^{-2}
       +o(\Lambda^{-2})
 =\frac{\mathcal L_{K'}(A')}
       {2m\sqrt{\mathcal F_{i,K'}^{A'}(a'_i)}}\lambda_i^{-2}
       +o(\lambda_i^{-2}).
\end{equation}
Its index is $\bar m+5m-1-\Morse(\mathcal F_{K'},A')$
below the wall and one larger above the wall. All errors and
thresholds are uniform for $K'$ in this neighborhood.
\end{lem}
\begin{pf}
Proposition~\ref{prop:stationary-mass-reduction} first eliminates
the positive fiber, amplitudes, spectral variables and relative
masses for the geometric functional itself. In a coordinate ball at $A'$
put $H'=-8\pi^2D^2\mathcal F_{K'}(A')$. Its inverse is uniformly
bounded by Lemma~\ref{lem:uniform-reduced-configurations}.
On $|\mu|\le C_0e^{-2\theta}$, shrink the ball and increase the
scale threshold until $\|I-(H')^{-1}D_A^2j_\rho\|\le1/2$ there.
This is possible by the uniform center Hessian estimate of
Proposition~\ref{prop:stationary-mass-reduction} and continuity of the
leading Hessian. The map $A\mapsto A-(H')^{-1}D_Aj_\rho(A,\theta)$
moves the center by $O(e^{-2\theta})$ by
\eqref{eq:stationary-center-errors}. It is therefore a contraction
of the closed ball into itself, with unique fixed point
$A=A(\theta,\mu,K')$ satisfying $A-A'=O(e^{-2\theta})$.
At this point $D_A\partial_\theta j_\rho=O(e^{-2\theta})$ by
the same estimate. Implicit differentiation at fixed $\mu$ gives
$\partial_\theta A=-(D_A^2j_\rho)^{-1}D_A\partial_\theta j_\rho
=O(e^{-2\theta})$. For
$\widehat j(\theta,\mu)=j_\rho(A(\theta,\mu,K'),\theta)$,
stationarity and the Schur formula give
\begin{align}
 \widehat j_\theta
  &=-4\kappa\mu+4\pi^2l_{K'}(A')e^{-2\theta}
                       +o(e^{-2\theta}),
                       \label{eq:geometric-one-sided-scale}\\
 \widehat j_{\theta\theta}
  &=-8\pi^2l_{K'}(A')e^{-2\theta}
                       +o(e^{-2\theta}).
                       \label{eq:geometric-scale-inertia}
\end{align}
Indeed \eqref{eq:stationary-scalar-errors} bounds the second scale
derivative directly. By \eqref{eq:stationary-center-errors} the mixed
location--scale derivative is $O(e^{-2\theta})$, so the bounded inverse
location Hessian gives a Schur correction of order $e^{-4\theta}$.

Put $l=l_{K'}(A')$. If $\mu l>0$, set $s_*=8m\mu/l$ and
take $e^{-2\theta}$ between $s_*/2$ and $2s_*$. Here
$|\mu|\le C_0e^{-2\theta}$ with a common $C_0$, since $|l|$ is
uniformly bounded above. The leading term of
\eqref{eq:geometric-one-sided-scale} is
$4\pi^2 l(e^{-2\theta}-s_*)$. Its endpoint values have opposite
signs and dominate the uniform error, since $|l|$ is bounded below.
Equation~\eqref{eq:geometric-scale-inertia} gives strict monotonicity
throughout this interval and hence one root. Conversely,
Corollary~\ref{cor:exact-terminal-entry} gives
$\mu e^{2\theta}=l/(8m)+o(1)$ along any sequence of exact
roots approaching the end. This excludes the other sign and puts
every such root in the displayed interval. The argument is uniform
under the density variations above by the same estimates and
Lemma~\ref{lem:uniform-reduced-configurations}.
At $A'$, $l_{K'}=4\mathcal L_{K'}$ and
$\lambda_i^{-2}=e^{-2\theta}
\sqrt{\mathcal F_{i,K'}^{A'}(a'_i)}(1+o(1))$
by the leading masses and the stationary bounds
$|\alpha_i-1|\theta+|r|+|\beta|=o(1)$.
This proves \eqref{eq:appendix-geometric-scale}.

Inertia adds under Schur elimination. The positive fiber and amplitudes
contribute zero, the spectral and relative blocks contribute $\bar m$
and $m-1$, and locations contribute $4m-\Morse(\mathcal F_{K'},A')$.
The last scalar contributes one precisely when $l_{K'}(A')>0$,
equivalently $\mu>0$ on the branch.
\end{pf}

\begin{lem}[Exact Green representation and source moments]
\label{eq:intbubbleest}
Define the probability measure
\[
 d\mu_{a,\lambda}=
 \frac{e^{4\hat\delta_{a,\lambda}}dV_{g_a}}{N_{a,\lambda}},
 \qquad N_{a,\lambda}=\int_Me^{4\hat\delta_{a,\lambda}}dV_{g_a}.
\]
Then
\begin{equation}\label{eq:bubble-green-representation}
 \varphi_{a,\lambda}(x)=\int_MG(x,y)d\mu_{a,\lambda}(y),\qquad
 N_{a,\lambda}=\frac{8\pi^2}{3}+O(\lambda^{-4}).
\end{equation}
Let $r_0<\varrho$ be fixed and choose a smooth radial cutoff
$\psi$ equal to one on $[0,r_0/2]$, supported in $[0,r_0)$.
In the coordinates $y=\exp_a^a(\xi)$, extend $\psi(|\xi|)$ by
zero outside this ball. Then
\begin{equation}\label{eq:radial-moments}
 \begin{aligned}
 \int\psi\,d\mu&=1+O(\lambda^{-4}),&
 \int\psi\,\xi_k\,d\mu&=O(\lambda^{-4}),\\
 \int\psi\,\xi_k\xi_l\,d\mu
   &=\frac{\delta_{kl}}{2\lambda^2}+O(\lambda^{-4}),&
 \int\psi\,|\xi|^3\,d\mu&=O(\lambda^{-3}).
 \end{aligned}
\end{equation}
The errors have the same orders after up to two applications of
$D_\lambda=\lambda\partial_\lambda$. On a fixed exterior of the
center the density of $\mu$ and its first center and first two
normalized scale derivatives are $O(\lambda^{-4})$.
The Euclidean logarithmic moment is
\begin{equation}\label{eq:logarithmic-moment}
 \frac{\int_{\R^4}(1+|z|^2)^{-4}\log(1+|z|^2)dz}
      {\int_{\R^4}(1+|z|^2)^{-4}dz}=\frac56.
\end{equation}
\end{lem}
\begin{pf}
Apply \eqref{eq:G4integral} to \eqref{eq:projbubble}. For
$z=\lambda\xi$ the Euclidean source is $16(1+|z|^2)^{-4}dz$.
The volume error on the fixed core is bounded by
$C\lambda^{-4}|\xi|^5d\xi$ by \eqref{eq:detga}, including its
moving-center derivatives. The exterior and omitted tails contribute
$O(\lambda^{-4})$ to the cutoff moments of orders zero to two.
Oddness gives the first moment; radial integration gives mass
$8\pi^2/3$ and normalized second moment $\delta_{kl}/2$ in $z$.
The third absolute moment is finite. Differentiating
$\int_0^\infty t(1+t)^{-q}dt=[(q-1)(q-2)]^{-1}$ at $q=4$ gives
\eqref{eq:logarithmic-moment}. Up to two log-scale derivatives of
the radial source are bounded by a constant times that source.
Applying them before integration gives the same errors. Away from
the pole the truncated distance is smooth and bounded below.
\end{pf}

\begin{lem}[Exterior expansion with differentiated remainders]

Fix a positive separation $\eta$. For $d_g(a,x)\ge\eta$, put
\[
 B(a,x)=\left.\Delta_{g_a,y}G(x,y)\right|_{y=a}.
\]
Uniformly on this set,
\begin{equation}\label{eq:exterior-source-expansion}
 \begin{split}
 \varphi_{a,\lambda}(x)&=G(x,a)+\frac{B(a,x)}{4\lambda^2}+R,\\
 D_\lambda\varphi_{a,\lambda}(x)&=-\frac{B(a,x)}{2\lambda^2}
                                      +D_\lambda R,\\
 D_\lambda^2\varphi_{a,\lambda}(x)&=\frac{B(a,x)}{\lambda^2}
                                      +D_\lambda^2R,
 \end{split}
\end{equation}
where $|D_\lambda^jR|\le C_\eta\lambda^{-3}$ for $j=0,1,2$.
In any fixed center chart one also has
\begin{equation}
 \lambda^{-1}D_a\varphi_{a,\lambda}(x)
        =\lambda^{-1}D_aG(x,a)+O_\eta(\lambda^{-3}).
\end{equation}
The Laplacian in $B$ acts at the source point, with $g_a$ fixed.
\end{lem}
\begin{pf}
Integrate the Taylor polynomial of $G(x,\exp_a^a\xi)$ in a source
ball separated from $x$. By \eqref{eq:radial-moments} the quadratic
term is $B(a,x)/(4\lambda^2)$ and the third absolute moment is
$O_\eta(\lambda^{-3})$, also for the differentiated densities.
The exterior is $O_\eta(\lambda^{-4})$ by
$\sup_x\int_M |G(x,y)|\,dV_g(y)<\infty$. For a center derivative
differentiate in moving coordinates on the ball and at fixed $y$
outside. The constant term becomes $D_aG(x,a)$, the radial linear
term integrates to zero and the quadratic error is $O_\eta(\lambda^{-2})$.
\end{pf}

\begin{lem}[Flat logarithmic potential]\label{eq:selfintest}
For $k(y)=6\pi^{-2}(1+|y|^2)^{-4}$ on $\mathbb R^4$,
\[
 \int_{\mathbb R^4}-2\log|z-y|\,k(y)\,dy=-\log(1+|z|^2).
\]
On $M$, for any mean-zero test in the energy space,
\begin{equation}\label{eq:source-testing}
 \langle P_g\varphi_{a,\lambda},\psi\rangle
 =16\pi^2\int_M\psi\,d\mu_{a,\lambda}.
\end{equation}
\end{lem}
\begin{pf}
The two radial potentials have the same bi-Laplacian
$96(1+|z|^2)^{-4}$. Their difference tends to zero at infinity
by the finite first moment and the $O(|y|^{-8})$ tail of $k$.
The bounded biharmonic Liouville theorem gives the identity.
Testing \eqref{eq:projbubble} gives \eqref{eq:source-testing}.
\end{pf}
\begin{lem}[Radial order-two core and mass formulas]

Put $d_a=\Delta_{g_a,x}H(a,x)|_{x=a}$. On a fixed core
$x=\exp_a^a\xi$ one has
\begin{equation}\label{eq:radial-order-two-core}
 \begin{split}
 \varphi_{a,\lambda}(x)
 &=2\log\lambda-\log(1+\lambda^2|\xi|^2)
       +H(a,x)+\frac{d_a}{4\lambda^2}+T_{a,\lambda}(\xi),\\
 |D_\lambda^jT_{a,\lambda}(\xi)|
 &\le C\bigl(|\xi|^3+|\xi|\lambda^{-2}+\lambda^{-3}\bigr),
              \qquad j=0,1,2.
 \end{split}
\end{equation}
The self-interaction obeys
\begin{equation}\label{eq:self-order-two-proved}
 \begin{split}
 \langle P_g\varphi_{a,\lambda},\varphi_{a,\lambda}\rangle
 ={}&32\pi^2\log\lambda-\frac{40\pi^2}{3}+16\pi^2H(a,a)
       +\frac{8\pi^2d_a}{\lambda^2}+r_{a,\lambda},\\
 &|D_\lambda^jr_{a,\lambda}|\le C\lambda^{-3},\qquad j=0,1,2.
 \end{split}
\end{equation}
For separated comparable bubbles with $|\alpha_i-1|\le1/16$,
small $\bar\beta$, and the masses $\gamma_i$ defined in
\eqref{eq:appendix-gamma},
\begin{equation}\label{eq:second-order-local-mass-proved}
 \int_{B_i}Ke^{4U}\,dV_g
 =\gamma_i\left[1+\frac{\mathcal A_i(A)}{4\lambda_i^2}
 +O\left(\frac{\sum_j|\alpha_j-1|+|\bar\beta|}{\lambda_i^2}
                      +\lambda_{\min}^{-3}\right)\right].
\end{equation}
The exterior contribution, divided by $\Gamma$, is
$O(\lambda_{\min}^{-3})$. In particular
\eqref{eq:mass-second-moment-expansion} holds with its stated remainder. These conclusions are uniform when $\|K\|_{C^3}$ and
$\|K^{-1}\|_{C^0}$ have fixed upper bounds. No center derivative of an
order-two remainder is included in this statement.
\end{lem}
\begin{pf}
Keep the metric $g_a$ fixed while both kernel variables move in
its normal ball. There is a symmetric regular kernel $S_a(x,y)$
such that
\[
 G(x,y)=-2\log d_{g_a}(x,y)+S_a(x,y)
\]
near the diagonal, with uniform joint $C^3$ bounds. Indeed, let
$G^{g_a}$ be the volume-normalized Green kernel of $P_{g_a}$.
Conformal covariance shows that $G^{g_a}-G$ is a sum of a smooth
function of $x$, the same function of $y$, and a constant: the
one-variable function solves the mean-zero equation with right
side $16\pi^2(\operatorname{Vol}_g^{-1}
-e^{4u_a}/\operatorname{Vol}_{g_a})$. Uniform elliptic estimates
bound all of its fixed spatial derivatives. The local parametrix bounds in \cite[Lemma~A.1]{zw} are uniform
for the compact smooth family $g_a$: use a common chart radius and
the mean-zero inverse just described. Equivalently, the uniform
one-variable $W^{4,p}$ bounds and symmetry bound
$(\Delta_x^2+\Delta_y^2)S_a$ in $L^p$ on the product, after
smooth cutoff. Uniform product elliptic estimates and $p>8$ give
the required joint $C^3$ bound. This proves the assertion about $S_a$.
In particular $S_a(a,x)=H(a,x)$ on the core.

Write $x=\exp_a^a\xi$, $y=\exp_a^a\eta$ and $v=\xi-\eta$.
The normal metric expansion and the energy of the straight segment
give
\[
 d_{g_a}(x,y)^2=|v|^2-\tfrac13R_a(\xi,\eta,\xi,\eta)
             +O((|\xi|+|\eta|)^3|v|^2).
\]
Here and below $R_a$ is the curvature tensor at the center with
one consistent sign convention. To justify the uniform error at
approaching endpoints, use
$(g_a)_{kl}(z)=\delta_{kl}-\frac13(R_a)_{kilj}z^iz^j+O(|z|^3)$.
The curvature contraction along the segment is independent of its
parameter by antisymmetry. The displacement of the minimizing
geodesic from this segment is $O((|\xi|+|\eta|)|v|^2)$ in
$C^1$; its effect on energy is at most
$C(|\xi|+|\eta|)^2|v|^4$, which is absorbed in the displayed
error on a small ball. Thus
\begin{equation}\label{eq:two-point-log-distance}
 -2\log d_{g_a}(x,y)
 =-2\log|v|+
   \frac{R_a(\xi,\eta,\xi,\eta)}{3|\xi-\eta|^2}
   +O((|\xi|+|\eta|)^3).
\end{equation}
The curvature quotient is bounded by
$C\min(|\xi|^2,|\eta|^2)$, since one can replace one of its
arguments by $v$.

For fixed $\xi$, its integral against any radial density in $\eta$
is zero. In fact rotational invariance around $\xi$ writes
$\int\eta_k\eta_l|\xi-\eta|^{-2}w(|\eta|)d\eta$
as $c_1\delta_{kl}+c_2\xi_k\xi_l$. The second contraction
vanishes by antisymmetry and the first is
$c_1\operatorname{Ric}_{g_a}(a)(\xi,\xi)=0$.
The same cancellation holds for normalized scale derivatives of
the radial source. The nonradial volume error has size
$O(\lambda^{-4})$ after integration against the bounded quotient.

Expand $S_a(x,\exp_a^a\eta)$ to second order in $\eta$ and
use its uniform third derivative. The source moments give
\[
 \int S_a(x,y)d\mu_{a,\lambda}(y)
 =H(a,x)+\frac1{4\lambda^2}
       \Delta_{g_a,y}S_a(x,y)|_{y=a}+O(\lambda^{-3}).
\]
The Laplacian here differs from $d_a$ by $O(|\xi|)$.
Integrating the error in \eqref{eq:two-point-log-distance} costs
$O(|\xi|^3+\lambda^{-3})$. The omitted source tail, volume error
and normalization contribute $O(\lambda^{-4}(1+\log\lambda))$;
the cutoff is one on a larger ball than the observation core.
The exact Euclidean logarithmic convolution from
Lemma~\ref{eq:selfintest} now proves
\eqref{eq:radial-order-two-core}. Differentiating the exact radial
source up to twice, whose absolute derivatives are bounded by
that source, proves its two scale derivative bounds without
differentiating a bare error term.

For the self-interaction use the double Green integral directly.
The logarithmic term is $2\log\lambda-5/6$ before multiplication
by $16\pi^2$. The two quadratic diagonal terms in the Taylor
expansion of $S_a$ give $d_a/(2\lambda^2)$; mixed linear
moments contribute only $O(\lambda^{-8})$.
The curvature quotient has zero radial double integral as above.
Third moments and exterior contributions have order
$O(\lambda^{-3})$. The same exact differentiated double integrals
prove the remainder bounds for $D_\lambda$ and $D_\lambda^2$.
This proves \eqref{eq:self-order-two-proved}.

For the mass calculation define on the $i$th core
\[
 W_i(x)=K(x)\exp\left(4\alpha_iH(a_i,x)
     +4\sum_{j\ne i}\alpha_jG(a_j,x)
     +4\sum_r\beta_rv_r(x)-4u_{a_i}(x)\right).
\]
Its $C^3$ norm divided by $W_i(a_i)$ is uniformly bounded.
The self expansion just proved and the exterior expansion for
the other bubbles show that the integral in question is
\[
 e^{\alpha_i d_{a_i}/\lambda_i^2+
       \sum_{j\ne i}\alpha_j\Delta_{g_{a_j}}G(a_j,a_i)/\lambda_j^2}
 \int_{|\xi|<r_0}
 \frac{\lambda_i^{8\alpha_i}W_i(\exp_{a_i}^{a_i}\xi)}
      {(1+\lambda_i^2|\xi|^2)^{4\alpha_i}}\,d\xi
 +O(\gamma_i\lambda_{\min}^{-3}).
\]
The error follows by integrating
$C(|\xi|^3+|\xi|\lambda_{\min}^{-2}+\lambda_{\min}^{-3})$
against the normalized radial density. Its first and third
moments are respectively $O(\lambda_i^{-1})$ and
$O(\lambda_i^{-3})$, uniformly for $\alpha_i\ge15/16$.
The volume factor $j_{a_i}-1=O(|\xi|^{13})$ contributes at most
$C\lambda_i^{4-8\alpha_i}\le C\lambda_i^{-7/2}$ relative
to the leading integral. The omitted radial tail has the same
bound. All exponential Taylor errors are absorbed as well.

The radial second moment at exponent $4\alpha$ is
\[
 \frac{\int_{\R^4}z_kz_l(1+|z|^2)^{-4\alpha}dz}
      {\int_{\R^4}(1+|z|^2)^{-4\alpha}dz}
       =\frac{\delta_{kl}}{2(4\alpha-3)}.
\]
Taylor expansion of $W_i$, with its odd linear term integrated
out, therefore gives the more precise local factor
\[
 1+\frac{\Delta_{g_{a_i}}W_i(a_i)}
        {4(4\alpha_i-3)W_i(a_i)\lambda_i^2}
       +O(\lambda_{\min}^{-3}).
\]
At $\bar\alpha=1$, $\bar\beta=0$ one has
$W_i=\mathcal F_i^Ae^{-4u_{a_i}}$.
Since $du_{a_i}(a_i)=0$ and
$\Delta_{g_{a_i}}u_{a_i}(a_i)=R_g(a_i)/6$, its Laplacian ratio
is exactly $\mathcal A_i(A)$. Changing the amplitudes and negative
coefficients alters this ratio, and $(4\alpha_i-3)^{-1}$, by
$O(\sum_j|\alpha_j-1|+|\bar\beta|)$. The prefactor and
$W_i(a_i)$ are exactly the definition of $\gamma_i$.
This proves \eqref{eq:second-order-local-mass-proved}.
The calculation also supplies the differentiated formula needed for
the stationary scalar reduction. With
$t_i=\log\lambda_i$ and
$B_i=\Delta_{g_{a_i}}W_i(a_i)/[4(4\alpha_i-3)W_i(a_i)]$,
\begin{equation}
 D=\sum_i\gamma_i(1+B_i/\lambda_i^2)+R_D,\qquad
 |\partial_{\boldsymbol t}^{\nu}R_D|
       \le C\Gamma\lambda_{\min}^{-3},\quad |\nu|\le2.
\end{equation}
Indeed each normalized scale derivative of the exact radial density
is that density times a bounded rational function of
$\lambda_i^2|\xi|^2$. The core remainder and its two scale
derivatives have bound
$C(|\xi|^3+|\xi|\lambda_{\min}^{-2}+\lambda_{\min}^{-3})$.
Its first and third absolute moments have orders
$\lambda_i^{-1}$ and $\lambda_i^{-3}$. The differentiated
normalizers, exterior terms and volume errors retain the bounds
just established. Differentiating these exact integrals before
integration proves the display, including mixed scale derivatives.

Outside all cores $Ke^{4U}\le C$, whereas
$\Gamma\ge c\lambda_{\min}^{7/2}$.
By \eqref{eq:appendix-gamma},
$\gamma_i/\Gamma=p_i^0(1+O(\lambda_{\min}^{-2}))$.
Replacing these weights in the order-two term costs
$O(\lambda_{\min}^{-4})$. Summation gives
\eqref{eq:mass-second-moment-expansion}.
\end{pf}

\begin{lem}[Core profile and coarse mass comparison]
\label{lem:coarse-core-profile}
For separated comparable bubbles with $a_*:=\max_i|\alpha_i-1|\le1/16$
and bounded $\bar\beta$, use the masses and probabilities of
\eqref{eq:leading-core-masses}. For $D=\int Ke^{4U}$,
$\lambda_{\min}=\min_i\lambda_i$ and fixed
disjoint core balls $B_i$, one has
\begin{equation}\label{eq:coarse-mass-comparison}
 \int_{B_i}Ke^{4U}\,dV_g
       =\gamma_i^0(1+O(\lambda_{\min}^{-1})),\qquad
 D=\Gamma^0(1+O(\lambda_{\min}^{-1})).
\end{equation}
If $w$ belongs to the orthogonal fiber and $\|w\|$ is small,
then, writing $D_w=\int Ke^{4(U+w)}$,
\begin{equation}\label{eq:coarse-mass-with-fiber}
 \frac{\int_{B_i}Ke^{4(U+w)}}{D_w}
       =p_i^0+O(\|w\|+\lambda_{\min}^{-1}).
\end{equation}
For every $z$ in that fiber,
\begin{equation}\label{eq:coarse-density-functional}
 \begin{split}
 \left|E_U(z)-\sum_i p_i^0\int z\,d\mu_i\right|
   &\le C(a_*+\lambda_{\min}^{-1})\|z\|,\\
 \left|E_U(z^2)-\sum_i p_i^0\int z^2\,d\mu_i\right|
   &\le C(a_*+\lambda_{\min}^{-1})\|z\|^2.
 \end{split}
\end{equation}
The measures $\mu_i$ are the probability sources in
Lemma~\ref{eq:intbubbleest}.
\end{lem}
\begin{pf}
The mass formulas \eqref{eq:second-order-local-mass-proved} and
\eqref{eq:appendix-gamma} give \eqref{eq:coarse-mass-comparison},
including the exterior bound. On $B_i$, after removing the radial
profile, the remaining factors differ from their pole values by
relative $O(|\xi|+\lambda_{\min}^{-1})$ by
\eqref{eq:radial-order-two-core} and \eqref{eq:exterior-source-expansion}.

Relative to the exponent-four probability law, the radial factor is
$[C(1)/C(\alpha)](1+|y|^2)^{-4(\alpha-1)}$. Its derivative in
$\alpha$ is uniformly square-integrable, including the logarithmic
factor. Multiplying the geometric error by this factor costs
$O(\lambda_{\min}^{-1})$ in $L^2$ by its weighted second moment.
On the exterior the squared relative error against $\sum_i\mu_i$ is
$O(\lambda_{\min}^{-4+16a_*})$, and the foreign-source tails on
other cores have $L^2$ norm $O(\lambda_{\min}^{-2})$.
Thus the density difference from $\sum_i p_i^0\mu_i$, relative to
$\sum_i\mu_i$, has $L^2$ norm $O(a_*+\lambda_{\min}^{-1})$.
Applying the centered second and fourth moment bounds from
Lemma~\ref{lem:uniform-centered-moments} gives
\eqref{eq:coarse-density-functional}. The same lemma and
$|e^{4w}-1|\le4|w|e^{4|w|}$ give $E_U(|e^{4w}-1|)\le C\|w\|$.
Applying this bound on each core and to the total mass gives
\eqref{eq:coarse-mass-with-fiber}.
\end{pf}

\begin{lem}[Quadratic core error and the fiber residual]
\label{lem:quadratic-core-residual}
With the notation of Lemma~\ref{lem:coarse-core-profile}, put
$b_a=D_2H(a,a)$ in the normal frame. On a fixed small core,
\begin{equation}\label{eq:quadratic-core-profile}
 \begin{split}
 \varphi_{a,\lambda}(\exp_a^a\xi)
 &=2\log\lambda-\log(1+\lambda^2|\xi|^2)
        +H(a,a)+b_a\cdot\xi+S_{a,\lambda}(\xi),\\
 |D_\lambda^jS_{a,\lambda}(\xi)|
 &\le C(|\xi|^2+\lambda^{-2}),\qquad j=0,1,2.
 \end{split}
\end{equation}
For the separated comparable parameters of Section~\ref{eq:findim}
and every $w\in E_{A,\bar\lambda}$,
\begin{equation}\label{eq:sharp-residual-proved}
 |E_U(w)|\le C\left[
 \sum_i|\alpha_i-1|+\lambda_{\min}^{-1}\sum_r|\beta_r|
 +\sum_i\frac{|\nabla_g\mathcal F_i^A(a_i)|}{\lambda_i}
 +\sum_i\frac{\sqrt{1+\log\lambda_i}}{\lambda_i^2}
 \right]\|w\|.
\end{equation}
The constants are uniform for $K$ in a sufficiently small positive
$C^2$ neighborhood.
\end{lem}
\begin{pf}
Taylor-expand $H(a,\exp_a^a\xi)$ in the isolated-bubble formula
\eqref{eq:radial-order-two-core} to obtain \eqref{eq:quadratic-core-profile}
with its two log derivatives. Let $\nu_i$ be the conditional law of
$Ke^{4U}dV_g$ on $B_i$, and $\nu_i^0$ its value at $(\alpha,\beta)=(1,0)$.
Then
\begin{equation}\label{eq:local-amplitude-comparison}
 \left\|\frac{d\nu_i-d\nu_i^0}{d\mu_i}\right\|_{L^2(\mu_i;B_i)}
 \le C\bigl(\textstyle\sum_j|\alpha_j-1|+\lambda_i^{-1}|\beta|\bigr).
\end{equation}
Indeed, differentiation of a conditional density inserts four times
the bubble or eigenfunction minus its local mean. This cancels
$2\log\lambda_i$ in the self term. The remaining multiplier is
$O(1+\log(1+|y|^2))$ for $y=\lambda_i\xi$; its product with the
density ratio $O((1+|y|^2)^{1/4})$ is uniformly in $L^2(k\,dy)$.
For a spectral derivative, smoothness and the first absolute moment
give $|v_r-\nu_i(v_r)|\le C(|\xi|+\lambda_i^{-1})$.
After multiplication by the same density ratio its $L^2(\mu_i)$
norm is $O(\lambda_i^{-1})$, since
$\int (1+|y|^2)^{3/2} k(y)\,dy<\infty$ in dimension four.
Integration in $(\alpha,\beta)$ proves \eqref{eq:local-amplitude-comparison}.

At unit amplitudes the self and exterior expansions, with the first
moment in \eqref{eq:radial-moments}, give for
$b_i=D\log\mathcal F_i^A(a_i)$
\begin{equation}\label{eq:local-unit-density-expansion}
 \frac{d\nu_i^0}{d\mu_i}
 =1+b_i\cdot\xi+O(|\xi|^2+\lambda_{\min}^{-2})\quad\text{on }B_i .
\end{equation}
Here $du_{a_i}(a_i)=0$, and normalization changes the constant by
$O(\lambda_{\min}^{-2})$. Since $\int_M w\,d\mu_i=0$, its restriction
to $B_i$ costs $O(\lambda_i^{-4})\|w\|$. The second and fourth core
moments of $|\xi|$ are $O(\lambda_i^{-2})$ and
$O(\lambda_i^{-4}(1+\log\lambda_i))$, respectively. Cauchy--Schwarz
with the centered second moment of $w$ now bounds each conditional
average by the right side of \eqref{eq:sharp-residual-proved}; the
exterior costs $O(\lambda_{\min}^{-3})\|w\|$. Sum with the local
mass fractions, using $|b_i|\le C|\nabla\mathcal F_i^A(a_i)|$.
Only two derivatives of $K$ enter this estimate.
\end{pf}

\begin{lem}[Interaction between distinct bubbles]\label{eq:interactest}
On a separated chart with comparable scales, put
$d_{ij}=\Delta_{g_{a_i}}G(a_i,a_j)$ for $i\ne j$. Then
\[
 \langle P_g\varphi_{a_i,\lambda_i},\varphi_{a_j,\lambda_j}\rangle
 =16\pi^2 G(a_i,a_j)+4\pi^2
 \left(\frac{d_{ij}}{\lambda_i^2}+\frac{d_{ji}}{\lambda_j^2}\right)
 +O(\lambda_{\min}^{-3}).
\]
A logarithmic scale derivative preserves the remainder bound.
Differentiation in $a_j$ gives the derivative of the leading term with error $O(\lambda_{\min}^{-2})$.
\end{lem}
\begin{pf}
The pairing equals $16\pi^2\iint G(y,z)\,d\mu_i(y)d\mu_j(z)$
by \eqref{eq:source-testing}. On the two disjoint cores expand the
smooth kernel in both variables and apply \eqref{eq:radial-moments}.
The two quadratic traces give the displayed terms. Third moments
bound the remainder, also after a log-scale derivative. Outside a
core its source density is $O(\lambda_{\min}^{-4})$ against the
integrable Green kernel. For a center derivative use moving
coordinates on the core and differentiate the smooth tail density
outside, using $\sup_z\int_M(|G(y,z)|+|D_zG(y,z)|)\,dV_g(y)<\infty$
for the other source's tail. The constant term differentiates to $D_{a_j}G(a_i,a_j)$,
and the remaining integrated terms are $O(\lambda_{\min}^{-2})$.
\end{pf}
\begin{lem}[Centered bubble operators]\label{lem:centered-bubble-operators}
Fix a positive separation distance for the centers. Set
\[
 d\nu_i=e^{4\hat\delta_{a_i,\lambda_i}}dV_{g_{a_i}},\qquad
 d\mu_i=\frac{d\nu_i}{\nu_i(M)},\qquad
 T_iw=w-\int_Mw\,d\mu_i.
\]
Regard $T=(T_1,\ldots,T_m)$ as an operator from the mean-zero
Hilbert space with norm $\|\cdot\|$ into
$\bigoplus_i L^2(M,\nu_i)$.
The norms of $T$ and its components are uniformly bounded as $\min_i\lambda_i\to\infty$.
After stereographic identification at each center, the diagonal
blocks of $TT^*$ converge in Hilbert--Schmidt norm to the inverse
of the round Paneitz operator on functions of mean zero on $S^4$.
The off-diagonal blocks converge to zero in that norm. The parts
outside fixed coordinate balls have operator norm tending to zero.
All these limits are uniform in the separated centers; scale
comparability is not required.
\end{lem}
\begin{pf}
Let $G^+$ be the inverse kernel of $P_g^+$ on the mean-zero slice.
It differs from $G/(16\pi^2)$ by a smooth finite-rank kernel. Thus
$G^+=-(8\pi^2)^{-1}\log d_g+O(1)$ and
$\sup_y\int_M |G^+(x,y)|^2\,dV_g(x)<\infty$. Write
$g_i=G^+\mu_i$, $c_{ij}=\int g_j\,d\mu_i$. By the adjoint identity
the $(i,j)$ block of $TT^*$ has kernel
\[
 K_{ij}(x,y)=G^+(x,y)-g_i(y)-g_j(x)+c_{ij}.
\]
Choose disjoint fixed coordinate balls $B_i$. In $z=\lambda_i\xi$
the core measure has density $16j_{a_i}(z/\lambda_i)(1+|z|^2)^{-4}$.
In particular
\begin{equation}\label{eq:weight-tail-centered}
 \nu_i(M)\to|S^4|,\qquad
 \nu_i(M\setminus B_i)\le C\lambda_i^{-4},\qquad
 \nu_i\{x\in B_i:\lambda_i|\xi(x)|>R\}\le CR^{-4},
\end{equation}
where $x=\exp_{a_i}^{a_i}\xi(x)$ on $B_i$. Put
$d_i(x)=(\lambda_i^{-2}+d_g(a_i,x)^2)^{1/2}$. By the isolated-bubble formula
\eqref{eq:radial-order-two-core}, the exterior expansion and the
bounded finite-rank correction,
\[
 g_i(x)=-\tfrac1{8\pi^2}\log d_i(x)+O(1),\qquad
 c_{ii}=\tfrac1{8\pi^2}\log\lambda_i+O(1).
\]

On $B_i^2$ the chordal distance
$d_S(z,z')=2|z-z'|/\sqrt{(1+|z|^2)(1+|z'|^2)}$ therefore gives
$|K_{ii}|\le C(1+|\log d_S|)$, a square-integrable majorant on
$S^4\times S^4$. For fixed rescaled arguments the constant regular
part and the $\log\lambda_i$ terms cancel in the centered kernel.
The limiting centered logarithmic kernel is the mean-zero round
inverse by conformal covariance. Multiplying by the square roots
of the bounded Jacobian ratios and extending by zero gives
Hilbert--Schmidt convergence by dominated convergence.

On the exterior the density is $O(\lambda_i^{-4})$. Jensen gives
$\|g_i\|_{L^2(dV_g)}\le C$; the squared diagonal exterior kernel
norm is therefore $O(\lambda_i^{-4}(1+\log\lambda_i)^2)$.
For $i\ne j$, on $B_i\times B_j$ the four terms are bounded
and have equal limiting values before signs, by separation. For
an exterior variable use the uniform $L^2(dV_g)$ kernel bound.
For example $\int |g_i|^2d\nu_j\le C$ since $g_i$ is bounded
on $B_j$ and $\nu_j\le C\lambda_j^{-4}dV_g$ off it. The squared
off-diagonal exterior norm is $O(\lambda_i^{-4}+\lambda_j^{-4})$.
These estimates are uniform under fixed separation and yield the
operator bound by $\|T\|^2=\|TT^*\|$.
\end{pf}

\begin{lem}[Uniform centered moments]\label{lem:uniform-centered-moments}
With the notation of Lemma~\ref{lem:centered-bubble-operators}, for
every $p\ge2$ there is a constant $C$, independent of $p,a,\lambda$,
such that
\begin{equation}\label{eq:centered-Lp-bound}
 \left\|w-\int w\,d\mu_{a,\lambda}\right\|_{L^p(\nu_{a,\lambda})}
 \le C\sqrt p\,\|w\|.
\end{equation}
Consequently, for some $c,C>0$ independent of the parameters,
\begin{equation}\label{eq:centered-exponential-bound}
 \int_M\exp\!\left(
  c\frac{|T_{a,\lambda}w|^2}{\|w\|^2}\right)d\nu_{a,\lambda}
 \le C\qquad(w\ne0).
\end{equation}
For $w\in E_{A,\bar\lambda}$ the centering can be omitted in
each of these estimates.
\end{lem}
\begin{pf}
Write $r_x=d_g(a,x)$ and $d_\lambda(x)=(\lambda^{-2}+r_x^2)^{1/2}$.
The potential estimate in Lemma~\ref{lem:centered-bubble-operators} gives
\[
 \int G^+(x,z)d\mu_{a,\lambda}(z)
 =-\frac1{8\pi^2}\log d_\lambda(x)+O(1).
\]
Its further average is $(8\pi^2)^{-1}\log\lambda+O(1)$.
The bounded remainder in the Green expansion may be extended over
the complement of the diagonal neighborhood. Hence the centered
diagonal kernel has the global description
\[
 K(x,y)=-\frac1{8\pi^2}\log\chi_\lambda(x,y)+O(1),\qquad
 \chi_\lambda(x,y)=
 \frac{d_g(x,y)}{\lambda d_\lambda(x)d_\lambda(y)}.
\]
The triangle inequality gives $\chi_\lambda\le2$.
We claim that, uniformly in $y$ and $0<h<1$,
\begin{equation}\label{eq:centered-kernel-distribution}
 \nu_{a,\lambda}\{x:\chi_\lambda(x,y)<h\}\le Ch^4.
\end{equation}
Fix a sufficiently small coordinate radius $R>0$. If $r_y<R/2$
and $r_x<R$, rescaling identifies $\chi_\lambda$ with a quantity
uniformly comparable to spherical chordal distance. The density is
bounded by a fixed multiple of spherical volume, whose balls have
volume at most $Ch^4$. If $r_y<R/2$ and $r_x\ge R$, then
$\chi_\lambda\asymp(\lambda d_\lambda(y))^{-1}$. A nonempty
event in \eqref{eq:centered-kernel-distribution} therefore requires
$\lambda\ge c/h$, since $d_\lambda(y)$ is bounded. The entire
exterior has mass at most $C\lambda^{-4}\le Ch^4$.

If instead $r_y\ge R/2$ and $r_x<R/4$, then
$\chi_\lambda\asymp(\lambda d_\lambda(x))^{-1}$.
The event requires a rescaled radius at least $c/h$, for small $h$;
the rescaled tail bound $\nu\{|z|>S\}\le CS^{-4}$ proves the
claim. Values of $h$ bounded away from zero are covered by the
uniform total mass bound. In the remaining region $r_x\ge R/4$,
the density is at most $C\lambda^{-4}$ and
$\chi_\lambda\ge c d_g(x,y)/\lambda$. The event lies in a ball of
radius $C\lambda h$. The volume bound for metric balls thus gives
$C\lambda^{-4}(\lambda h)^4=Ch^4$. These cases exhaust $M$ and
prove \eqref{eq:centered-kernel-distribution}.

The distribution estimate and the formula for $K$ imply
\[
 \sup_y\left(\int |K(x,y)|^r d\nu(x)\right)^{1/r}\le Cr
 \qquad(r\ge1).
\]
Symmetry gives the same bound with $x,y$ interchanged. The integral
operator with kernel $K$, namely $TT^*$, maps $L^1(\nu)$ into
$L^r(\nu)$ and $L^{r'}(\nu)$ into $L^\infty(\nu)$ with norm
at most $Cr$. Interpolation halfway between these bounds gives
\[
 \|TT^*f\|_{L^p(\nu)}\le Cp\|f\|_{L^{p'}(\nu)},
 \qquad p=2r\ge2.
\]
Initially for bounded $f$, positivity and the adjoint identity yield
\[
 \|T^*f\|^2=\int f\,TT^*f\,d\nu
 \le Cp\|f\|_{L^{p'}(\nu)}^2.
\]
Density and duality prove \eqref{eq:centered-Lp-bound}.
Expanding the exponential and applying that bound with $p=2k$
gives a series bounded by
$\nu(M)+\sum_{k\ge1}c^k C^{2k}(2k)^k/k!$.
Choosing $c$ sufficiently small makes the series converge, proving
\eqref{eq:centered-exponential-bound}. The last assertion follows
from the exact source orthogonality $\int w\,d\mu_i=0$.
\end{pf}

\begin{lem}\label{eq:positiveg}
Assume $0<2\eta<\varrho$. There exist $c_0=c_0(\eta)>0$ and
$\Lambda_0=\Lambda_0(\eta)$ such that, whenever
$d_g(a_i,a_j)\ge4\overline C\eta$ for $i\ne j$,
$\lambda_i\ge\Lambda_0$ and
$w\in E_{A,\bar\lambda}$,
one has
\begin{equation}\label{eq:coercivity}
 \|w\|^2-24\sum_{i=1}^m\int_Me^{4\hat\delta_{a_i,\lambda_i}}
                       w^2dV_{g_{a_i}}\ge c_0\|w\|^2.
\end{equation}
\end{lem}
\begin{pf}
By \eqref{eq:source-testing} and its parameter derivatives,
a fiber vector has zero moments against $\mu_i$ and the five scaled
geometric derivatives of $\mu_i$. Their logarithmic densities converge
in $L^2(\nu_i)$ to four times the first harmonics
$(1-|z|^2)/(1+|z|^2)$ and $2z_j/(1+|z|^2)$: differentiate the radial
density, use boundedness on the core and \eqref{eq:weight-tail-centered}
off it. Their Gram matrix tends to a positive matrix; the normalized
constant converges as well. If $P$ projects off the constants and
first harmonics on each limiting sphere, it follows that
$\|(1-P)Tw\|=o(1)\|w\|$ in the identification of
Lemma~\ref{lem:centered-bubble-operators}. On the unit sphere the first
two positive eigenvalues of $(-\Delta)(-\Delta+2)$ are 24 and 120.
The same lemma gives $\|PT\|^2=\|PTT^*P\|\to1/120$. Consequently
$\sum_i\int w^2d\nu_i\le(1/120+o(1))\|w\|^2$, which proves
\eqref{eq:coercivity} with $c_0=1/2$ at sufficiently large scales.
\end{pf}

\bigskip
\noindent\begin{minipage}{\textwidth}
\small
\begin{minipage}[t]{0.49\linewidth}
\textsc{Mohameden Ahmedou}\\
Mathematisches Institut\\
Justus-Liebig-Universit\"at Gie\ss en\\
Arndtstra\ss e 2, 35392 Gie\ss en, Germany\\
\href{mailto:Mohameden.Ahmedou@math.uni-giessen.de}{\nolinkurl{Mohameden.Ahmedou@math.uni-giessen.de}}
\end{minipage}\hfill
\begin{minipage}[t]{0.49\linewidth}
\textsc{Cheikh Birahim Ndiaye}\\
Department of Mathematics\\
Howard University\\
204 Academic Support Building B\\
Washington, DC 20059, USA\\
\href{mailto:cheikh.ndiaye@Howard.edu}{\nolinkurl{cheikh.ndiaye@Howard.edu}}
\end{minipage}
\end{minipage}

\end{document}